\pdfoutput=1
\documentclass[11pt,a4paper]{article}
\usepackage[utf8]{inputenc}
\usepackage[T1]{fontenc}
\usepackage{amsmath,amssymb,amsthm}
\usepackage{booktabs,array}
\usepackage{enumitem}
\usepackage{tikz}
\usepackage[margin=2.5cm]{geometry}
\usepackage{hyperref}

\newtheorem{theorem}{Theorem}[section]
\newtheorem{lemma}[theorem]{Lemma}
\newtheorem{proposition}[theorem]{Proposition}
\newtheorem{corollary}[theorem]{Corollary}
\newtheorem{conjecture}[theorem]{Conjecture}
\newtheorem{problem}[theorem]{Problem}
\newtheorem{mainthm}{Theorem}

\theoremstyle{definition}
\newtheorem{definition}[theorem]{Definition}
\newtheorem{example}[theorem]{Example}
\newtheorem{remark}[theorem]{Remark}

\newcommand{\cL}{\mathcal L}
\newcommand{\cM}{\mathcal M}
\newcommand{\cN}{\mathcal N}
\newcommand{\cO}{\mathcal O}
\newcommand{\cE}{\mathcal E}
\newcommand{\cF}{\mathcal F}
\newcommand{\fib}{\operatorname{fib}}
\newcommand{\supp}[1]{\underline{#1}}
\newcommand{\cl}{\operatorname{cl}}
\newcommand{\conv}{\operatorname{conv}}

\newcommand{\Cay}{\operatorname{Cay}}
\newcommand{\Lk}{\operatorname{Lk}}
\newcommand{\St}{\operatorname{St}}
\newcommand{\sv}[1]{\texttt{#1}}
\definecolor{ca}{HTML}{1B9E77}\definecolor{cb}{HTML}{D95F02}\definecolor{cc}{HTML}{7570B3}
\definecolor{cu}{HTML}{E7298A}\definecolor{cv}{HTML}{66A61E}\definecolor{cw}{HTML}{A6761D}
\definecolor{cs0}{HTML}{1F77B4}\definecolor{cs1}{HTML}{FF7F0E}\definecolor{cs2}{HTML}{2CA02C}
\tikzset{ca/.style={color=ca},cb/.style={color=cb,dash pattern=on 3pt off 1.5pt},
  cc/.style={color=cc,dash pattern=on 0.9pt off 1.1pt},cu/.style={color=cu},
  cv/.style={color=cv,dash pattern=on 4pt off 1.2pt on 1pt off 1.2pt},
  cw/.style={color=cw,dash pattern=on 6pt off 1.5pt},
  cs0/.style={color=cs0},cs1/.style={color=cs1,dash pattern=on 3pt off 1.5pt},
  cs2/.style={color=cs2,dash pattern=on 0.9pt off 1.1pt}}
\newcommand{\arxiv}[1]{arXiv:\href{https://arxiv.org/abs/#1}{#1}}

\title{Fibers of oriented matroids, gated amalgams,\\ and Coxeter groups}
\author{Tilen Marc\\[2pt]
{\small Faculty of Mathematics and Physics, University of Ljubljana, Slovenia}\\
{\small Institute of Mathematics, Physics and Mechanics, Ljubljana, Slovenia}\\
{\small Abelium d.o.o., Ljubljana, Slovenia}\\
{\small \texttt{tilen.marc@fmf.uni-lj.si}}}
\date{}

\begin{document}
\maketitle

\begin{abstract}
A complex of oriented matroids (COM) is a \emph{fiber} of an oriented matroid if it consists of the covectors of
an oriented matroid that are positive on a fixed set of elements, with these elements deleted. For simple COMs this
means that the tope graph is a convex subgraph of the tope graph of an oriented matroid. We solve several open problems on which
COMs, and which partial cubes, arise in this way.

First, we disprove the conjecture of Bandelt, Chepoi and Knauer that every COM is a fiber of an oriented matroid.
We give two COMs on six elements, of ranks $2$ and $3$, all of whose faces are realizable, that are not fibers of
any oriented matroid. We also show that fibers are not closed under gated amalgamation: two realizable oriented
matroids of rank $4$, glued along a common face, can form a COM that is not a fiber. For repeated gated amalgams of
simple oriented matroids the rank threshold is sharp: the resulting COMs are fibers when all pieces have rank at
most $2$, but six realizable pieces of rank $3$ give one that is not.

Second, we show that gated amalgamation does preserve fibers when the pieces are Cayley graphs of finite Coxeter
groups. The resulting graphs, which we call Coxeter amalgams, are exactly the finite gated subgraphs of Cayley graphs
of Coxeter groups, and they are convex subgraphs of tope graphs of realizable oriented matroids. Every hypercellular
graph is a gated subgraph of a Coxeter Cayley graph, a Coxeter amalgam when finite, and its cell complex is CAT(0).
This answers a problem of Chepoi, Knauer and Marc and proves the CAT(0) part of their
conjecture on these complexes, and it answers a question of Genevois for hypercellular graphs.

\medskip\noindent\textbf{Keywords:} oriented matroid, complex of oriented matroids, fiber, partial cube, gated
amalgam, Coxeter group, CAT(0) cell complex, hypercellular graph.

\smallskip\noindent\textbf{MSC 2020:} 52C40, 05B35, 05C12, 20F55, 20F65.
\end{abstract}

\section{Introduction}\label{sec:intro}

Complexes of oriented matroids (COMs) were introduced by Bandelt, Chepoi and Knauer~\cite{BCK} as a common
generalization of oriented matroids, of lopsided (or ample) sets~\cite{Lawrence,BCDK}, and of CAT(0) cube complexes.
A COM is a set of sign vectors satisfying two axioms, face symmetry and strong elimination
(Definition~\ref{def:com}), and the oriented matroids (OMs) are exactly the COMs that contain the zero vector. An
oriented matroid abstracts the face poset of a central arrangement of hyperplanes. A COM abstracts the face poset of
an arrangement of hyperplanes \emph{restricted to an open convex set}: these \emph{realizable} COMs are the
motivating examples. Locally a COM is an oriented matroid, since the covectors above a fixed covector form one, and
globally it is a contractible complex of oriented matroids glued along faces~\cite{BCK}.

The realizable picture suggests a way to obtain every COM from a single oriented matroid. If $\cM$ is an OM on a
set $E\sqcup F$, the covectors of $\cM$ that are positive on $F$, restricted to $E$, form a COM, a \emph{fiber}
of $\cM$ (Definition~\ref{def:fiber}). Every realizable COM is a fiber of a realizable OM: one adds the hyperplanes
that cut out the open convex set and passes to a central arrangement in one more dimension~\cite[proof of
Proposition~16]{BCK}. Bandelt, Chepoi and Knauer conjectured that the same holds for all COMs.

\begin{conjecture}[{\cite[Conjecture~1]{BCK}}]\label{conj:bck}
Every COM is a fiber of an oriented matroid.
\end{conjecture}

Conjecture~\ref{conj:bck} has remained open since COMs were introduced in~\cite{BCK}. It has a purely
graph-theoretic form. The \emph{tope graph} of a COM is the graph on its maximal
covectors in which two of them are adjacent if they differ in one coordinate. Tope graphs of simple COMs are partial cubes,
that is, isometric subgraphs of hypercubes, and a simple COM is determined by its tope graph~\cite{BCK,KM}.
Conjecture~\ref{conj:bck} says that the tope graph of every COM is a convex subgraph of the tope graph of an
oriented matroid~\cite[Section~12]{BCK}. A second conjecture of~\cite{BCK}, that every locally realizable COM is a
fiber of a realizable OM, was disproved in~\cite[Remark~5.6]{KMc}. A version for lopsided sets, that every
lopsided set is a fiber of a uniform oriented matroid, goes back to Lawrence~\cite{Lawrence} and is open.

\subsection*{COMs that are not fibers}

Our first result disproves Conjecture~\ref{conj:bck}.

\begin{mainthm}\label{thm:A}
There are simple COMs $R_6$ of rank $2$ and $T_6$ of rank $3$, on six elements, all of whose faces are uniform
realizable oriented matroids, that are not fibers of any oriented matroid. Their tope graphs are not isomorphic to
convex subgraphs of tope graphs of simple oriented matroids. Taking products with cubes gives, in every rank
$r\ge2$, simple COMs with realizable faces that are not fibers and whose tope graphs are not convex subgraphs of
tope graphs of simple oriented matroids.
\end{mainthm}

The obstruction is simple. If a COM $\cL$ is a fiber of $\cM$, then deleting the extra elements of $\cM$ gives an
oriented matroid on the ground set of $\cL$ that contains $\cL$ as an upper set; we call it a \emph{hull}. The faces
of $\cL$ then determine the ranks of many sets in the underlying matroid of a hull, and a short closure
argument shows that, for $R_6$ and $T_6$, a hull would have rank at most $3$. For $T_6$ this contradicts a cubical
face, and for $R_6$ a segment of a pseudoline with three ends, an edge of the tope graph that lies in three
squares. The COM $T_6$ has a concrete model: six surfaces in a
slab of $\mathbb R^3$, five planes and a ruled quadric (Remark~\ref{rem:geometry}). By a computer enumeration, every
simple COM on at most five elements is a fiber, so six elements is the minimum for simple COMs
(Remark~\ref{rem:minimality}).

\subsection*{Gated amalgams}

A subgraph $H$ of a graph is \emph{gated} if every vertex $x$ has a vertex $x'\in H$ that lies on a geodesic from $x$
to every vertex of $H$, and a graph $G$ is the \emph{gated amalgam} of two gated subgraphs $G_1,G_2$ if
$G=G_1\cup G_2$ and $G_1\cap G_2\neq\emptyset$. Gated amalgamation is the basic way of building partial cubes from
smaller pieces: median graphs are obtained from cubes, and the hypercellular graphs discussed below from products of
edges and even cycles~\cite{CKM}. An oriented matroid is a fiber of itself, so it is natural to ask whether gated
amalgams of fibers are fibers. Our second result shows that they need not be, even for two oriented matroids glued
along a common face.

\begin{mainthm}\label{thm:B}
There are two realizable oriented matroids of rank $4$ whose tope graphs, glued along isomorphic gated subgraphs,
form a gated amalgam that is not isomorphic to a convex subgraph of the tope graph of any simple oriented matroid.
There are also six realizable oriented matroids of rank $3$ whose tope graphs form, by repeated gated amalgamation, a
graph with the same property.
\end{mainthm}

The first amalgam is the tope graph of a simple COM $\cL$ on $10$ elements with exactly two cocircuits, and $\cL$ is not a
fiber by Lemma~\ref{lem:convexfiber}. The two oriented matroids differ in a single incidence of lines, and a short rank
computation shows that no oriented matroid restricts to both, so $\cL$ has no hull (Section~\ref{sec:amalgams}). The second is the tope graph
of a simple COM $\Theta$ on $22$ elements with six cocircuits. A rank argument, with a SAT solver for one step,
shows that a hull of $\Theta$ would have rank at most $4$, while five elements of the ground set must be independent
in it (Appendix~\ref{app:theta}).
Appendix~\ref{app:further} also gives two further amalgams of two oriented matroids of rank $4$. In one, the
first oriented matroid is an orientation of the V\'amos matroid. In the other, the obstruction depends on the
orientation and not only on the underlying matroid, and the absence of a hull is certified by a SAT solver.

\subsection*{Coxeter amalgams and hypercellular graphs}

On the positive side, amalgamation does work when the pieces are Coxeter groups. The Cayley graph of a finite Coxeter
group is the tope graph of its reflection arrangement, a realizable oriented matroid. Among partial cubes these Cayley
graphs are exactly the mirror graphs of Bre\v{s}ar, Klav\v{z}ar, Lipovec and Mohar~\cite{BKLM}, as shown
in~\cite{Ma}, where the Coxeter presentation is read off from the convex cycles of the graph. We call a finite graph a
\emph{Coxeter amalgam} if it is obtained from Cayley graphs of finite Coxeter groups by repeated gated amalgamation
(Definition~\ref{def:coxam}).

\begin{mainthm}\label{thm:C}
A finite graph is a Coxeter amalgam if and only if it is isomorphic to a gated subgraph of the Cayley graph of a
Coxeter group of finite rank. Every Coxeter amalgam is isomorphic to a convex subgraph of the tope graph of a
realizable oriented matroid; equivalently, the COM whose tope graph it is is a fiber of a realizable oriented matroid.
\end{mainthm}

The proof reads the Coxeter group off the graph, as in~\cite{Ma} for finite Coxeter groups. The \emph{finest typing} of a graph $G$ labels its edges by the classes of
the equivalence relation generated by $e_i\sim e_j$ for $i\equiv j\pmod 2$, whenever $e_0,\dots,e_{2k-1}$ are the edges
of a convex cycle in cyclic order. A convex cycle of length $2k$ carrying labels $s,t$ gives the
relation $(st)^k=1$, and $s,t$ satisfy no relation if no convex cycle carries both; this defines a Coxeter system
$(W_G,S)$. The \emph{development}, obtained by following the labels from a base vertex, maps $G$ to $\Cay(W_G,S)$. For a Coxeter
amalgam it is an isomorphism onto a gated subgraph (Theorem~\ref{thm:embed}). The proof is an induction along gated
amalgams, whose key ingredient is that left descent sets in Coxeter groups generate finite subgroups. The same fact
gives the converse (Theorem~\ref{thm:converse}), and the oriented matroid is formed by the finitely many roots that
cut a finite convex subset of a Coxeter group out of the Tits cone (Proposition~\ref{prop:realize}). The embedding
extends to \emph{ind-Coxeter amalgams}, the directed unions of finite gated subgraphs that are Coxeter amalgams
(Theorem~\ref{thm:embedlf}).

For pieces of small rank the Coxeter condition in Theorem~\ref{thm:C} is automatic: repeated gated amalgams of
tope graphs of simple OMs of rank at most $2$ are Coxeter amalgams. This fails in rank $3$, where six realizable OMs
have a repeated gated amalgam whose COM is not a fiber (Theorem~\ref{thm:B}).

The main application is to hypercellular graphs. Chepoi, Knauer and Marc~\cite{CKM} introduced them as the partial
cubes without $Q_3^-$, the $3$-cube minus a vertex, as a partial cube minor; they include median graphs and the
bipartite cellular graphs of~\cite{BC96}. Their finite convex subgraphs are built by gated amalgams from Cartesian
products of edges and even cycles~\cite{CKM}, the Cayley graphs of products of dihedral groups and copies of
$\mathbb Z/2$. So finite hypercellular graphs are Coxeter amalgams, while Coxeter amalgams also include, for example,
the permutahedra. Finite hypercellular graphs are tope graphs of zonotopal COMs~\cite[Theorem~D]{CKM}, and the
following problem specializes a question of~\cite{BCK}, whether zonotopal COMs are fibers of realizable oriented
matroids.

\begin{problem}[{\cite[Problem~2]{CKM}}]\label{prob:ckm}
Is every finite hypercellular graph a convex subgraph of the tope graph of a realizable oriented matroid?
\end{problem}

Theorem~\ref{thm:C} answers Problem~\ref{prob:ckm} in the affirmative; for median graphs it reduces to the classical
embedding into right-angled Coxeter groups~\cite{HW08}. Connected hypercellular graphs are ind-Coxeter
amalgams (Corollary~\ref{cor:hclf}), so they are gated subgraphs of Coxeter Cayley graphs. For graphs that are not
locally finite this rests on the finiteness of gated hulls of finite sets of vertices (Lemma~\ref{lem:gh}), which we
prove by bounding degrees through the labels of the Coxeter amalgams that exhaust such a hull. This answers, for
hypercellular graphs, Genevois's question which mediangle graphs embed in this way~\cite[Question~7.3]{Ge}.

Chepoi, Knauer and Marc also associated with a hypercellular graph $G$ a cell complex $X(G)$, with one Euclidean
polytope $\prod_iR_{2m_i}\times[0,1]^k$ for every cell $\prod_iC_{2m_i}\square K_2^k$ of $G$, where $R_{2m}$ is the
regular $2m$-gon. They proved that $X(G)$ is contractible when $G$ is locally finite and conjectured that it is
CAT(0)~\cite[Conjecture~1]{CKM}, see also~\cite[Conjecture~5]{HDR}. For a Coxeter amalgam we call its gated
subgraphs that are Cayley graphs of finite Coxeter groups its \emph{cells}.

\begin{mainthm}\label{thm:D}
Let $G$ be a Coxeter amalgam. The complex $X(G)$ with one Coxeter polytope for every cell is a CAT(0) space, and the
development extends to an isometry of $X(G)$ onto a convex subcomplex of the Davis complex of $(W_G,S)$ with
Moussong's metric. More generally, $X(G)$ is CAT(0) for every ind-Coxeter amalgam $G$.
\end{mainthm}

We deduce the CAT(0) property from Moussong's theorem that the Davis complex is CAT(0). At every vertex, the link of
the image of the development is a full subcomplex of the link of the Davis complex, and a local-to-global argument
shows that the image is convex.

For hypercellular graphs $X(G)$ is the complex of~\cite{CKM} (Theorem~\ref{thm:hyper}), so Theorem~\ref{thm:D} proves
the CAT(0) part of the conjecture for all hypercellular graphs. By Theorem~\ref{thm:D}, $X(G)$ is a CAT(0) Coxeter
zonotopal complex in the sense of Haglund and Paulin~\cite{HP}, see also~\cite[Section~11.5]{BCK}. This proves
Knauer's conjecture that every hypercellular graph is the skeleton of a CAT(0) Coxeter
complex~\cite[Conjecture~5]{HDR}. Not every such
complex arises in this way: three regular hexagons around a vertex form one, but its $1$-skeleton is not a Coxeter
amalgam, since its development into the hexagonal tiling is not gated. Chepoi, Genevois and Knauer showed
that bipartite mediangle graphs, which include Coxeter Cayley graphs and hypercellular graphs, are tope graphs of
COMs~\cite{CGK}; for Coxeter amalgams, Theorem~\ref{thm:C} shows that these COMs are fibers of realizable oriented
matroids.

\subsection*{Organization}

Section~\ref{sec:prelim} collects definitions. Section~\ref{sec:nonfibers} proves Theorem~\ref{thm:A} and
Section~\ref{sec:amalgams} proves Theorem~\ref{thm:B}. Section~\ref{sec:background} recalls Coxeter groups and their
Cayley graphs and defines Coxeter amalgams. Section~\ref{sec:typing} defines the finest typing and proves the typing
lemma: the finest typing of a Coxeter amalgam defines a Coxeter system and is compatible with gated subgraphs.
Section~\ref{sec:embedding} proves Theorem~\ref{thm:C}, and Section~\ref{sec:cat0} extends the embedding to
infinite graphs and proves Theorem~\ref{thm:D}.
Section~\ref{sec:hyper} derives the results on hypercellular graphs. It includes the fact that every finite set of
vertices lies in a finite gated subgraph, asserted for locally finite graphs in~\cite[Section~5.2]{CCGHHO}, and its
extension to all hypercellular graphs: gated hulls of finite sets are finite. Section~\ref{sec:remarks} lists open
questions. Appendix~\ref{app:covectors} lists the covectors of $R_6$ and $T_6$, and Appendix~\ref{app:further} gives
the repeated amalgam of Theorem~\ref{thm:B} and two further amalgams that are not fibers. The computations used in the paper and the Lean formalizations are
described at the end, in the section on computations.

\section{Preliminaries}\label{sec:prelim}

\subsection{Sign vectors, COMs and oriented matroids}\label{sec:coms}
Let $E$ be a finite set. A \emph{sign vector} is an element $X\in\{+,-,0\}^E$. Its \emph{support} is
$\supp X=\{e\in E:X_e\neq0\}$ and its \emph{zero set} is $X^0=E\setminus\supp X$. For sign vectors $X,Y$ on $E$:
\begin{itemize}
\item the \emph{composition} $X\circ Y$ is given by $(X\circ Y)_e=X_e$ if $X_e\neq0$ and $(X\circ Y)_e=Y_e$
otherwise;
\item the \emph{separator} is $S(X,Y)=\{e\in E: X_e=-Y_e\neq0\}$;
\item $X\le Y$ (the conformal order) if $X_e\in\{0,Y_e\}$ for all $e\in E$; equivalently, $X\circ Y=Y$.
\end{itemize}
For $A\subseteq E$ we write $X|_A$ for the restriction of $X$ to $A$, and $\cL|_A=\{X|_A:X\in\cL\}$ for a set
$\cL$ of sign vectors. For $A\subseteq E$ and a sign $\sigma$, $X_A=\sigma$ means $X_a=\sigma$ for all $a\in A$.

\begin{definition}[{\cite[Sections~2 and~3]{BCK}}]\label{def:com}
A \emph{complex of oriented matroids} (COM) on $E$ is a nonempty set $\cL\subseteq\{+,-,0\}^E$ satisfying
\begin{itemize}
\item[(FS)] (face symmetry) $X\circ -Y\in\cL$ for all $X,Y\in\cL$;
\item[(SE)] (strong elimination) for all $X,Y\in\cL$ and $e\in S(X,Y)$ there is $Z\in\cL$ with $Z_e=0$ and
$Z_f=(X\circ Y)_f$ for all $f\in E\setminus S(X,Y)$.
\end{itemize}
An \emph{oriented matroid} (OM) is a COM that contains the zero vector.
\end{definition}

A COM is closed under composition: $X\circ Y=X\circ-(X\circ-Y)$. For a COM containing $0$, face symmetry with
$X=0$ gives $-\cL=\cL$, so the oriented matroids of Definition~\ref{def:com} are exactly the covector sets of
oriented matroids in the sense of~\cite[Chapter~4]{BLSWZ}; we identify an OM with its set of covectors. An OM is
\emph{realizable} if it is the set of sign vectors $(\operatorname{sign}f(x_e))_{e\in E}$, $f\in V^*$, of a finite
family of vectors $x_e$ in a real vector space $V$. Following~\cite{BCK}, a COM is \emph{realizable} if it is the
set of sign vectors $(\operatorname{sign}f(x_e))_{e\in E}$ of the functionals $f$ in an open convex subset of $V^*$,
for such a family. A fiber of a realizable OM is a realizable COM, given by the open cone of functionals that are
positive on the deleted elements.

\begin{definition}\label{def:simple}
A COM $\cL$ on $E$ is \emph{simple} if
\begin{itemize}
\item[(N1)] $\{X_e:X\in\cL\}=\{+,-,0\}$ for every $e\in E$, and
\item[(N2)] for all $e\neq f$ in $E$ there are $X,Y\in\cL$ with $\{X_eX_f,Y_eY_f\}=\{+,-\}$.
\end{itemize}
\end{definition}

The \emph{topes} of a COM are its maximal elements; in a simple COM they are the covectors of full support. The
\emph{tope graph} $G(\cL)$ is the graph on the topes in which two topes are adjacent if they differ in exactly one
coordinate. If $\cL$ is not an OM, its minimal elements are nonzero, and we call them the \emph{cocircuits} of
$\cL$; in~\cite[Section~6]{BCK} they are called improper cocircuits. For $X\in\cL$, the \emph{face} of $X$ is
$F(X)=\{Y\in\cL:X\le Y\}$, and the \emph{face OM} of $X$ is
\[
\cO_X=F(X)|_{X^0}=\{Y|_{X^0}: Y\in\cL,\ X\le Y\},
\]
which is an OM on $X^0$ by~\cite[Lemma~4]{BCK}. The \emph{rank} of $\cL$ is the largest rank of a face OM.

\subsection{The underlying matroid}\label{sec:matroid}
A \emph{matroid} on a finite set $E$ is given by its \emph{rank function} $r$, which assigns to every $S\subseteq E$
an integer with $0\le r(S)\le|S|$, such that $r(S)\le r(T)$ for $S\subseteq T$ and
$r(S\cup T)+r(S\cap T)\le r(S)+r(T)$ for all $S,T\subseteq E$. For a set of vectors, $r(S)$ is the dimension of the
span of $S$. The \emph{closure} of $S$ is $\cl(S)=\{e\in E:r(S\cup\{e\})=r(S)\}$, and $S$ is a \emph{flat} if
$\cl(S)=S$; the flats determine the matroid~\cite{Ox}. We use two standard facts about an OM $\cN$ on $E$; see~\cite[Chapters~3 and~4]{BLSWZ}.
\begin{itemize}
\item[(O1)] The zero sets of the covectors of $\cN$ are exactly the flats of a matroid on $E$, the
\emph{underlying matroid} of $\cN$. We write $r_\cN$ for its rank function and $\cl_\cN$ for its closure
operator.
\item[(O2)] For $A\subseteq E$, the set $\cN|_A$ is an OM on $A$ (the deletion of $E\setminus A$), and its
underlying matroid is the restriction of the underlying matroid of $\cN$ to $A$. In particular
$r_{\cN|_A}(S)=r_\cN(S)$ for all $S\subseteq A$.
\end{itemize}
The \emph{contraction} of a set $A\subseteq E$ in $\cN$ is the OM $\cN/A=\{X|_{E\setminus A}:X\in\cN,\ X_A=0\}$ on
$E\setminus A$; its underlying matroid has rank function $S\mapsto r_\cN(S\cup A)-r_\cN(A)$~\cite[Chapter~3]{BLSWZ}.
By (O1), the underlying matroid of a small OM can be read off from the zero sets of its covectors. We need three
cases. If the zero sets of the covectors of an OM on a $3$-set $\{x,y,z\}$ are exactly
$\emptyset,\{x\},\{y\},\{z\},\{x,y,z\}$ (a \emph{hexagon}), its underlying matroid is $U_{2,3}$: singletons have
rank $1$, and every pair and the whole set have rank $2$. If every subset of the ground set is a zero set (a
\emph{square} on two elements, a \emph{cube} on three), the underlying matroid is free, so every set has rank equal
to its size.

\subsection{Partial cubes and gated sets}\label{sec:pc}
Graphs in this paper are simple and connected, and may be infinite. We write $d$ for the path metric and
$I(u,v)=\{x:d(u,x)+d(x,v)=d(u,v)\}$ for the interval between $u$ and $v$. We do not distinguish between an induced
subgraph and its vertex set. A subgraph $H$ of $G$ is \emph{isometric} if $d_H=d_G$ on $H$, and \emph{convex} if
$I(u,v)\subseteq H$ for all $u,v\in H$. It is \emph{gated}~\cite{DS87} if every vertex $x$ of $G$ has a \emph{gate} $x'\in H$,
that is, $x'\in I(x,y)$ for every $y\in H$. The gate is unique, and it is the vertex of $H$ nearest to $x$. Gated
subgraphs are convex, and convex subgraphs are isometric. A nonempty intersection of gated subgraphs is gated, and
gated subgraphs have the finite Helly property: if finitely many gated subgraphs pairwise intersect, they have a
common vertex; see~\cite{DS87}, \cite[Proposition~5.12]{vdV} and~\cite[Section~2.1]{CKM}. In a bipartite graph every edge $xy$ is gated, since every vertex is
strictly closer to one of $x$, $y$. A graph $G$ is the \emph{gated amalgam} of two subgraphs $G_1,G_2$ if these are
gated, $G=G_1\cup G_2$, and $K=G_1\cap G_2$ is nonempty; we write $G=G_1\cup_KG_2$. Gated amalgamation is a
standard construction in metric graph theory; see~\cite{BC08} and~\cite{CKM}.

\begin{lemma}\label{lem:gatecompose}
Let $B$ be a gated subgraph of a graph $\Gamma$ and $A$ a gated subgraph of $B$. Then $A$ is gated in $\Gamma$, and
the gate of a vertex $x$ in $A$ is the gate in $A$ of its gate in $B$.
\end{lemma}
\begin{proof}
Let $b$ be the gate of $x$ in $B$ and $a$ the gate of $b$ in $A$. For $z\in A$,
$d(x,z)=d(x,b)+d(b,z)=d(x,b)+d(b,a)+d(a,z)\ge d(x,a)+d(a,z)\ge d(x,z)$, so $a\in I(x,z)$.
\end{proof}

A \emph{partial cube} is an isometric subgraph of a hypercube. Two edges $xy$ and $uv$ of a graph are in relation
$\Theta$ if $d(x,u)+d(y,v)\neq d(x,v)+d(y,u)$. In a partial cube $\Theta$ is an equivalence relation, and removing
the edges of a $\Theta$-class leaves exactly two components, the \emph{halfspaces} of the class, which are
convex~\cite{Dj}. For an isometric embedding of $G$ into a hypercube, two edges are in relation $\Theta$ if and only
if they switch the same coordinate, as a direct computation from the definition of $\Theta$ shows. So the
$\Theta$-classes correspond to the coordinates that are not constant on $G$, and the two halfspaces of a class are the
vertices with the value $0$, respectively $1$, in that coordinate. The distance between two vertices is the number of
$\Theta$-classes separating them, and the convex subgraphs are exactly the intersections of
halfspaces~\cite[Lemma~2.1]{KM}. A convex subgraph $H$ of a partial cube is a partial cube, and its
$\Theta$-classes are the nonempty intersections of the $\Theta$-classes of $G$ with $E(H)$.

The tope graph of a simple COM is a partial cube whose $\Theta$-classes correspond to the
elements~\cite[Proposition~2]{BCK}, and a simple COM is determined by its tope graph up to reorientation and
renaming of the elements~\cite[Proposition~3]{BCK}.

\subsection{Fibers}\label{sec:fibers}

\begin{definition}\label{def:fiber}
Let $\cM$ be an OM on $E\sqcup F$. Put
\[
\fib_F(\cM)=\{X|_E : X\in\cM,\ X_F=+\}.
\]
A set $\cL$ of sign vectors on $E$ is a \emph{fiber of an OM} if $\cL=\fib_F(\cM)$ for some such OM $\cM$.
\end{definition}

In~\cite[Section~3]{BCK} fibers are defined for arbitrary sets of sign vectors, by fixing the signs on a subset of
the elements, and Conjecture~1 of~\cite{BCK} is stated in that sense. For an OM, after contracting the elements on
which the fixed signs vanish and reorienting the others, these are the fibers of Definition~\ref{def:fiber}, so both
versions of Conjecture~\ref{conj:bck} agree. A nonempty fiber of an OM is a COM~\cite[Lemmas~1 and~4]{BCK}. In terms
of tope graphs, fibers are convex subgraphs:

\begin{lemma}[{compare~\cite[Section~12]{BCK}}]\label{lem:convexfiber}
Let $\cM$ be a simple OM on $E_\cM$ and $H$ a convex subgraph of its tope graph $G(\cM)$. Let $A$ be the set of
elements that are constant on the vertices of $H$, and reorient $\cM$ on $A$ so that these constant signs are $+$.
Then $\fib_A(\cM)$ is a simple COM on $E_\cM\setminus A$, and restriction to $E_\cM\setminus A$ is an isomorphism
from $H$ onto its tope graph. Consequently, a simple COM is a fiber of an OM (of a realizable OM) if and only if its
tope graph is isomorphic to a convex subgraph of the tope graph of a simple OM (of a simple realizable OM).
\end{lemma}

\section{COMs that are not fibers}\label{sec:nonfibers}

\subsection{Hulls}

\begin{definition}\label{def:hull}
Let $\cL$ be a COM on $E$. A \emph{hull} of $\cL$ is an OM $\cN$ on the same set $E$ such that $\cL\subseteq\cN$
and $\cL$ is an upper set of $\cN$: if $X\in\cL$, $Y\in\cN$ and $X\le Y$, then $Y\in\cL$.
\end{definition}

\begin{lemma}\label{lem:hull}
If $\cL=\fib_F(\cM)$ for an OM $\cM$ on $E\sqcup F$, then $\cM|_E$ is a hull of $\cL$.
\end{lemma}
\begin{proof}
$\cM|_E$ is an OM by (O2), and $\cL\subseteq\cM|_E$ by definition. Let $X\in\cL$ and $Y\in\cM|_E$ with $X\le Y$.
Choose $\hat X,\hat Y\in\cM$ with $\hat X_F=+$, $\hat X|_E=X$ and $\hat Y|_E=Y$. Then $\hat X\circ\hat Y\in\cM$,
$(\hat X\circ\hat Y)_F=\hat X_F=+$, and $(\hat X\circ\hat Y)|_E=X\circ Y=Y$ because $X\le Y$. Hence
$Y\in\fib_F(\cM)=\cL$.
\end{proof}

\begin{lemma}\label{lem:face}
Let $\cN$ be a hull of a COM $\cL$ and $X\in\cL$. Then $\cN|_{X^0}=\cO_X$. Consequently $X^0$ is a flat of the
underlying matroid of $\cN$, and $r_\cN(S)=r_{\cO_X}(S)$ for every $S\subseteq X^0$.
\end{lemma}
\begin{proof}
If $Y\in\cL$ and $X\le Y$, then $Y\in\cN$, so $\cO_X\subseteq\cN|_{X^0}$. Conversely, let $Y\in\cN$. Since
$X\in\cN$, also $X\circ Y\in\cN$, and $X\le X\circ Y$; as $\cL$ is an upper set of $\cN$, $X\circ Y\in\cL$. Since
$X$ vanishes on $X^0$, $(X\circ Y)|_{X^0}=Y|_{X^0}$, so $Y|_{X^0}\in\cO_X$. This proves $\cN|_{X^0}=\cO_X$. As
$X$ is a covector of $\cN$, its zero set is a flat by (O1), and the rank statement follows from (O2).
\end{proof}

\begin{lemma}\label{lem:rankbound}
Let $\cN$ be an OM on $E$ and $A_1,\dots,A_k\subseteq E$. For $j=2,\dots,k$ let
$C_j\subseteq A_j\cap(A_1\cup\dots\cup A_{j-1})$. Then
\[
r_\cN(A_1\cup\dots\cup A_k)\le r_\cN(A_1)+\sum_{j=2}^k\bigl(r_\cN(A_j)-r_\cN(C_j)\bigr).
\]
\end{lemma}
\begin{proof}
Put $U_j=A_1\cup\dots\cup A_j$. By submodularity and monotonicity of the rank function,
$r_\cN(U_j)\le r_\cN(U_{j-1})+r_\cN(A_j)-r_\cN(U_{j-1}\cap A_j)\le r_\cN(U_{j-1})+r_\cN(A_j)-r_\cN(C_j)$.
Induction on $j$ gives the claim.
\end{proof}

The next lemma says that, in rank at most $3$, an edge of a pseudoline arrangement has at most two endpoints.

\begin{lemma}\label{lem:twoends}
Let $\cN$ be an OM on $E$ with $r_\cN(E)\le3$, and let $u,e_1,e_2,e_3\in E$ be distinct with $r_\cN(\{u,e_1\})=2$.
There are no covectors $X,Y_1,Y_2,Y_3\in\cN$ such that $X_u=0$, $X_{e_j}\neq0$ for $j=1,2,3$, and for
$i=1,2,3$: $Y_i\le X$, $(Y_i)_u=(Y_i)_{e_i}=0$ and $(Y_i)_{e_j}\neq0$ for $j\neq i$.
\end{lemma}
\begin{proof}
Suppose such covectors exist and put $s_j=X_{e_j}$. Since $Y_i\le X$, we have $(Y_i)_{e_j}=s_j$ for $j\ne i$.

The separator $S(Y_1,-Y_2)$ contains $e_3$, since $(Y_1)_{e_3}=s_3$ and $(-Y_2)_{e_3}=-s_3$, and it does not
contain $u,e_1,e_2$, since one of the two vectors vanishes there. Strong elimination gives $Z\in\cN$ with
$Z_{e_3}=0$, $Z_u=0$, $Z_{e_1}=(Y_1\circ-Y_2)_{e_1}=-s_1$ and $Z_{e_2}=(Y_1\circ-Y_2)_{e_2}=s_2$.

Next, $S(Z,Y_3)$ contains $e_1$, since $Z_{e_1}=-s_1$ and $(Y_3)_{e_1}=s_1$, and it does not contain
$u,e_2,e_3$: both vectors vanish at $u$ and $e_3$, and both equal $s_2$ at $e_2$. Strong elimination gives
$W\in\cN$ with $W_u=W_{e_1}=W_{e_3}=0$ and $W_{e_2}=s_2\neq0$.

By (O1), $Y_1^0$ is a flat. It contains $u$ and $e_1$ but not $e_3$, so $e_3\notin\cl_\cN(\{u,e_1\})$, and
hence $r_\cN(\{u,e_1,e_3\})=r_\cN(\{u,e_1\})+1=3\ge r_\cN(E)$. So $\{u,e_1,e_3\}$ spans the underlying
matroid, and the flat $W^0\supseteq\{u,e_1,e_3\}$ is all of $E$. This contradicts $W_{e_2}\neq0$.
\end{proof}

\subsection{The counterexamples}

\begin{figure}[t]
\centering
\begin{tabular}{@{}c@{\qquad}c@{}}
\begin{tikzpicture}[scale=1.25,tope/.style={circle,draw=black,fill=black,inner sep=1.15pt},otope/.style={circle,draw=black,fill=white,inner sep=1.3pt,line width=0.6pt}]
\fill[black!7] (-1.200,-0.400) -- (0.000,-0.800) -- (1.200,-0.800) -- (2.400,-0.400) -- (1.200,0.000) -- (0.000,0.000) -- cycle;
\fill[black!7] (-2.100,0.600) -- (-1.200,-0.400) -- (0.000,0.000) -- (0.000,1.200) -- (-0.900,2.200) -- (-2.100,1.800) -- cycle;
\fill[black!7] (1.200,0.000) -- (2.400,-0.400) -- (3.300,0.600) -- (3.300,1.800) -- (2.100,2.200) -- (1.200,1.200) -- cycle;
\fill[black!16] (0.000,0.000) -- (1.200,0.000) -- (1.200,1.200) -- (0.000,1.200) -- cycle;
\fill[black!16] (-0.900,2.200) -- (0.000,1.200) -- (1.200,1.200) -- (0.300,2.200) -- cycle;
\fill[black!16] (0.000,1.200) -- (1.200,1.200) -- (2.100,2.200) -- (0.900,2.200) -- cycle;
\draw[cu,line width=1.3pt] (0.000,0.000)--(1.200,0.000);
\draw[cc,line width=1.3pt] (0.000,0.000)--(0.000,1.200);
\draw[cb,line width=1.3pt] (0.000,0.000)--(-1.200,-0.400);
\draw[cc,line width=1.3pt] (1.200,0.000)--(1.200,1.200);
\draw[ca,line width=1.3pt] (1.200,0.000)--(2.400,-0.400);
\draw[cw,line width=1.3pt] (0.000,1.200)--(0.900,2.200);
\draw[cv,line width=1.3pt] (0.000,1.200)--(-0.900,2.200);
\draw[cu,line width=3.4pt] (0.000,1.200)--(1.200,1.200);
\draw[cu,line width=1.3pt] (0.900,2.200)--(2.100,2.200);
\draw[cu,line width=1.3pt] (-0.900,2.200)--(0.300,2.200);
\draw[cb,line width=1.3pt] (-0.900,2.200)--(-2.100,1.800);
\draw[cw,line width=1.3pt] (1.200,1.200)--(2.100,2.200);
\draw[cv,line width=1.3pt] (1.200,1.200)--(0.300,2.200);
\draw[ca,line width=1.3pt] (2.100,2.200)--(3.300,1.800);
\draw[cv,line width=1.3pt] (-1.200,-0.400)--(-2.100,0.600);
\draw[ca,line width=1.3pt] (-1.200,-0.400)--(0.000,-0.800);
\draw[cc,line width=1.3pt] (-2.100,0.600)--(-2.100,1.800);
\draw[cw,line width=1.3pt] (2.400,-0.400)--(3.300,0.600);
\draw[cb,line width=1.3pt] (2.400,-0.400)--(1.200,-0.800);
\draw[cc,line width=1.3pt] (3.300,0.600)--(3.300,1.800);
\draw[cu,line width=1.3pt] (0.000,-0.800)--(1.200,-0.800);
\node[tope] at (0.000,0.000) {};
\node[tope] at (1.200,0.000) {};
\node[tope] at (0.000,1.200) {};
\node[tope] at (0.900,2.200) {};
\node[tope] at (-0.900,2.200) {};
\node[tope] at (1.200,1.200) {};
\node[tope] at (2.100,2.200) {};
\node[tope] at (0.300,2.200) {};
\node[tope] at (-1.200,-0.400) {};
\node[tope] at (-2.100,0.600) {};
\node[tope] at (-2.100,1.800) {};
\node[tope] at (2.400,-0.400) {};
\node[tope] at (3.300,0.600) {};
\node[tope] at (3.300,1.800) {};
\node[tope] at (0.000,-0.800) {};
\node[tope] at (1.200,-0.800) {};
\node[font=\footnotesize,text=black!70] at (0.600,-0.400) {$abu$};
\node[font=\footnotesize,text=black!70] at (-1.050,0.900) {$bcv$};
\node[font=\footnotesize,text=black!70] at (2.250,0.900) {$acw$};
\node[font=\footnotesize,text=black!70] at (0.600,0.600) {$cu$};
\node[font=\footnotesize,text=black!70] at (0.030,1.750) {$uv$};
\node[font=\footnotesize,text=black!70] at (1.170,1.750) {$uw$};
\node[font=\small] at (0.600,0.980) {$X$};
\end{tikzpicture} & \begin{tikzpicture}[scale=0.95,tope/.style={circle,draw=black,fill=black,inner sep=1.15pt},otope/.style={circle,draw=black,fill=white,inner sep=1.3pt,line width=0.6pt}]
\clip (-1.75,-1.35) rectangle (5.75,4.45);
\draw[ca!35,line width=0.7pt] (-2.200,-3.300)--(6.200,9.300);
\draw[cb!35,line width=0.7pt] (-2.200,-0.000)--(6.200,-0.000);
\draw[cc!35,line width=0.7pt] (-2.200,9.300)--(6.200,-3.300);
\draw[cu!35,line width=0.7pt] (-2.200,-1.100)--(6.200,3.100);
\draw[cv!35,line width=0.7pt] (-2.200,3.100)--(6.200,-1.100);
\draw[cw!35,line width=0.7pt] (2.000,-2.000)--(2.000,5.000);
\node[ca,font=\small,anchor=north west,inner sep=2pt] at (2.87,4.30) {$a$};
\node[cb,font=\small,anchor=south,inner sep=2pt] at (5.60,0.00) {$b$};
\node[cc,font=\small,anchor=north east,inner sep=2pt] at (1.13,4.30) {$c$};
\node[cu,font=\small,anchor=south east,inner sep=2pt] at (5.60,2.80) {$u$};
\node[cv,font=\small,anchor=south west,inner sep=2pt] at (-1.60,2.80) {$v$};
\node[cw,font=\small,anchor=south west,inner sep=2pt] at (2.00,-1.30) {$w$};
\fill[black!6] (-1.333,-0.333) -- (-1.161,-0.978) -- (0.715,-0.856) -- (1.333,0.333) -- (1.000,0.833) -- (-0.833,1.250) -- cycle;
\fill[black!6] (2.667,0.333) -- (3.285,-0.856) -- (5.161,-0.978) -- (5.333,-0.333) -- (4.833,1.250) -- (3.000,0.833) -- cycle;
\fill[black!6] (-0.047,3.317) -- (1.667,1.833) -- (2.333,1.833) -- (4.047,3.317) -- (2.356,4.067) -- (1.644,4.067) -- cycle;
\fill[black!14] (1.000,0.833) -- (1.333,0.333) -- (2.667,0.333) -- (3.000,0.833) -- (2.333,1.833) -- (1.667,1.833) -- cycle;
\draw[cw,line width=1.3pt] (3.000,0.833)--(2.224,0.991);
\draw[cv,line width=1.3pt] (3.000,0.833)--(2.667,0.333);
\draw[cu,line width=1.3pt] (3.000,0.833)--(2.333,1.833);
\draw[cc,line width=1.3pt] (3.000,0.833)--(4.833,1.250);
\draw[cv,line width=1.3pt] (2.224,0.991)--(1.333,0.333);
\draw[cu,line width=1.3pt] (2.224,0.991)--(1.667,1.833);
\draw[cw,line width=1.3pt] (2.667,0.333)--(1.333,0.333);
\draw[cu,line width=1.3pt] (2.667,0.333)--(1.776,0.991);
\draw[cb,line width=1.3pt] (2.667,0.333)--(3.285,-0.856);
\draw[cu,line width=1.3pt] (1.333,0.333)--(1.000,0.833);
\draw[cb,line width=1.3pt] (1.333,0.333)--(0.715,-0.856);
\draw[cw,line width=1.3pt] (2.333,1.833)--(1.667,1.833);
\draw[cv,line width=1.3pt] (2.333,1.833)--(1.776,0.991);
\draw[cc,line width=1.3pt] (2.333,1.833)--(4.047,3.317);
\draw[cv,line width=1.3pt] (1.667,1.833)--(1.000,0.833);
\draw[ca,line width=1.3pt] (1.667,1.833)--(-0.047,3.317);
\draw[cw,line width=1.3pt] (1.776,0.991)--(1.000,0.833);
\draw[ca,line width=1.3pt] (1.000,0.833)--(-0.833,1.250);
\draw[cu,line width=1.3pt] (4.833,1.250)--(4.047,3.317);
\draw[cb,line width=1.3pt] (4.833,1.250)--(5.333,-0.333);
\draw[ca,line width=1.3pt] (4.047,3.317)--(2.356,4.067);
\draw[cw,line width=1.3pt] (3.285,-0.856)--(0.715,-0.856);
\draw[cc,line width=1.3pt] (3.285,-0.856)--(5.161,-0.978);
\draw[ca,line width=1.3pt] (0.715,-0.856)--(-1.161,-0.978);
\draw[cv,line width=1.3pt] (5.333,-0.333)--(5.161,-0.978);
\draw[cv,line width=1.3pt] (-0.047,3.317)--(-0.833,1.250);
\draw[cc,line width=1.3pt] (-0.047,3.317)--(1.644,4.067);
\draw[cb,line width=1.3pt] (-0.833,1.250)--(-1.333,-0.333);
\draw[cw,line width=1.3pt] (2.356,4.067)--(1.644,4.067);
\draw[cu,line width=1.3pt] (-1.161,-0.978)--(-1.333,-0.333);
\node[tope] at (3.000,0.833) {};
\node[otope] at (2.224,0.991) {};
\node[tope] at (2.667,0.333) {};
\node[tope] at (1.333,0.333) {};
\node[tope] at (2.333,1.833) {};
\node[tope] at (1.667,1.833) {};
\node[otope] at (1.776,0.991) {};
\node[tope] at (1.000,0.833) {};
\node[tope] at (4.833,1.250) {};
\node[tope] at (4.047,3.317) {};
\node[tope] at (3.285,-0.856) {};
\node[tope] at (0.715,-0.856) {};
\node[tope] at (5.333,-0.333) {};
\node[tope] at (5.161,-0.978) {};
\node[tope] at (-0.047,3.317) {};
\node[tope] at (-0.833,1.250) {};
\node[tope] at (2.356,4.067) {};
\node[tope] at (1.644,4.067) {};
\node[tope] at (-1.161,-0.978) {};
\node[tope] at (-1.333,-0.333) {};
\node[font=\footnotesize,text=black!70] at (-0.297,0.042) {$abu$};
\node[font=\footnotesize,text=black!70] at (4.297,0.042) {$bcv$};
\node[font=\footnotesize,text=black!70] at (2.000,3.422) {$acw$};
\end{tikzpicture}\\[2pt]
(a) $R_6$ & (b) $T_6$\\[6pt]
\multicolumn{2}{c}{\begin{tikzpicture}\draw[ca,line width=1.3pt] (0*0.9,0)--(0*0.9+0.45,0) node[right,black,font=\small] {$a$};\draw[cb,line width=1.3pt] (1*0.9,0)--(1*0.9+0.45,0) node[right,black,font=\small] {$b$};\draw[cc,line width=1.3pt] (2*0.9,0)--(2*0.9+0.45,0) node[right,black,font=\small] {$c$};\draw[cu,line width=1.3pt] (3*0.9,0)--(3*0.9+0.45,0) node[right,black,font=\small] {$u$};\draw[cv,line width=1.3pt] (4*0.9,0)--(4*0.9+0.45,0) node[right,black,font=\small] {$v$};\draw[cw,line width=1.3pt] (5*0.9,0)--(5*0.9+0.45,0) node[right,black,font=\small] {$w$};\end{tikzpicture}}
\end{tabular}
\caption{The tope graphs of $R_6$ and $T_6$. An edge has the colour and line style of the element whose sign changes
along it, and the shaded regions are the faces of the cocircuits, labelled by their zero sets. (a)~The thick edge
is the covector $X$; it lies in the squares $cu$, $uv$ and $uw$, where $uv$ and $uw$ are drawn overlapping but share
only this edge. (b)~The darker hexagon together with the two white topes is the cube face of $Y$.}
\label{fig:topegraphs}
\end{figure}
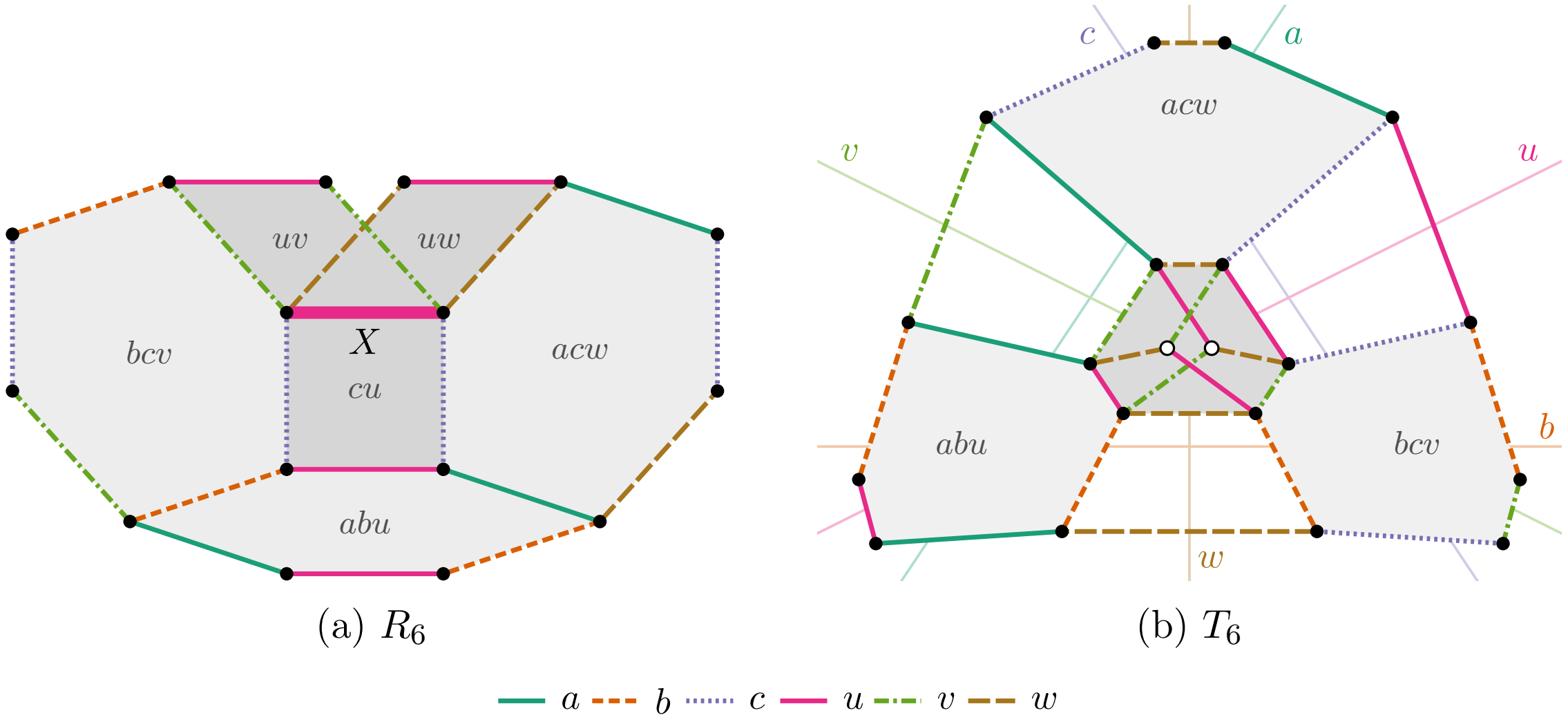

\begin{definition}\label{def:examples}
Let $E=\{a,b,c,u,v,w\}$, ordered as listed. A sign vector $X\in\{+,-,0\}^E$ is written as the word
$X_aX_bX_cX_uX_vX_w$; for example $\sv{++{-}0++}$ is the sign vector with $X_a=X_b=+$, $X_c=-$, $X_u=0$ and
$X_v=X_w=+$. We define:
\begin{itemize}
\item $R_6$ and $T_6$ are the sets of sign vectors on $E$ with the cocircuits of Table~\ref{tab:cocircuits} and the
tope graphs of Figure~\ref{fig:topegraphs}; their $43$ and $63$ sign vectors are listed in full in Tables~\ref{tab:R6}
and~\ref{tab:T6} of Appendix~\ref{app:covectors};
\item the three \emph{pencils} are the sets $A_1=\{a,b,u\}$, $A_2=\{b,c,v\}$ and $A_3=\{a,c,w\}$;
\item in $T_6$: the sign vectors
\[
H_1=\sv{00+0{-}{-}},\quad H_2=\sv{+00+0+},\quad H_3=\sv{0+0{-}+0},\qquad Y=\sv{+++000};
\]
\item in $R_6$: the sign vectors
\[
H'_1=\sv{00+0++},\quad H'_2=\sv{+00+0+},\quad H'_3=\sv{0+0{-}+0},
\]
\[
X=\sv{++{-}0++},\quad Q_v=\sv{++{-}00+},\quad Q_w=\sv{++{-}0+0},\quad Q_c=\sv{++00++}.
\]
\end{itemize}
\end{definition}

\begin{lemma}\label{lem:data}
$R_6$ and $T_6$ are simple COMs on $E$, of rank $2$ and $3$. Their cocircuits, the zero sets of the cocircuits and
the face OMs with their underlying matroids are as in Table~\ref{tab:cocircuits}. Moreover, $X\in R_6$ and
$Q_v,Q_w,Q_c\le X$.
\end{lemma}
\begin{proof}
The axioms (FS) and (SE), the conditions (N1) and (N2) and the data of Table~\ref{tab:cocircuits} can be checked
directly from Figure~\ref{fig:topegraphs} and Tables~\ref{tab:R6} and~\ref{tab:T6}; we also verified them by
computer. The relations $Q_v,Q_w,Q_c\le X$ can be read off from the words.
\end{proof}

\begin{table}[ht]
\centering
\begin{tabular}{@{}llllll@{}}
\toprule
COM & name & cocircuit & zero set & face OM & underlying matroid \\
\midrule
$R_6$ & $H'_1$ & \sv{00+0++} & $A_1=\{a,b,u\}$ & hexagon & $U_{2,3}$\\
      & $H'_2$ & \sv{+00+0+} & $A_2=\{b,c,v\}$ & hexagon & $U_{2,3}$\\
      & $H'_3$ & \sv{0+0{-}+0} & $A_3=\{a,c,w\}$ & hexagon & $U_{2,3}$\\
      & $Q_v$ & \sv{++{-}00+} & $\{u,v\}$ & square & free\\
      & $Q_w$ & \sv{++{-}0+0} & $\{u,w\}$ & square & free\\
      & $Q_c$ & \sv{++00++} & $\{c,u\}$ & square & free\\
\midrule
$T_6$ & $H_1$ & \sv{00+0{-}{-}} & $A_1=\{a,b,u\}$ & hexagon & $U_{2,3}$\\
      & $H_2$ & \sv{+00+0+} & $A_2=\{b,c,v\}$ & hexagon & $U_{2,3}$\\
      & $H_3$ & \sv{0+0{-}+0} & $A_3=\{a,c,w\}$ & hexagon & $U_{2,3}$\\
      &  & \sv{++00++} & $\{c,u\}$ & square & free\\
      &  & \sv{+0++{-}0} & $\{b,w\}$ & square & free\\
      &  & \sv{0++{-}0{-}} & $\{a,v\}$ & square & free\\
      & $Y$ & \sv{+++000} & $\{u,v,w\}$ & cube & free\\
\bottomrule
\end{tabular}
\caption{The cocircuits of $R_6$ and $T_6$ and their face OMs.}
\label{tab:cocircuits}
\end{table}

\subsection{Proof of Theorem~\ref{thm:A}}

Both proofs start from the same rank bound, which comes from the three pencils.

\begin{lemma}\label{lem:rank3}
Let $L$ be $R_6$ or $T_6$, and let $\cN$ be a hull of $L$. Then $r_\cN(E)\le3$.
\end{lemma}
\begin{proof}
Write $r=r_\cN$ and $\cl=\cl_\cN$. For $j=1,2,3$, $L$ has a cocircuit $H$ with zero set $A_j$ whose face OM $\cO_H$
has underlying matroid $U_{2,3}$ on $A_j$, namely $H_j$ for $T_6$ and $H'_j$ for $R_6$ (Lemma~\ref{lem:data}). By
Lemma~\ref{lem:face}, $r(S)=r_{\cO_H}(S)$ for every $S\subseteq A_j$, so every element of $A_j$ lies in the closure of
the other two. Hence
\[
u\in\cl\{a,b\},\qquad v\in\cl\{b,c\},\qquad w\in\cl\{a,c\},
\]
so $E=\cl\{a,b,c\}$ and $r(E)\le3$.
\end{proof}

\begin{theorem}\label{thm:T6}
$T_6$ has no hull. Hence $T_6$ is not a fiber of any OM.
\end{theorem}
\begin{proof}
Suppose that $\cN$ is a hull of $T_6$. So $\cN$ is an OM on $E$, $T_6\subseteq\cN$, and $T_6$ is an upper set of
$\cN$. Write $r=r_\cN$ and $\cl=\cl_\cN$. By Lemma~\ref{lem:rank3}, $r(E)\le3$.

The cocircuit $Y=\sv{+++000}$ has zero set $Y^0=\{u,v,w\}$, and its face OM has free underlying matroid on
$\{u,v,w\}$ (Lemma~\ref{lem:data}). By Lemma~\ref{lem:face}, $r(\{u,v,w\})=3$. Since $r(E)\le3$, the set
$\{u,v,w\}$ spans the underlying matroid of $\cN$, that is, $\cl(\{u,v,w\})=E$. On the other hand
$Y\in T_6\subseteq\cN$, so $Y^0$ is a flat by Lemma~\ref{lem:face}, and $Y^0=\cl(Y^0)=E$. This contradicts $Y_a=+$.

Hence $T_6$ has no hull. If $T_6=\fib_F(\cM)$ for an OM $\cM$, then $\cM|_E$ would be a hull of $T_6$
(Lemma~\ref{lem:hull}); so $T_6$ is not a fiber of any OM.
\end{proof}

\begin{theorem}\label{thm:R6}
$R_6$ has no hull. Hence $R_6$ is not a fiber of any OM.
\end{theorem}
\begin{proof}
Suppose that $\cN$ is a hull of $R_6$, and write $r=r_\cN$. By Lemma~\ref{lem:rank3}, $r(E)\le3$. The cocircuit
$Q_v=\sv{++{-}00+}$ has zero set $\{u,v\}$ and a face OM with free underlying matroid (Lemma~\ref{lem:data}), so
$r(\{u,v\})=2$ by Lemma~\ref{lem:face}.

We apply Lemma~\ref{lem:twoends} to $\cN$, the element $u$ and $(e_1,e_2,e_3)=(v,w,c)$; its hypotheses
$r(E)\le3$ and $r(\{u,e_1\})=r(\{u,v\})=2$ hold. Take the covectors
\[
X=\sv{++{-}0++},\qquad Y_1=Q_v=\sv{++{-}00+},\qquad Y_2=Q_w=\sv{++{-}0+0},\qquad Y_3=Q_c=\sv{++00++}
\]
of $R_6\subseteq\cN$. Then:
\begin{itemize}
\item $X_u=0$, and $X_v=X_w=+$, $X_c=-$ are nonzero;
\item $Y_1,Y_2,Y_3\le X$ (Lemma~\ref{lem:data});
\item $(Y_1)_u=(Y_1)_v=0$, while $(Y_1)_w=+$ and $(Y_1)_c=-$;
\item $(Y_2)_u=(Y_2)_w=0$, while $(Y_2)_v=+$ and $(Y_2)_c=-$;
\item $(Y_3)_u=(Y_3)_c=0$, while $(Y_3)_v=(Y_3)_w=+$.
\end{itemize}
These are exactly covectors $X,Y_1,Y_2,Y_3$ as excluded by Lemma~\ref{lem:twoends}, a contradiction.

Hence $R_6$ has no hull, and by Lemma~\ref{lem:hull} it is not a fiber of any OM.
\end{proof}

\begin{corollary}\label{cor:topegraph}
Let $\cL\in\{R_6,T_6\}$. The tope graph of $\cL$ is not isomorphic to a convex subgraph of the tope graph of any
simple OM.
\end{corollary}
\begin{proof}
If it were, $\cL$ would be a fiber of an OM by Lemma~\ref{lem:convexfiber}, contradicting Theorems~\ref{thm:T6}
and~\ref{thm:R6}.
\end{proof}

\begin{corollary}\label{cor:product}
Let $\cL\in\{R_6,T_6\}$ and let $\cL'$ be any COM on a set $E'$ disjoint from $E$. Then the product
$\cL\times\cL'=\{(X,X'):X\in\cL,\ X'\in\cL'\}$ is a COM that is not a fiber of any OM. In particular, taking for
$\cL'$ the Boolean OM $\{+,-,0\}^k$ gives simple COMs of every rank at least $2$ that are not fibers of OMs and
whose tope graphs are not convex subgraphs of tope graphs of simple OMs. Their faces are realizable, but in general
not uniform.
\end{corollary}
\begin{proof}
The product satisfies (FS) componentwise. For (SE), if $e\in S((X,X'),(Y,Y'))$ lies in $E$, eliminate in $\cL$ to
get $Z$ and take $(Z,X'\circ Y')$; symmetrically for $e\in E'$. Suppose $\cL\times\cL'=\fib_F(\cM)$ for an OM
$\cM$ on $E\sqcup E'\sqcup F$. The deletion $\cM|_{E\sqcup F}$ consists of the restrictions of the covectors of
$\cM$, so
\[
\fib_F(\cM|_{E\sqcup F})=\{Y|_E:Y\in\cM,\ Y_F=+\}=\{X:(X,X')\in\cL\times\cL'\}=\cL,
\]
as $\cL'\neq\emptyset$. This contradicts Theorems~\ref{thm:T6} and~\ref{thm:R6}. The product with $\{+,-,0\}^k$ is
simple, has rank $\operatorname{rk}\cL+k$, and its tope graph is not a convex subgraph of the tope graph of a simple
OM by Lemma~\ref{lem:convexfiber}. Its faces are the direct sums of the faces of $\cL$ with Boolean OMs; they are
realizable, and a direct sum with a nontrivial Boolean OM is uniform only if the face of $\cL$ is Boolean, so for
example $U_{2,3}\oplus U_{1,1}$ occurs and is not uniform.
\end{proof}

\begin{proof}[Proof of Theorem~\ref{thm:A}]
Lemma~\ref{lem:data} gives the properties of $R_6$ and $T_6$. They are not fibers of OMs by Theorems~\ref{thm:T6}
and~\ref{thm:R6}, also not in the sense of~\cite{BCK} (Section~\ref{sec:fibers}). Their tope graphs are not convex
subgraphs of tope graphs of simple OMs by Corollary~\ref{cor:topegraph}. The products with cubes are treated in
Corollary~\ref{cor:product}.
\end{proof}

\begin{remark}[Why the examples are not fibers]\label{rem:geometry}
The proofs above are combinatorial, but both obstructions have a geometric picture; the tope graphs are shown in
Figure~\ref{fig:topegraphs}. In both examples the pencils $A_1,A_2,A_3$ are three lines through each corner of a
triangle $a,b,c$. A closure argument shows that these pencils force every hull to have rank at most $3$
(Lemma~\ref{lem:rank3}), so a hull would be an arrangement of pseudolines in the
projective plane. Each example contains a feature that no pseudoline arrangement has.
\begin{itemize}
\item $T_6$ is the set of sign vectors of the points of the open slab $\mathbb R^2\times(-\frac13,\frac13)$ with
respect to the affine functions
\[
a=3x-2y,\quad b=y,\quad c=12-3x-2y,\quad u=x-2y,\quad v=x+2y-4
\]
and the twisted function $w=(x-2)+z(y-3)$. For each fixed $z$ the six zero sets are lines: $a,b,c$ bound a
triangle with corners $(0,0)$, $(4,0)$, $(2,3)$, and $u$, $v$, $w$ pass through these corners. Each horizontal
section is a planar line arrangement, consistent with rank $3$. But $u$ and $v$ meet at $(2,1)$, and $w$ passes
through $(2,1)$ only at $z=0$: passing through $z=0$ flips the small triangle of $u,v,w$. This triple point is the
cocircuit $Y$, and its face is a cube, so $u,v,w$ meet transversally there, like the coordinate planes of
$\mathbb R^3$. That is a $3$-dimensional event: in a pseudoline arrangement the lines through a point form a set of
rank $2$, never $3$. The section changes combinatorial type only at
$z\in\{0,\pm\frac23,\pm2\}$, so $T_6$ is the union of the covector sets of the three line arrangements at
$z=-\frac16,0,\frac16$.
\item $R_6$ has the same triangle and pencils; the following picture is schematic, as $R_6$ has no realization. The line $u$ leaves the corner $ab$, crosses $c$, and then branches
into two half-lines, one crossing $v$ and one crossing $w$. So the segment of $u$ with covector $X=\sv{++{-}0++}$
has three ends, the cocircuits $Q_c$, $Q_v$ and $Q_w$ where it meets $c$, $v$ and $w$; in the tope graph, this edge
lies in three squares. A segment of a pseudoline has only two ends (Lemma~\ref{lem:twoends}).
\end{itemize}
\end{remark}

\begin{remark}[Minimality]\label{rem:minimality}
Six is the smallest number of elements of a simple COM that is not a fiber of an OM. We checked this by computer.
We generated all simple COMs on at most $5$ elements, up to permutation and reorientation of the ground set, by one-element extensions; there are $1,2,7,43$ and $1476$
classes on $1,\dots,5$ elements. For each class $\cL$, a computer search, mostly by SAT, found an OM $\cM$ with
$\fib_F(\cM)=\cL$, and each such $\cM$ was verified independently of the search: its chirotope satisfies the
chirotope axioms, and its covectors give exactly the fiber $\cL$.
\end{remark}

\section{Gated amalgams of fibers}\label{sec:amalgams}

Bandelt, Chepoi and Knauer showed that every semisimple COM is obtained from its maximal faces, which are OMs, by
successive COM amalgamations, gluings of two COMs along a common sub-COM~\cite[Section~8, Corollary~2]{BCK}. An OM is
a fiber of itself, so by Theorem~\ref{thm:A} this gluing does not preserve fibers. A natural restriction is to glue
only along gated subgraphs of the tope graphs. As we will see in Section~\ref{sec:embedding}, this suffices when the
pieces are Cayley graphs of finite Coxeter groups (Theorem~\ref{thm:C}), but not in general: we glue two oriented matroids along a common face and show that the
resulting COM, whose tope graph is the gated amalgam of the two tope graphs, need not be a fiber. Both oriented
matroids are realizable, and the proof uses only rank inequalities in matroids. With more pieces the rank can be
lowered to $3$: in Appendix~\ref{app:theta} we give a COM $\Theta$ whose tope graph is obtained from the tope graphs
of six realizable oriented matroids of rank $3$ by repeated gated amalgamation, and which is not a fiber
(Proposition~\ref{prop:theta}).

\subsection{Amalgams of two oriented matroids along a face}

We consider gated amalgams. In a simple COM $\cL$, the topes above a covector $X$ form a gated subgraph of $G(\cL)$,
with gate $X\circ T$ for a tope $T$: if $T'\ge X$ is a tope, the elements separating $T$ from $X\circ T$ are those of
$S(T,T')$ in $\supp X$, and the others separate $X\circ T$ from $T'$. By the following lemma, a gated amalgam of two
tope graphs of OMs is always along a face of each.

\begin{lemma}\label{lem:gatedface}
The gated subgraphs of the tope graph of a simple OM $\cM$ on $E$ are exactly the subgraphs induced by the topes of its
faces, that is, by the sets $\{X\circ T: T\text{ a tope of }\cM\}$ with $X\in\cM$.
\end{lemma}
\begin{proof}
For $X\in\cM$ the topes of $F(X)$ form a gated set, as we have just seen. Conversely, let $K$ be gated, let $A$ be the set of elements that are constant on $K$, and reorient $\cM$
on $A$ so that these constant signs are $+$. Let $X$ be $+$ on $A$ and $0$ elsewhere. For $e\notin A$, $K$ has
topes of both signs at $e$, so the gate of a tope $T$ agrees with $T$ at $e$; that is, the gate is $X\circ T$. By
Lemma~\ref{lem:convexfiber}, $\fib_A(\cM)$ is a simple COM whose topes are the restrictions of the topes in $K$ to
$E\setminus A$. These are the restrictions of the topes $X\circ T$, hence of all topes of $\cM$, so they are the
topes of the simple OM $\cM|_{E\setminus A}$. A simple COM is determined by its topes~\cite[Proposition~1]{BCK}, so
$\fib_A(\cM)=\cM|_{E\setminus A}$ contains $0$, that is, $X\in\cM$. Finally, $K$ consists of topes above $X$, and
every tope $T\ge X$ is its own gate $X\circ T$, so $K$ is the set of topes of $F(X)$.
\end{proof}

Throughout this section, $F,P_1,P_2$ are pairwise disjoint finite sets with $P_1,P_2\neq\emptyset$, and
$E_i=F\sqcup P_i$, $E=F\sqcup P_1\sqcup P_2$. So $F=E_1\cap E_2$ is the set of common elements of the two oriented
matroids that we glue; it is not related to the face $F(X)$ of a covector $X$. For a sign vector $X$ on $E_1$ and a sign vector $\tau$ on $P_2$ we write $X\oplus\tau$
for the sign vector on $E$ that agrees with $X$ on $E_1$ and with $\tau$ on $P_2$; similarly $\tau\oplus Y$ for $\tau$
on $P_1$ and $Y$ on $E_2$.

\begin{definition}\label{def:omamalgam}
For $i=1,2$ let $\cN_i$ be an OM on $E_i$, with $\cN_1|_F=\cN_2|_F$, and let $W_i\in\cN_i$ be a covector with zero
set $F$. Put $\sigma_i=W_i|_{P_i}$, a sign vector of full support on $P_i$. The \emph{amalgam} of $(\cN_1,W_1)$ and
$(\cN_2,W_2)$ is
\[
\cL=\{X\oplus\sigma_2:X\in\cN_1\}\cup\{\sigma_1\oplus Y:Y\in\cN_2\}.
\]
\end{definition}

\begin{lemma}\label{lem:omamalgam}
The amalgam $\cL$ of simple oriented matroids $\cN_1,\cN_2$ as in Definition~\ref{def:omamalgam} is a simple COM. Its
cocircuits are $V_1=0_{E_1}\oplus\sigma_2$ and $V_2=\sigma_1\oplus0_{E_2}$, with face OMs $\cO_{V_i}=\cN_i$, and
$G(\cL)$ is the gated amalgam of the tope graphs of these two faces, copies of $G(\cN_1)$ and $G(\cN_2)$ glued along
the topes above $W_1$ and $W_2$.
\end{lemma}
\begin{proof}
For $Y\in\cN_2$ choose $Z\in\cN_1$ with $Z|_F=Y|_F$; then $(\sigma_1\oplus Y)|_{E_1}=W_1\circ Z\in\cN_1$. By
symmetry, all restrictions $Z|_{E_i}$, $Z\in\cL$, lie in $\cN_i$. For $Z=X\oplus\sigma_2$ and $Z'\in\cL$ we get
$Z\circ-Z'=(X\circ-Z'|_{E_1})\oplus\sigma_2\in\cL$, which is (FS). For (SE), let $e\in S(Z,Z')$. If $e\in E_1$
and one of $Z,Z'$ has the form $X\oplus\sigma_2$, eliminate $e$ between $Z|_{E_1}$ and $Z'|_{E_1}$ in $\cN_1$ and
append $\sigma_2$. This is correct on $P_2\setminus S(Z,Z')$, where one of $Z,Z'$ equals $\sigma_2$ and the other is
$0$ or agrees with it, so $Z\circ Z'$ equals $\sigma_2$ there. Symmetrically if $e\in E_2$ and one of $Z,Z'$ has the
form $\sigma_1\oplus Y$. This covers all cases: two vectors of the second form agree on $P_1$, so $e\in P_1$ forces
one of the first form, likewise for $P_2$, and for $e\in F$ use the form of $Z$. Simplicity is inherited from $\cN_1$ and
$\cN_2$; for $e\in P_1$, $f\in P_2$ use the topes $T\oplus\sigma_2$, which take both signs at $e$ and one sign at $f$.

Every element of $\cL$ is above $V_1$ or above $V_2$, and these two are incomparable and nonzero, so they are
the cocircuits; the elements above $V_i$ restrict onto $\cN_i$. By the remark before Lemma~\ref{lem:gatedface}, the
topes above $V_1$ and those above $V_2$ form gated subgraphs. They cover $G(\cL)$, and they meet in the topes with
$\sigma_1$ on $P_1$ and $\sigma_2$ on $P_2$, which restrict to the topes of $\cN_i$ above $W_i$.
\end{proof}

\begin{lemma}\label{lem:amalgamhull}
Let $\cL$ be the amalgam of simple oriented matroids $\cN_1,\cN_2$ on $E_1,E_2$ as in
Definition~\ref{def:omamalgam}, with $\cN_1,\cN_2$ of rank $r_1,r_2$ and with $\cN_1|_F=\cN_2|_F$ of rank $r_F$, where
$F=E_1\cap E_2$.
Every hull $\cN$ of $\cL$ satisfies $\cN|_{E_i}=\cN_i$, each $E_i$ is a flat of $\cN$, and
$r_1<r_\cN(E)\le r_1+r_2-r_F$.
\end{lemma}
\begin{proof}
By Lemma~\ref{lem:face} and Lemma~\ref{lem:omamalgam}, $\cN|_{E_i}=\cO_{V_i}=\cN_i$ and $E_i=V_i^0$ is a flat of
$\cN$. The upper bound is Lemma~\ref{lem:rankbound} with $A_1=E_1$, $A_2=E_2$, $C_2=F$, and the lower bound holds
because the flat $E_1$ is not all of $E$.
\end{proof}

\subsection{An amalgam that is not a fiber}

We now define two realizable oriented matroids $\cN_1$ and $\cN_2$ of rank $4$ whose amalgam along a common face is
not a fiber. We describe them by points of $\mathbb R^3$, a point $p$ standing
for the vector $(p,1)\in\mathbb R^4$ (Section~\ref{sec:coms}). So the covectors record, for every affine plane of
$\mathbb R^3$, which points lie on it and on which side the others lie, and in the underlying matroid a set of
points has rank $2$ if it is collinear and rank at most $3$ if it is coplanar. Let
\[
\begin{gathered}
p_1=(-1,0,0),\quad p_2=(1,0,0),\quad p_3=(0,-1,0),\quad p_4=(0,2,0),\\
p_5=(1,1,0),\quad p_6=(-1,-1,0),\quad p_7=(0,0,1),\quad p_8=(0,0,2),
\end{gathered}
\]
and let $\cN_1$ be the oriented matroid of $p_1,\dots,p_8$ on $E_1=\{1,\dots,8\}$. Let $\cN_2$ be the oriented
matroid on $E_2=\{1,\dots,6,9,10\}$ of the same points, except that $p_5$ is replaced by $p_5'=(1,2,0)$ and $p_7,p_8$
are renamed $p_9,p_{10}$. So the common elements are $F=E_1\cap E_2=\{1,\dots,6\}$, and $P_1=\{7,8\}$, $P_2=\{9,10\}$. The two
oriented matroids differ as follows. In $\cN_1$ the lines $12$, $34$ and $56$ of the plane $z=0$ and the line $78$
all pass through the origin. In $\cN_2$ the lines $12$, $34$ and $9\,10$ still pass through the origin, but the line
$56$ does not.

Both oriented matroids are simple of rank $4$. In each of them the six points with index in $F$ span the plane
$z=0$, which contains no other point, so $F$ is a flat of rank $3$ in both. These six points are
$p_1,p_2,p_3,p_4,p_5,p_6$ in $\cN_1$ and $p_1,p_2,p_3,p_4,p_5',p_6$ in $\cN_2$. In both configurations no three points
are collinear, and the segment from $p_5$ to $p_5'$ crosses no line through two of the points $p_1,p_2,p_3,p_4,p_6$.
So every triple of points has the same orientation in both configurations, and $\cN_1|_F=\cN_2|_F$. Let $W_1$ and $W_2$ be the covectors given by the signs of the third coordinate; their zero set
is $F$, and they are $+$ on $P_1$ and on $P_2$. Let $\cL$ be the amalgam of $(\cN_1,W_1)$ and $(\cN_2,W_2)$
(Definition~\ref{def:omamalgam}).

\begin{theorem}\label{thm:gadget}
The amalgam $\cL$ is a simple COM of rank $4$ on $\{1,\dots,10\}$ with exactly two cocircuits, whose face OMs are
the realizable oriented matroids $\cN_1$ and $\cN_2$. It has no hull, so it is not a fiber of any oriented matroid.
\end{theorem}
\begin{proof}
The first statement is Lemma~\ref{lem:omamalgam}. Suppose that $\cN$ is a hull of $\cL$. By
Lemma~\ref{lem:amalgamhull}, with $r_1=r_2=4$ and $r_F=3$ for $F=\{1,\dots,6\}$, $\cN$ has rank $5$, $\cN|_{E_i}=\cN_i$, and $E_1$,
$E_2$ are flats. We claim that
contracting $9$ (Section~\ref{sec:matroid}) does not change the restriction to $E_1$, that is, $(\cN/9)|_{E_1}=\cN|_{E_1}=\cN_1$. As $E_1$ is a
flat, by (O1) there is $Z\in\cN$ with zero set $E_1$; in particular $Z_9\neq0$. Let $X\in\cN$ with $X_9\neq0$.
Replacing $Z$ by $-Z$ if necessary, we may assume $Z_9=-X_9$. Eliminating $9$ between $X$ and $Z$ by (SE) gives
$Y\in\cN$ with $Y_9=0$ and $Y|_{E_1}=(X\circ Z)|_{E_1}=X|_{E_1}$, since $X$ and $Z$ have no opposite signs on $E_1$.
This proves the claim, and symmetrically $(\cN/7)|_{E_2}=\cN_2$. Hence the
contraction $\cN'=\cN/\{7,9\}$, of rank $3$, satisfies
\[
\cN'|_{F\cup\{8\}}=\cN_1/7,\qquad\cN'|_{F\cup\{10\}}=\cN_2/9.
\]
The underlying matroids of $\cN_1/7$ and $\cN_2/9$ extend $U_{3,6}$ on $F$ by a point on the lines spanned by
$\{1,2\}$ and $\{3,4\}$, and only the first also on the line spanned by $\{5,6\}$. This is the configuration of
Example~1 of Poljak and Turz\'ik~\cite{PT}, see also~\cite[Example~4.6]{SS}, where the six common points in
addition form two lines of three points, and the following argument is theirs. We now argue in the underlying matroid of $\cN'$, with closure operator $\cl'$; we call its flats of rank $2$
\emph{lines}. The sets $\{1,2,7,8\}$, $\{3,4,7,8\}$ and $\{5,6,7,8\}$ have rank $3$ in $\cN_1$, as their points are
coplanar. So after contracting $7$ the element $8$ lies on the lines $\cl'(\{1,2\})$, $\cl'(\{3,4\})$ and
$\cl'(\{5,6\})$. In $\cN_2$ the sets $\{1,2,9,10\}$ and $\{3,4,9,10\}$ have rank $3$, but $\{5,6,9,10\}$ has rank $4$,
since the line $56$ misses the origin. So the element $10$ lies on $\cl'(\{1,2\})$ and $\cl'(\{3,4\})$ but not on
$\cl'(\{5,6\})$. The lines $\cl'(\{1,2\})$ and
$\cl'(\{3,4\})$ are distinct, as $\{1,2,3,4\}$ has rank $3$ in $\cN_1/7$, so their intersection has rank at most $1$.
It contains $8$ and $10$, and both have rank $1$ in $\cN'$, because $\{7,8\}$ has rank $2$ in $\cN_1$ and
$\{9,10\}$ has rank $2$ in $\cN_2$. So this intersection is a flat of rank $1$, equal to $\cl'(\{8\})$ and to
$\cl'(\{10\})$, and every flat that contains $8$ contains $10$. Hence $8\in\cl'(\{5,6\})$ gives
$10\in\cl'(\{5,6\})$, a contradiction. So $\cL$ has no hull, and it is not a
fiber by Lemma~\ref{lem:hull}.
\end{proof}

\begin{proof}[Proof of Theorem~\ref{thm:B}]
By Theorem~\ref{thm:gadget}, $\cL$ is a simple COM with exactly two cocircuits that is not a fiber, and by
Lemma~\ref{lem:omamalgam} its tope graph is the gated amalgam of copies of $G(\cN_1)$ and $G(\cN_2)$, with $102$ and
$104$ vertices, along the tope graph of $\cN_1|_F=\cN_2|_F$ with $F=\{1,\dots,6\}$, an orientation of $U_{3,6}$ with $32$ vertices. By
Lemma~\ref{lem:convexfiber}, $G(\cL)$ is not isomorphic to a convex subgraph of the tope graph of a simple OM.

For the second statement, let $\Theta$ be the COM of Appendix~\ref{app:theta}. By Proposition~\ref{prop:theta},
$\Theta$ is a simple COM that is not a fiber, and $G(\Theta)$ is obtained by five gated amalgamations from copies of
the tope graphs of six realizable oriented matroids of rank $3$. By Lemma~\ref{lem:convexfiber}, $G(\Theta)$ is not
isomorphic to a convex subgraph of the tope graph of a simple OM.
\end{proof}

\begin{remark}[Geometry, and further examples]\label{rem:N1origin}
In every realization of $\cN_1$ in projective space, the lines $12$, $34$ and $56$ of the plane spanned by the points $1,\dots,6$ are
concurrent, since the
line $78$ meets all three. In every realization of $\cN_2$ the lines $12$ and $34$ meet in a point off the line $56$,
since the line $9\,10$ meets $12$ and $34$ but not $56$. So no realization of a hull can contain both: there the two points where the lines $78$ and $9\,10$ meet the plane
of $1,\dots,6$ would both be the intersection point of the lines $12$ and $34$. The proof
shows that this incidence conflict also excludes non-realizable hulls: after contracting $7$ and $9$, both $8$ and
$10$ become the intersection point of the lines $12$ and $34$, and only $8$ lies on the line $56$. Appendix~\ref{app:further} gives two more amalgams
of oriented matroids of rank $4$ that are not fibers. In the first, an orientation of the V\'amos matroid admits no
single-element extension by the intersection point of two of its coplanar lines. In the second, found by a computer
search, the obstruction depends on the orientation and not only on the underlying matroid.
\end{remark}

\section{Coxeter groups and Coxeter amalgams}\label{sec:background}

This section collects the facts about Coxeter groups, their Cayley graphs and gated amalgams that we need, and defines
Coxeter amalgams. Labels and the finest typing appear only in Section~\ref{sec:typing}.

\subsection{Coxeter groups}

A \emph{Coxeter matrix} on a set $S$ is a symmetric map $m:S\times S\to\{1,2,3,\dots\}\cup\{\infty\}$ with
$m(s,s)=1$ and $m(s,t)\ge2$ for $s\neq t$. The \emph{Coxeter group} is
$W=\langle S\mid (st)^{m(s,t)}=1\text{ for }m(s,t)<\infty\rangle$, and $(W,S)$ is a \emph{Coxeter system}. We write
$|w|$ for the word length of $w\in W$, and $\Cay(W,S)$ for the Cayley graph: its vertices are the elements of $W$,
and its edges are the pairs $\{w,ws\}$ with $w\in W$ and $s\in S$. Left multiplication is an automorphism of
$\Cay(W,S)$. For $T\subseteq S$ the \emph{special subgroup} is $W_T=\langle T\rangle$, and $T$
is \emph{spherical} if $W_T$ is finite. A \emph{reflection} is a conjugate of an element of $S$. The \emph{wall} of
a reflection $r$ is the set of edges $\{w,ws\}$ with $wsw^{-1}=r$. We use the following facts, for $S$ finite.

\begin{itemize}[leftmargin=3.2em]
\item[(C1)] For $s\neq t$ the element $st$ has order exactly $m(s,t)$~\cite[Proposition~5.3]{Hu}.
\item[(C2)] Removing the edges of a wall from $\Cay(W,S)$ leaves exactly two components, the \emph{half-spaces} of
the wall, and left multiplication by the reflection exchanges them. The distance $d(u,v)=|u^{-1}v|$ is the
number of walls separating $u$ and $v$~\cite[Lemma~4.2.1 and Remark~4.4.1]{Da}. Hence $\Cay(W,S)$ is a partial cube
whose $\Theta$-classes are the walls.
\item[(C3)] For $T,T'\subseteq S$: $(W_T,T)$ is a Coxeter system with Coxeter matrix $m|_{T\times T}$,
$W_T\cap W_{T'}=W_{T\cap T'}$, $W_T\cap S=T$, every reduced expression of an element of $W_T$ uses only letters
of $T$, and the word length of $W_T$ with respect to $T$ is the restriction of $|\cdot|$~\cite[Theorem~4.1.6,
Proposition~4.1.1, Corollaries~4.1.3 and~4.1.5]{Da}.
\item[(C4)] Every $w\in W$ is uniquely $w=ay$ with $a\in W_T$ and $y$ of minimal length in $W_Ty$; then
$|by|=|b|+|y|$ for all $b\in W_T$, and an element $y$ is of minimal length in $W_Ty$ if and only if
$|ty|=|y|+1$ for all $t\in T$~\cite[Lemmas~4.3.1 and~4.3.3]{Da}. We call such $y$ \emph{$T$-reduced}.
\item[(C5)] For every $w\in W$, the left descent set $\{s\in S:|sw|<|w|\}$ is spherical: since
$|v|=|v^{-1}|$ for all $v\in W$, it equals the right descent set
$\{s\in S:|w^{-1}s|<|w^{-1}|\}$ of $w^{-1}$, and right descent sets are spherical~\cite[Lemma~4.7.2]{Da}.
\end{itemize}
Fact (C3) holds for arbitrary $S$~\cite[Chapter~IV, \S1.8]{Bou}, and so does Lemma~\ref{lem:residue}(a) below,
with the same proof. This is used only in Remark~\ref{rem:indchar}.

\begin{lemma}\label{lem:residue}
Let $(W,S)$ be a Coxeter system with $S$ finite, and $T\subseteq S$.
\begin{itemize}
\item[(a)] $W_T$ is convex in $\Cay(W,S)$, and the subgraph induced on $W_T$ is $\Cay(W_T,T)$.
\item[(b)] $W_T$ is gated: if $w=ay$ with $a\in W_T$ and $y$ $T$-reduced, then $a$ is the gate of $w$ in $W_T$.
\end{itemize}
By left multiplication, the same holds for every coset $gW_T$.
\end{lemma}
\begin{proof}
(a) Let $u,v\in W_T$ and $u=x_0,x_1,\dots,x_k=v$ a geodesic, $x_j=x_{j-1}s_j$. Then $s_1\cdots s_k$ is a reduced
expression of $u^{-1}v\in W_T$, so all $s_j\in T$ by (C3), and all $x_j\in W_T$. An edge $\{w,ws\}$ with both ends
in $W_T$ has $s\in W_T\cap S=T$.
(b) Let $b\in W_T$ and $c=a^{-1}b$. By (C4), $|c^{-1}y|=|c|+|y|$, so
$d(w,b)=|y^{-1}c|=|y|+|c|=d(w,a)+d(a,b)$.
\end{proof}

\subsection{Coxeter Cayley graphs}\label{sec:coxcay}

Let $G$ be a connected graph. As for partial cubes, we call the convex cycles of $G$ its \emph{$2$-faces}. In
$\Cay(W,S)$ the edge $\{w,ws\}$ has \emph{generator} $s$. So $ws$ is the neighbour of $w$ along the edge with
generator $s$; for instance, the neighbours of $1$ are the elements of $S$.

\begin{lemma}\label{lem:coxeter}
Let $(W,S)$ be a Coxeter system with $S$ finite and $\Gamma=\Cay(W,S)$. For a subgraph $K$ of $\Gamma$ and a vertex
$u$ of $K$, let $T_u(K)=\{s\in S:us\in K\}$ be the set of generators of the edges at $u$ that stay in $K$.
\begin{itemize}
\item[(a)] The $2$-faces of $\Gamma$ are the cosets $w\langle s,t\rangle$ with $s\neq t$ and $m(s,t)<\infty$. Such a
coset is a cycle of length $2m(s,t)$ whose edges have the generators $s$ and $t$ alternately.
\item[(b)] Let $K$ be gated, $u\in K$, and $s\neq t$ in $T_u(K)$ with $m(s,t)<\infty$. Then
$u\langle s,t\rangle\subseteq K$.
\item[(c)] Let $K$ be gated and nonempty, and suppose that $m(s,t)<\infty$ whenever $s,t\in T_u(K)$ for some $u\in K$.
Then $T_u(K)=T$ does not depend on $u\in K$, and $K=uW_T$ for every $u\in K$.
\item[(d)] If $m(s,t)<\infty$ for all $s,t\in S$, then the gated subgraphs of $\Gamma$ are the cosets $wW_T$ with
$T\subseteq S$.
\end{itemize}
\end{lemma}
\begin{proof}
(a) By Lemma~\ref{lem:residue}(a) and left translation, the coset $w\langle s,t\rangle$ is convex, and it induces
a copy of the Cayley graph of $\langle s,t\rangle$ with generators $s,t$. By (C1) this is a cycle of length $2m(s,t)$ with alternating generators if
$m(s,t)<\infty$, and a two-way infinite path otherwise.

Conversely, let $C$ be a $2$-face, of length $2k$. By left translation we may assume $1\in C$. Let $\{1,s\}$ and
$\{1,t\}$ be the edges of $C$ at $1$, so $s\neq t$. As $C$ is convex, it is isometric, so the vertex $x$ of $C$
opposite to $1$ has $d(1,x)=k$, and the two paths of $C$ from $1$ to $x$ are geodesics of $\Gamma$. Hence
$d(s,x)<d(1,x)$ and $d(t,x)<d(1,x)$, that is, $|sx|<|x|$ and $|tx|<|x|$. By (C5) the set $T=\{s,t\}$
is spherical, so $m(s,t)<\infty$. Write $x=ay$ with $a\in W_T$ and $y$ $T$-reduced (C4). By (C4),
$d(s,x)=|sa|+|y|$ and $d(1,x)=|a|+|y|$, so $d(s,a)=|sa|<|a|=d(1,a)$, and likewise
$d(t,a)<d(1,a)$. In the $2m(s,t)$-cycle induced by $W_T$, whose distances are those of $\Gamma$ (Lemma~\ref{lem:residue}(a)),
both neighbours of $1$ are closer to $a$ than $1$ is. So $a$ is the vertex opposite to $1$, and $W_T\subseteq I(1,a)$.
As $d(1,a)+d(a,x)=|a|+|y|=d(1,x)$, we have $a\in I(1,x)$, and therefore
$W_T\subseteq I(1,a)\subseteq I(1,x)\subseteq V(C)$, since $C$ is convex. So the vertex set of the cycle $C$
contains that of the cycle induced by $W_T$. A proper subset of the vertices of a cycle induces a disjoint union of
paths, so $V(C)=W_T$. For finite $W$, (a) also follows from Claim~1 in the proof of~\cite[Theorem~2.8]{Ma}.

(b) By (a), $R=u\langle s,t\rangle$ is a convex cycle of length $2m(s,t)\ge4$, and $K\cap R$ is gated and contains
$us$ and $ut$. The vertex $y$ of $R$ opposite to $u$ is joined to $us$ and to $ut$ by geodesics along the two sides
of $R$, so its gate in $K\cap R$ lies in $I(y,us)\cap I(y,ut)=\{y\}$. Hence $y\in K$, and $R=I(u,y)\subseteq K$ since
$K$ is convex.

(c) Write $T_u=T_u(K)$. Let $u\in K$ and $a\in T_u$. Then $a\in T_{ua}$, since $(ua)a=u\in K$, and every
$s\in T_u\setminus\{a\}$ lies in $T_{ua}$, since $uas\in u\langle a,s\rangle\subseteq K$ by (b). So
$T_u\subseteq T_{ua}$, and the same argument for $ua$ and $a\in T_{ua}$ gives $T_u=T_{ua}$. As $K$ is connected,
$T_u=T$ for all $u\in K$. Hence every edge of $K$ has its generator in $T$, so $K\subseteq uW_T$, as $K$ is connected;
and $K$ is closed under right multiplication by the elements of $T$, so $uW_T\subseteq K$.

(d) Cosets $wW_T$ are gated by Lemma~\ref{lem:residue}(b). Conversely, every nonempty gated subgraph satisfies the
hypothesis of (c), since all entries of $m$ are finite.
\end{proof}

\subsection{Coxeter amalgams}\label{sec:coxam}

\begin{definition}\label{def:coxam}
Let $\mathfrak C$ be the smallest class of finite graphs that contains every graph isomorphic to $\Cay(W,S)$ for a
finite Coxeter group $W$, and that contains every finite graph which is the gated amalgam of two
subgraphs in $\mathfrak C$. The graphs in $\mathfrak C$ are the \emph{Coxeter amalgams}.
\end{definition}

So a Coxeter amalgam is either the Cayley graph of a finite Coxeter group, or the gated amalgam $G_1\cup_KG_2$ of two
Coxeter amalgams constructed before it. The Cayley graph of a finite Coxeter group is the tope graph of its reflection
arrangement, a realizable oriented matroid, since $W$ acts simply transitively on its chambers~\cite[Section~1.12]{Hu}.
These Cayley graphs also have a purely graph-theoretic description~\cite[Theorem~2.8]{Ma}: they are the \emph{mirror
graphs} of~\cite{BKLM}, the partial cubes in which for every $\Theta$-class some automorphism exchanges the two ends of
each edge of the class. So Coxeter amalgams can be defined without reference to groups.
Coxeter amalgams are bipartite, as Cayley graphs of Coxeter groups are and gated amalgamation preserves
bipartiteness; so their edges are gated (Section~\ref{sec:pc}).

The Cayley graph of the dihedral group $I_2(m)$ is the cycle $C_{2m}$ (C1), that of $\mathbb Z/2$ is $K_2$, and the
Cayley graph of a direct product, with the union of the generating sets, is the Cartesian product of the Cayley
graphs. So Cartesian products of even cycles and edges are Coxeter amalgams, and so are all graphs obtained from them
by gated amalgams: these are the finite hypercellular graphs of~\cite{CKM}, see Section~\ref{sec:hyper}. The
hexagon with a pendant edge is the gated amalgam of $\Cay(I_2(3))$ and $\Cay(\mathbb Z/2)$ along a vertex; we return
to it in Example~\ref{ex:H}. The class is larger: it contains the Cayley graphs of all finite Coxeter groups, such as
the $1$-skeleta of the permutahedra (type $A_n$), and all their gated amalgams.

The next lemma collects folklore facts about gated amalgams, which follow from the properties of gated sets recalled in
Section~\ref{sec:pc}~\cite{DS87,vdV,BC08}; we include the short arguments for completeness.

\begin{lemma}\label{lem:amalgam}
Let $G$ be a connected graph that is the gated amalgam of $G_1$ and $G_2$, and $K=G_1\cap G_2$.
\begin{itemize}
\item[(a)] $K$ is gated. For every gated $H$, the intersection $H\cap G_i$ is empty or gated in $G$ and in $G_i$.
\item[(b)] No edge joins $V(G_1)\setminus V(G_2)$ to $V(G_2)\setminus V(G_1)$. Hence $E(G)=E(G_1)\cup E(G_2)$ and
$E(G_1)\cap E(G_2)=E(K)$.
\item[(c)] Every $2$-face of $G$ lies in $G_1$ or in $G_2$. The $2$-faces of $G_i$ (of $K$) are the $2$-faces of $G$
contained in $G_i$ (in $K$).
\item[(d)] If gated subgraphs $A,B$ with $A\cap B\neq\emptyset$ both meet $V(G_1)$, then $A\cap B$ meets $V(G_1)$. If
both meet $V(G_1)$ and $V(G_2)$, then $A\cap B$ meets $V(K)$.
\item[(e)] If $A\subseteq V(G_1)$ and $B\subseteq V(G_2)$ are gated and $A\cap V(K)=B\cap V(K)\neq\emptyset$, then
$A\cup B$ is gated.
\end{itemize}
\end{lemma}
\begin{proof}
(a) Nonempty intersections of gated sets are gated, and a subset of $G_i$ that is gated in $G$ is gated in $G_i$.

(b) Let $x\in V(G_1)\setminus V(G_2)$ and $y\in V(G_2)\setminus V(G_1)$ be adjacent, and $z\in V(K)$. The gate of
$x$ in $G_2$ lies on a geodesic from $x$ to $y$, so it is $y$, and $d(x,z)=1+d(y,z)$. Symmetrically
$d(y,z)=1+d(x,z)$, which is impossible. So every edge has both ends in $G_1$ or both in $G_2$, and since gated
subgraphs are induced, it is an edge of $G_1$ or of $G_2$.

(c) A convex subgraph of $G_i$ is convex in $G$, which gives the second sentence. Let $C$ be a $2$-face. As $C$ is
convex, it is isometric, so for every convex $H$ the set $V(C)\cap V(H)$ is convex in $C$, hence induces a connected
subgraph of $C$. Suppose that $C$ has a vertex $x\in V(G_1)\setminus V(G_2)$ and a vertex $y\in V(G_2)\setminus
V(G_1)$. By (b), each of the two paths of $C$ from $x$ to $y$ contains a vertex of $K$. The vertices of $C$ in $K$
induce a connected subgraph of $C$ that meets both paths, so it contains $x$ or $y$, a contradiction. So
$V(C)\subseteq V(G_i)$ for some $i$, and $C\subseteq G_i$ as $G_i$ is induced.

(d) Let $x\in A\cap B$, and suppose $x\notin V(G_1)$. Let $g$ be the gate of $x$ in $G_1$ and $a\in A\cap V(G_1)$.
Then $g\in I(x,a)\subseteq A$, and likewise $g\in B$. If $A,B$ meet both $V(G_1)$ and $V(G_2)$, then the convex,
hence connected, subgraph $A\cap B$ meets both, and by (b) it meets $V(K)$.

(e) Let $x\in V(G)$, say $x\in V(G_1)$. The gate $g$ of $x$ in $G_2$ lies on a geodesic from $x$ to a vertex of $K$,
so $g\in V(G_1)\cap V(G_2)=V(K)$. The gate $b$ of $x$ in $B$ is the gate of $g$ in $B$ (Lemma~\ref{lem:gatecompose}),
so it lies on a geodesic from $g$ to a vertex of $B\cap V(K)$, hence in the convex set $V(K)$, and
$b\in B\cap V(K)\subseteq A$. Let $a$ be the gate of $x$ in $A$. For $z\in B$,
$d(x,z)=d(x,b)+d(b,z)=d(x,a)+d(a,b)+d(b,z)\ge d(x,a)+d(a,z)\ge d(x,z)$. So $a$ is a gate of $x$ in $A\cup B$. The
case $x\in V(G_2)$ is symmetric.
\end{proof}

The following lemma lets us apply results on Coxeter amalgams to their gated subgraphs.

\begin{lemma}\label{lem:gatedsub}
Every gated subgraph of a Coxeter amalgam is a Coxeter amalgam.
\end{lemma}
\begin{proof}
We proceed by induction along the construction of $G$. In the Cayley graph of a finite Coxeter group, a gated
subgraph is a coset
$wW_T$ (Lemma~\ref{lem:coxeter}(d)), which induces a copy of $\Cay(W_T,T)$. Let $G=G_1\cup_KG_2$ and $H$ gated in $G$.
The sets $H\cap G_i$ are empty or gated in $G_i$ (Lemma~\ref{lem:amalgam}(a)), hence Coxeter amalgams by induction.
If both are nonempty, they are gated in $H$, they cover $H$, every edge of $H$ lies in one of them
(Lemma~\ref{lem:amalgam}(b)), and they meet by Lemma~\ref{lem:amalgam}(d) with $A=B=H$. So $H$ is their gated amalgam.
\end{proof}

\section{The finest typing}\label{sec:typing}

In this section we define the finest typing of a graph and its development, and we prove the typing lemma: the finest
typing of a Coxeter amalgam defines a Coxeter system, and it behaves well with respect to gated subgraphs.

\subsection{The finest typing and the development}\label{sec:typingdef}

Let $G$ be a connected bipartite graph, so that its $2$-faces have even length. The \emph{finest typing} of $G$ is the equivalence relation on $E(G)$ generated by
$e_i\sim e_j$ whenever $e_0,e_1,\dots,e_{2k-1}$ are the edges of a $2$-face in cyclic order and $i\equiv j\pmod 2$.
We write $\ell(e)=\ell_G(e)$ for the class of an edge $e$, its \emph{label}, and $S=S(G)$ for the set of labels. For a
subgraph $H$ we write $S_G(H)$ for the set of labels of the edges of $H$, and $S_v$ for the set of labels of the edges
at a vertex $v$. A $2$-face \emph{carries} the labels of its edges. The $2$-faces of a convex subgraph $K$ of $G$ are
the $2$-faces of $G$ contained in $K$, and $K$ has its own finest typing $\ell_K$, which refines the restriction of
$\ell_G$ to $E(K)$.

Suppose that $G$ satisfies
\begin{itemize}[leftmargin=3.2em]
\item[(T1)] distinct edges with a common endpoint have distinct labels, and
\item[(T2)] two $2$-faces that carry the same two labels have the same length.
\end{itemize}
By (T1) consecutive edges of a $2$-face have distinct labels, so every $2$-face carries exactly two labels, which
alternate around it. Hence the following is a well-defined Coxeter matrix on $S$: $m(s,s)=1$, and for $s\neq t$,
$m(s,t)=k$ if a $2$-face of length $2k$ carries $s$ and $t$, and $m(s,t)=\infty$ if no $2$-face carries both. Let $W_G$ be its Coxeter group.
For a vertex $v_0$, a \emph{development} of $G$ is a map $\varphi:V(G)\to W_G$ with $\varphi(v_0)=1$ and
\[
\varphi(u)=\varphi(v)\,\ell(vu)\qquad\text{for every edge }vu\text{ of }G.
\]
Since labels are involutions in $W_G$, this rule is symmetric in $u$ and $v$. A development is unique if it exists,
because $G$ is connected.

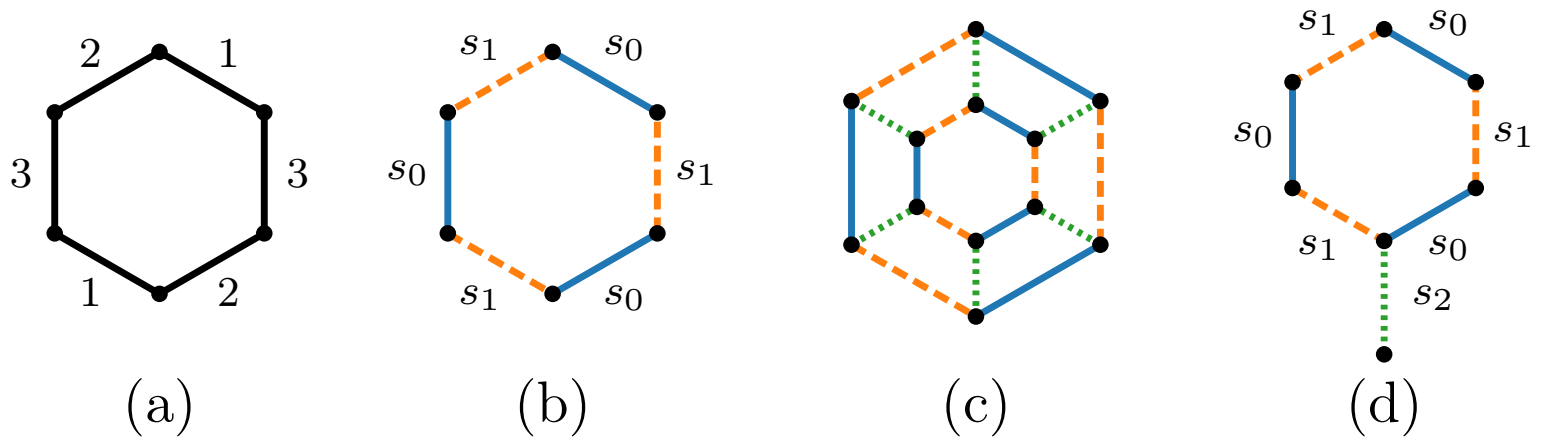
\begin{figure}[t]
\centering
\begin{tikzpicture}[v/.style={circle,fill,inner sep=1.1pt},lw/.style={line width=1.3pt}]
\draw[lw] (0.693,0.400)--(0.000,0.800);
\node[font=\scriptsize] at (0.457,0.792) {1};
\draw[lw] (0.000,0.800)--(-0.693,0.400);
\node[font=\scriptsize] at (-0.457,0.792) {2};
\draw[lw] (-0.693,0.400)--(-0.693,-0.400);
\node[font=\scriptsize] at (-0.915,-0.000) {3};
\draw[lw] (-0.693,-0.400)--(-0.000,-0.800);
\node[font=\scriptsize] at (-0.457,-0.792) {1};
\draw[lw] (-0.000,-0.800)--(0.693,-0.400);
\node[font=\scriptsize] at (0.457,-0.792) {2};
\draw[lw] (0.693,-0.400)--(0.693,0.400);
\node[font=\scriptsize] at (0.915,-0.000) {3};
\node[v] at (0.693,0.400) {};
\node[v] at (0.000,0.800) {};
\node[v] at (-0.693,0.400) {};
\node[v] at (-0.693,-0.400) {};
\node[v] at (-0.000,-0.800) {};
\node[v] at (0.693,-0.400) {};
\node at (0,-1.55) {(a)};
\draw[lw,cs0] (3.293,0.400)--(2.600,0.800);
\node[font=\scriptsize] at (3.078,0.828) {$s_0$};
\draw[lw,cs1] (2.600,0.800)--(1.907,0.400);
\node[font=\scriptsize] at (2.122,0.828) {$s_1$};
\draw[lw,cs0] (1.907,0.400)--(1.907,-0.400);
\node[font=\scriptsize] at (1.644,-0.000) {$s_0$};
\draw[lw,cs1] (1.907,-0.400)--(2.600,-0.800);
\node[font=\scriptsize] at (2.122,-0.828) {$s_1$};
\draw[lw,cs0] (2.600,-0.800)--(3.293,-0.400);
\node[font=\scriptsize] at (3.078,-0.828) {$s_0$};
\draw[lw,cs1] (3.293,-0.400)--(3.293,0.400);
\node[font=\scriptsize] at (3.556,-0.000) {$s_1$};
\node[v] at (3.293,0.400) {};
\node[v] at (2.600,0.800) {};
\node[v] at (1.907,0.400) {};
\node[v] at (1.907,-0.400) {};
\node[v] at (2.600,-0.800) {};
\node[v] at (3.293,-0.400) {};
\node at (2.6,-1.55) {(b)};
\draw[lw,cs0] (6.223,0.475)--(5.400,0.950);
\draw[lw,cs0] (5.790,0.225)--(5.400,0.450);
\draw[lw,cs2] (6.223,0.475)--(5.790,0.225);
\draw[lw,cs1] (5.400,0.950)--(4.577,0.475);
\draw[lw,cs1] (5.400,0.450)--(5.010,0.225);
\draw[lw,cs2] (5.400,0.950)--(5.400,0.450);
\draw[lw,cs0] (4.577,0.475)--(4.577,-0.475);
\draw[lw,cs0] (5.010,0.225)--(5.010,-0.225);
\draw[lw,cs2] (4.577,0.475)--(5.010,0.225);
\draw[lw,cs1] (4.577,-0.475)--(5.400,-0.950);
\draw[lw,cs1] (5.010,-0.225)--(5.400,-0.450);
\draw[lw,cs2] (4.577,-0.475)--(5.010,-0.225);
\draw[lw,cs0] (5.400,-0.950)--(6.223,-0.475);
\draw[lw,cs0] (5.400,-0.450)--(5.790,-0.225);
\draw[lw,cs2] (5.400,-0.950)--(5.400,-0.450);
\draw[lw,cs1] (6.223,-0.475)--(6.223,0.475);
\draw[lw,cs1] (5.790,-0.225)--(5.790,0.225);
\draw[lw,cs2] (6.223,-0.475)--(5.790,-0.225);
\node[v] at (6.223,0.475) {};
\node[v] at (5.400,0.950) {};
\node[v] at (4.577,0.475) {};
\node[v] at (4.577,-0.475) {};
\node[v] at (5.400,-0.950) {};
\node[v] at (6.223,-0.475) {};
\node[v] at (5.790,0.225) {};
\node[v] at (5.400,0.450) {};
\node[v] at (5.010,0.225) {};
\node[v] at (5.010,-0.225) {};
\node[v] at (5.400,-0.450) {};
\node[v] at (5.790,-0.225) {};
\node at (5.4,-1.55) {(c)};
\draw[lw,cs0] (8.706,0.600)--(8.100,0.950);
\node[font=\scriptsize] at (8.530,0.995) {$s_0$};
\draw[lw,cs1] (8.100,0.950)--(7.494,0.600);
\node[font=\scriptsize] at (7.670,0.995) {$s_1$};
\draw[lw,cs0] (7.494,0.600)--(7.494,-0.100);
\node[font=\scriptsize] at (7.239,0.250) {$s_0$};
\draw[lw,cs1] (7.494,-0.100)--(8.100,-0.450);
\node[font=\scriptsize] at (7.670,-0.495) {$s_1$};
\draw[lw,cs0] (8.100,-0.450)--(8.706,-0.100);
\node[font=\scriptsize] at (8.530,-0.496) {$s_0$};
\draw[lw,cs1] (8.706,-0.100)--(8.706,0.600);
\node[font=\scriptsize] at (8.961,0.250) {$s_1$};
\draw[lw,cs2] (8.100,-0.450)--(8.100,-1.200);
\node[font=\scriptsize,anchor=west] at (8.150,-0.825) {$s_2$};
\node[v] at (8.706,0.600) {};
\node[v] at (8.100,0.950) {};
\node[v] at (7.494,0.600) {};
\node[v] at (7.494,-0.100) {};
\node[v] at (8.100,-0.450) {};
\node[v] at (8.706,-0.100) {};
\node[v] at (8.100,-1.200) {};
\node at (8.1,-1.55) {(d)};
\end{tikzpicture}
\caption{Finest typings. (a)~A hexagon with its three $\Theta$-classes: opposite edges. (b)~The finest typing of
the hexagon: edges at even distance along the hexagon get the same label, so the two labels alternate, $m(s_0,s_1)=3$, and the
hexagon is the Cayley graph of $I_2(3)$. (c)~The prism $C_6\square K_2$: the parallel edges of a square get the same
label, so $m(s_0,s_2)=m(s_1,s_2)=2$ and $W\cong I_2(3)\times\mathbb Z/2$. (d)~The hexagon with a pendant edge of
Example~\ref{ex:H}: no convex cycle carries $s_2$, so $m(s_0,s_2)=m(s_1,s_2)=\infty$ and
$W_H\cong I_2(3)*\mathbb Z/2$.}
\label{fig:typing}
\end{figure}

\begin{example}\label{ex:H}
Let $H$ be a hexagon with a pendant edge. Its finest typing has labels $s_0,s_1$
alternating around the hexagon and $s_2$ on the pendant edge, so $m(s_0,s_1)=3$, $m(s_0,s_2)=m(s_1,s_2)=\infty$ and
$W_H\cong I_2(3)*\mathbb Z/2$ (Figure~\ref{fig:typing}(d)). Based at the vertex of degree $3$, the development has
image $\langle s_0,s_1\rangle\cup\{s_2\}$: the dihedral group of order $6$ together with one neighbour of it. This
set is gated in $\Cay(W_H,S)$; see Figure~\ref{fig:H}.
\end{example}

For a median graph all $2$-faces are squares, and the finest typing is generated by opposite edges of squares, so
its classes are the $\Theta$-classes. Then $m(s,t)=2$ if the two classes cross in a square and $m(s,t)=\infty$
otherwise, and $W_G$ is the right-angled Coxeter group of the crossing graph of the $\Theta$-classes.

Besides (T1) and (T2) we use the following properties of $G$:
\begin{itemize}[leftmargin=3.2em]
\item[(T3)] if distinct edges $e,e'$ share an endpoint and some $2$-face carries $\ell(e)$ and $\ell(e')$, then
$e$ and $e'$ lie on a common $2$-face;
\end{itemize}
and, for all gated subgraphs $K$, $A$, $B$ of $G$:
\begin{itemize}[leftmargin=3.2em]
\item[(G1)] for edges $f,f'$ of $K$, $\ell(f)=\ell(f')$ if and only if $\ell_K(f)=\ell_K(f')$;
\item[(G2)] if two labels of $S_G(K)$ are carried by a $2$-face of $G$, they are carried by a $2$-face of $K$;
\item[(G3)] if $A\cap B\neq\emptyset$, then $S_G(A)\cap S_G(B)=S_G(A\cap B)$.
\end{itemize}
We mostly use (G3) through its consequence (G3$'$): \emph{if $K$ is gated, then an edge with exactly one endpoint in
$K$ carries no label of $S_G(K)$.} Indeed, the edge is gated, since $G$ is bipartite, and it meets $K$ in a single
vertex, which carries no label.

\subsection{The typing lemma}

\begin{lemma}[Typing lemma]\label{lem:typing}
Every Coxeter amalgam satisfies (T1), (T2), (T3), (G1), (G2) and (G3).
\end{lemma}

We prove the typing lemma by induction along the construction of Coxeter amalgams.
Section~\ref{sec:coxtyping} treats the Cayley graphs of finite Coxeter groups, and Section~\ref{sec:typingproof} the
gated amalgams.

\subsection{Coxeter Cayley graphs}\label{sec:coxtyping}

\begin{lemma}\label{lem:coxtyping}
Let $(W,S)$ be a Coxeter system with $S$ finite and $m(s,t)<\infty$ for all $s,t\in S$, and let $\Gamma=\Cay(W,S)$.
\begin{itemize}
\item[(a)] Two edges of $\Gamma$ have the same label if and only if they have the same generator. Identifying labels
with generators, $\Gamma$ satisfies (T1), (T2) and (T3), its Coxeter matrix is $m$, and the development based at $1$
is the identity of $W$.
\item[(b)] $\Gamma$ satisfies (G1), (G2) and (G3).
\end{itemize}
\end{lemma}
\begin{proof}
(a) Let $s\in S$, $w\in W$ and $t\neq s$. The edges $\{ws,w\}$, $\{w,wt\}$ and $\{wt,wts\}$ are consecutive on the
$2$-face $w\langle s,t\rangle$ (Lemma~\ref{lem:coxeter}(a)), so $\{w,ws\}$ and $\{wt,(wt)s\}$ have the same label. As
$S$ generates $W$, all edges with generator $s$ have the same label. Conversely, two edges at even distance on a
$2$-face have the same generator by Lemma~\ref{lem:coxeter}(a). So the labels are the generators. Distinct edges at a
vertex have distinct generators, which is (T1). A $2$-face carrying $s$ and $t$ is a coset $w\langle s,t\rangle$ of
length $2m(s,t)$, which gives (T2) and shows that the Coxeter matrix of $\Gamma$ is $m$. The edges $\{w,ws\}$ and
$\{w,wt\}$ lie on the $2$-face $w\langle s,t\rangle$, which is (T3). The identity satisfies the development rule.

(b) By Lemma~\ref{lem:coxeter}(d), the gated subgraphs of $\Gamma$ are the cosets $wW_T$ with $T\subseteq S$. For
(G1) let $K=wW_T$. Left multiplication by $w^{-1}$ preserves generators and maps $K$ onto $W_T$, which induces
$\Cay(W_T,T)$ (Lemma~\ref{lem:residue}(a)). Its Coxeter matrix $m|_{T\times T}$ is finite, so by (a) the labels of
$\ell_K$ are the generators, as are those of $\ell$. For (G2), labels $s\neq t$ of $K$ are carried by the $2$-face
$w\langle s,t\rangle\subseteq K$. For (G3) let $x\in A\cap B$, so $A=xW_T$ and $B=xW_U$. Since $W_T\cap S=T$ by (C3),
the edges of $xW_T$ are those with generators in $T$, so $S(A)=T$. By (C3), $A\cap B=x(W_T\cap W_U)=xW_{T\cap U}$, and
$S(A)\cap S(B)=T\cap U=S(A\cap B)$.
\end{proof}

\subsection{Proof of the typing lemma}\label{sec:typingproof}

For the inductive step, let $G$ be a connected bipartite graph that is the gated amalgam of $G_1$ and $G_2$, and put
$K=G_1\cap G_2$, which is gated in $G_1$ and in $G_2$ by Lemma~\ref{lem:amalgam}(a). For $i=1,2$ write
$\ell_i=\ell_{G_i}$ and $S_i=S_G(G_i)$, and write $S_K=S_G(K)$. We first show how labels behave under the amalgam.

\begin{lemma}\label{lem:amalgamlabels}
Every label of $G$ is carried by $G_1$ or by $G_2$, and $S_1\cap S_2=S_K$.
\end{lemma}
\begin{proof}
The first claim follows from Lemma~\ref{lem:amalgam}(b), and $S_G(K)\subseteq S_G(G_1)\cap S_G(G_2)$ is clear. Let
$s=\ell(e_1)=\ell(e_2)$ with $e_i\in E(G_i)$. If $e_1\in E(G_2)$, then $e_1\in E(K)$. Otherwise take a chain
$e_1=d_0,d_1,\dots,d_n=e_2$ in which $d_{j-1}$ and $d_j$ lie at even distance on a $2$-face $X_j$, and the least $j$
with $d_j\in E(G_2)$. The $2$-face $X_j$ contains $d_{j-1}\notin E(G_2)$, so $X_j\subseteq G_1$ by
Lemma~\ref{lem:amalgam}(c), and $d_j\in E(G_1)\cap E(G_2)=E(K)$ carries $s$.
\end{proof}

\begin{lemma}\label{lem:labelsrestrict}
Suppose that $G_1$ and $G_2$ are Coxeter amalgams that satisfy Lemma~\ref{lem:typing}.
\begin{itemize}
\item[(a)] For $i=1,2$ and $e,e'\in E(G_i)$ we have $\ell(e)=\ell(e')$ if and only if $\ell_i(e)=\ell_i(e')$.
\item[(b)] For $i=1,2$, an edge of $G_i$ with exactly one endpoint in $K$ carries no label of $S_K$.
\end{itemize}
\end{lemma}
\begin{proof}
(a) The backward implication holds since $2$-faces of $G_i$ are $2$-faces of $G$. For the forward implication take
$i=1$. By the definition of the finest typing there is a chain $e=d_0,\dots,d_n=e'$ in which $d_{j-1}$ and $d_j$
lie at even distance on a $2$-face $X_j$ of $G$. Each $X_j$ lies in $G_1$ or in $G_2$ (Lemma~\ref{lem:amalgam}(c)). Consider a maximal run of consecutive steps with
$X_j\subseteq G_2$, $X_j\not\subseteq G_1$, say from $d_a$ to $d_b$. The edges $d_a$ and $d_b$ lie in $G_1$ (each is
$e$, $e'$, or lies on a $2$-face of $G_1$) and in $G_2$, so they lie in $K$. The run is a chain in $G_2$, so
$\ell_2(d_a)=\ell_2(d_b)$, and (G1) for $(G_2,K)$ gives $\ell_K(d_a)=\ell_K(d_b)$: they are joined by a chain through
$2$-faces of $K$, which are $2$-faces of $G_1$. Replacing all such runs gives a chain in $G_1$. The case $i=2$ is
symmetric.

(b) Let $e\in E(G_i)$ have exactly one endpoint in $K$, and suppose that $\ell(e)=\ell(d)$ for an edge $d$ of $K$.
As $d\in E(G_i)$, part (a) gives $\ell_i(e)=\ell_i(d)$, so in $G_i$ the edge $e$ carries the label $\ell_i(d)$ of
$S_{G_i}(K)$. This contradicts (G3$'$) for $G_i$.
\end{proof}

\begin{proof}[Proof of Lemma~\ref{lem:typing}]
We use induction along the construction of $G$. If $G$ is the Cayley graph of a finite Coxeter group, all entries of
its Coxeter matrix are finite, and Lemma~\ref{lem:coxtyping} applies. Otherwise $G$ is the gated amalgam of
Coxeter amalgams $G_1$ and $G_2$ constructed before it, which satisfy Lemma~\ref{lem:typing} by induction, and we use
the notation above. By Lemma~\ref{lem:labelsrestrict}(a), statements about $G_i$ and $\ell_i$ hold for $\ell$ as
well. If $e\in E(G_1)\setminus E(G_2)$ and $e'\in E(G_2)\setminus E(G_1)$ share an endpoint $v$, then $v\in V(K)$,
and each of $e,e'$ has exactly one endpoint in $K$, since $K$ is induced. We now prove the properties one at a
time.

\emph{(T1).} Let distinct edges $e,e'$ share the endpoint $v$ and have the same label $s$. If both lie in
one $G_i$, this contradicts (T1) for $G_i$. Otherwise, say $e\in E(G_1)\setminus E(G_2)$ and
$e'\in E(G_2)\setminus E(G_1)$. Then $s\in S_1\cap S_2=S_K$ by Lemma~\ref{lem:amalgamlabels}, which contradicts
Lemma~\ref{lem:labelsrestrict}(b) for $G_1$.

\emph{(T2).} Let $2$-faces $X,X'$ carry $s,t$. If both lie in one $G_i$, use (T2) for $G_i$. If
$X\subseteq G_1$ and $X'\subseteq G_2$, then $s,t\in S_K$, and (G2) for $(G_1,K)$ gives a $2$-face $Y\subseteq K$
carrying $s,t$. Then $Y$ is a $2$-face of $G_1$ and of $G_2$, so $|X|=|Y|=|X'|$.

\emph{(T3).} Let distinct edges $e,e'$ share the endpoint $v$, with labels $s,t$, and let a $2$-face $X$
carry $s,t$. If $e,e'\in E(G_1)$ and $X\subseteq G_1$, use (T3) for $G_1$. If $e,e'\in E(G_1)$ and
$X\not\subseteq G_1$, then $X\subseteq G_2$ and $s,t\in S_1\cap S_2=S_K$; by (G2) for $(G_2,K)$ some $2$-face of
$K\subseteq G_1$ carries $s,t$, and we are in the previous case. Finally let $e\in E(G_1)\setminus E(G_2)$ and
$e'\in E(G_2)\setminus E(G_1)$. If $X\subseteq G_1$, then $t\in S_1\cap S_2=S_K$, contradicting Lemma~\ref{lem:labelsrestrict}(b) for $G_2$; the case
$X\subseteq G_2$ is symmetric. The remaining cases are symmetric.

\emph{Gated subgraphs.} Before proving (G1) and (G2), we describe how a gated subgraph $K'$ of $G$ sits in the
amalgam. Either $V(K')$ lies in $V(G_1)$ or in $V(G_2)$, or $K'$ meets both $V(G_1)\setminus V(G_2)$ and
$V(G_2)\setminus V(G_1)$. In the first case we may assume $V(K')\subseteq V(G_2)$, the case of $G_1$ being
symmetric; then $K'$ is gated in $G_2$. In the second case we say that $K'$ \emph{meets both private parts}, and put
$K'_i=K'\cap G_i$, which is gated in $G$ and in $G_i$, and $K'_0=K'\cap K$, which is nonempty by
Lemma~\ref{lem:amalgam}(d). In this case we have a transfer property: \emph{if $s\in S_K$ is carried by $K'_i$,
then it is carried by $K'_0$.} Indeed, $K'_i$ and $K$ are gated in $G_i$ and meet in $K'_0$, so (G3) for $G_i$
applies.

\emph{(G1).} Let $K'$ be gated in $G$ and $f,f'\in E(K')$. If $\ell_{K'}(f)=\ell_{K'}(f')$, then
$\ell(f)=\ell(f')$, since $2$-faces of $K'$ are $2$-faces of $G$. Conversely, let $\ell(f)=\ell(f')=s$. If
$V(K')\subseteq V(G_2)$, then Lemma~\ref{lem:labelsrestrict}(a) gives $\ell_2(f)=\ell_2(f')$, and (G1) for
$(G_2,K')$ gives $\ell_{K'}(f)=\ell_{K'}(f')$. Now let $K'$ meet both private parts. If $f,f'\in E(K'_1)$, then
Lemma~\ref{lem:labelsrestrict}(a) and (G1) for $(G_1,K'_1)$ give $\ell_{K'_1}(f)=\ell_{K'_1}(f')$, and $2$-faces of
$K'_1$ are $2$-faces of $K'$; likewise for $K'_2$. Otherwise, say $f\in E(K'_1)\setminus E(K'_2)$ and
$f'\in E(K'_2)\setminus E(K'_1)$. Then $s\in S_1\cap S_2=S_K$, so by transfer some edge $d$ of $K'_0$ has label
$s$, and by the previous case $\ell_{K'}(f)=\ell_{K'}(d)=\ell_{K'}(f')$.

\emph{(G2).} Let $K'$ be gated in $G$, and let $s\neq t\in S_G(K')$ be carried by a $2$-face $X$. First let
$V(K')\subseteq V(G_2)$. If $X\subseteq G_2$, use (G2) for $(G_2,K')$. Otherwise $X\subseteq G_1$, so
$s,t\in S_1\cap S_2=S_K$, and (G2) for $(G_1,K)$ gives a $2$-face $Y\subseteq K\subseteq G_2$ carrying $s,t$; now
apply (G2) for $(G_2,K')$ to $Y$. Now let $K'$ meet both private parts, and say $X\subseteq G_1$. If $K'_1$ did not
carry $s$, then $K'_2$ would carry $s$, so $s\in S_1\cap S_2=S_K$, and by transfer $K'_0\subseteq K'_1$ would carry
$s$. So $K'_1$ carries $s$, and likewise $t$. Now (G2) for $(G_1,K'_1)$ gives a $2$-face of $K'_1\subseteq K'$
carrying $s,t$.

\emph{(G3).} Let $A,B$ be gated with $A\cap B\neq\emptyset$ and $s\in S_G(A)\cap S_G(B)$. Note that every
edge of a gated set $H$ lies in $H\cap G_1$ or in $H\cap G_2$, by Lemma~\ref{lem:amalgam}(b).
\begin{itemize}
\item If $A,B\subseteq V(G_1)$, use (G3) for $G_1$.
\item If $A\subseteq V(G_1)$ and $B\subseteq V(G_2)$, then $A\cap B\subseteq V(K)$ and $s\in S_1\cap S_2=S_K$. By (G3) for $G_1$, applied to $A$ and $K$, the set $A\cap K$ carries $s$. It is gated in $G_2$ and meets
$B$ in $A\cap B$, so by (G3) for $G_2$ the set $A\cap B$ carries $s$.
\item If $A\subseteq V(G_1)$ and $B$ meets both private parts, put $B_i=B\cap G_i$; then $B_0=B\cap K\neq\emptyset$
and $A\cap B=A\cap B_1$. If $B_1$ carries $s$, use (G3) for $G_1$ on $A$ and $B_1$. Otherwise $B_2$ carries $s$, so
$s\in S_1\cap S_2=S_K$, and (G3) for $G_2$ on $B_2$ and $K$ shows that $B_0\subseteq B_1$ carries $s$, a
contradiction.
\item If both $A$ and $B$ meet both private parts, then $A\cap B\cap V(K)\neq\emptyset$ by
Lemma~\ref{lem:amalgam}(d). If $s\notin S_K$, say $s\notin S_2$, then the edges of $A$ and $B$ with label $s$ lie in
$G_1$, and (G3) for $G_1$ on $A\cap G_1$ and $B\cap G_1$ applies. If $s\in S_K$, then (G3) for $G_i$, applied to
$A\cap G_i$ and $K$ for a side $i$ on which $A$ carries $s$, shows that $A\cap K$ carries $s$; likewise $B\cap K$.
These two sets are gated in $G_1$ and meet, so $A\cap B\cap K$ carries $s$ by (G3) for $G_1$.
\end{itemize}
The remaining configurations are symmetric. This completes the induction.
\end{proof}

With the typing lemma proved, we record two consequences for gated subgraphs, which are used in the proof of
Theorem~\ref{thm:embed} and in Section~\ref{sec:cat0}. The first says that the labels of a gated subgraph do not
occur on its boundary edges, and the second identifies the Coxeter system of a gated subgraph with a special subgroup.

\begin{corollary}\label{cor:boundary}
Let $K$ be a gated subgraph of a Coxeter amalgam $G$. An edge of $G$ with exactly one endpoint in $K$ carries no
label of $S_G(K)$.
\end{corollary}
\begin{proof}
This is (G3$'$), which holds by Lemma~\ref{lem:typing}.
\end{proof}

\begin{lemma}\label{lem:restrict}
Let $G$ be a Coxeter amalgam, $K$ a gated subgraph, and $T=S_G(K)$. Identify the labels of $K$ with $T$ by (G1).
Then the Coxeter matrix of $K$ is the restriction of that of $G$ to $T$, and the inclusion $T\subseteq S$ induces an
isomorphism of Coxeter systems $(W_K,S(K))\to(W_T,T)$.
\end{lemma}
\begin{proof}
Let $s\neq t\in T$. A $2$-face of $K$ carrying $s,t$ is a $2$-face of $G$, so its length is $2m(s,t)$ by (T2). If
$m(s,t)<\infty$, then some $2$-face of $K$ carries $s,t$ by (G2). The last claim follows from (C3).
\end{proof}

\section{Coxeter amalgams in Coxeter groups}\label{sec:embedding}

In this section we embed every Coxeter amalgam as a gated subgraph of a Coxeter Cayley graph
(Theorem~\ref{thm:embed}) and prove the converse (Theorem~\ref{thm:converse}). Section~\ref{sec:realizability}
then shows that finite convex subgraphs of Coxeter Cayley graphs are tope graphs of fibers of realizable oriented
matroids, which proves Theorem~\ref{thm:C}. The extension to infinite graphs is in Section~\ref{sec:infinite}.

\subsection{Coxeter amalgams}

By Lemma~\ref{lem:typing}, a Coxeter amalgam $G$ has a well-defined Coxeter system $(W_G,S)$, with $S$ finite.

\begin{theorem}\label{thm:embed}
Let $G$ be a Coxeter amalgam and $v_0$ a vertex. For every vertex $v$ and every path $v_0=x_0,x_1,\dots,x_k=v$, the
product $\ell(x_0x_1)\,\ell(x_1x_2)\cdots\ell(x_{k-1}x_k)$ in $W_G$ depends only on $v$. So the development
$\varphi:V(G)\to W_G$ based at $v_0$ exists, $\varphi(v)$ is this product, and:
\begin{itemize}
\item[(i)] $\varphi$ is injective, and it is an isomorphism of $G$ onto the subgraph of $\Cay(W_G,S)$ induced by
$\varphi(V(G))$;
\item[(ii)] $\varphi(V(G))$ is gated in $\Cay(W_G,S)$; in particular $G$ is a partial cube;
\item[(iii)] two edges of $G$ are in the same $\Theta$-class if and only if their images lie on the same wall; the
image of an edge $vu$ lies on the wall of $\varphi(v)\ell(vu)\varphi(v)^{-1}$;
\item[(iv)] for every gated subgraph $K\ni v_0$ of $G$, $\varphi(V(G))\cap W_{S_G(K)}=\varphi(V(K))$;
\item[(v)] if the path $v_0=x_0,\dots,x_k=v$ is a geodesic, then $\ell(x_0x_1)\cdots\ell(x_{k-1}x_k)$ is a reduced
expression of $\varphi(v)$; in particular, $|\varphi(v)|=d(v_0,v)$.
\end{itemize}
\end{theorem}

Changing the base point to $v_0'$ replaces $\varphi$ by $\varphi(v_0')^{-1}\varphi$, which differs by an automorphism
of $\Cay(W_G,S)$ that maps walls to walls. So (i)--(iii) do not depend on $v_0$.

The development is explicit. Compute the $2$-faces and the finest typing of $G$, read off the Coxeter matrix, and
assign group elements to the vertices by a breadth-first search from $v_0$, multiplying by the label of each edge of
the search tree. By Theorem~\ref{thm:embed} the result does not depend on the search tree, and by (v) the labels
along the tree paths are reduced expressions.

\begin{proof}
A map $\varphi$ with $\varphi(v_0)=1$ satisfies the development rule if and only if, for every vertex $v$, $\varphi(v)$
is the product of the labels along every path from $v_0$ to $v$. So the first statement says exactly that the
development exists, and then $\varphi(v)$ is that product.

We first show that (iv) follows from (i) and (ii). Let $K\ni v_0$ be gated and $T=S_G(K)$. Since $K$ is connected
and its edges have labels in $T$, $\varphi(V(K))\subseteq W_T$. Suppose $u\in V(G)\setminus V(K)$ has
$\varphi(u)\in W_T$. Let $k$ be the gate of $u$ in $K$ and $k=x_0,x_1,\dots,x_n=u$ a geodesic, with $n\ge1$. Then
$x_1\notin V(K)$, since $d(u,y)=d(u,k)+d(k,y)>d(u,k)$ for $y\in V(K)\setminus\{k\}$. By
Corollary~\ref{cor:boundary}, $t=\ell(kx_1)\notin T$. By (i) and (ii), $\varphi$ is an isometric embedding, so
$\varphi(x_0),\dots,\varphi(x_n)$ is a geodesic between two elements of $W_T$. By Lemma~\ref{lem:residue}(a),
$\varphi(x_1)=\varphi(k)t\in W_T$, so $t\in W_T\cap S=T$ by (C3), a contradiction.

Similarly, (v) follows from (i) and (ii). The isometric embedding $\varphi$ maps a geodesic $v_0=x_0,\dots,x_k=v$ of
$G$ onto a geodesic of $\Cay(W_G,S)$ from $1$ to $\varphi(v)$, whose edges have the generators
$\ell(x_{j-1}x_j)$. So $|\varphi(v)|=d(1,\varphi(v))=k$ by (C2), and the word $\ell(x_0x_1)\cdots\ell(x_{k-1}x_k)$
is reduced.

We prove existence and (i)--(iii) by induction along the construction of $G$; (iii) is proved for all $G$ at the end.
Suppose first that $\psi:G\to\Cay(W,S)$ is an isomorphism for a finite Coxeter group $W$; composing with a left
translation we may assume $\psi(v_0)=1$. By Lemma~\ref{lem:coxtyping}(a), $\psi$ maps the labels of $G$ to the
generators, so it identifies $(W_G,S)$ with $(W,S)$. Then $\psi$ is the development, an isomorphism onto all of
$\Cay(W_G,S)$, which is gated. Otherwise $G$ is the gated amalgam of Coxeter amalgams $G_1$ and $G_2$ constructed
before it, with $K=G_1\cap G_2$, and we may take $v_0\in K$. Write
$S_i=S_G(G_i)$ and $S_K=S_G(K)$. We collect the facts we need.
\begin{itemize}[leftmargin=3.2em]
\item[(B0)] By Lemma~\ref{lem:restrict}, the labels of $G_i$ are identified with $S_i$, and $(W_{G_i},S(G_i))\cong
(W_{S_i},S_i)$. By Lemma~\ref{lem:amalgamlabels}, $S=S_1\cup S_2$ and $S_1\cap S_2=S_K$. Moreover
$m(s,t)=\infty$ for $s\in S_1\setminus S_K$ and $t\in S_2\setminus S_K$: a $2$-face carrying $s,t$ would lie in
$G_1$ or in $G_2$ (Lemma~\ref{lem:amalgam}(c)) and carry a label that this side does not carry.
\end{itemize}
Comparing the Coxeter presentations, (B0) says that $W_G$ is the amalgamated product
$W_{S_1}*_{W_{S_K}}W_{S_2}$. This is the picture to keep in mind, although the proof uses this normal form only
through the descent sets in (B4).
Let $\varphi_i:V(G_i)\to W_{S_i}\subseteq W_G$ be the development of $G_i$ based at $v_0$, composed with the
isomorphism of (B0). By induction, $\varphi_i$ is an isomorphism of $G_i$ onto an induced subgraph of
$\Cay(W_{S_i},S_i)$ whose vertex set is gated there. By Lemma~\ref{lem:residue}, $\Cay(W_{S_i},S_i)$ is the
subgraph of $\Cay(W_G,S)$ induced by the gated set $W_{S_i}$. So by Lemma~\ref{lem:gatecompose},
\emph{$\varphi_i(V(G_i))$ is gated in $\Cay(W_G,S)$, and $\varphi_i$ is an isometric embedding of $G_i$ into
$\Cay(W_G,S)$}. Both $\varphi_1$ and $\varphi_2$ send $v_0$ to $1$ and satisfy the development rule along the edges of
the connected graph $K$, so they agree on $K$. Hence $\varphi=\varphi_1\cup\varphi_2$ is well defined, and it is the
development of $G$, because every edge lies in $G_1$ or in $G_2$ (Lemma~\ref{lem:amalgam}(b)).

\emph{(B1) $\varphi(V(G_i))\cap W_{S_K}=\varphi(V(K))$.} This is (iv) for $G_i$ and its gated subgraph $K\ni v_0$,
which holds by induction.

\emph{(B2) $\varphi$ is injective.} By (C3) and (B0),
$\varphi(V(G_1))\cap\varphi(V(G_2))\subseteq W_{S_1}\cap W_{S_2}=W_{S_K}$, so by (B1) it is contained in
$\varphi(V(K))$. If $\varphi(u_1)=\varphi(u_2)$ with $u_i\in V(G_i)$, this element is $\varphi(k)$ for some
$k\in V(K)$, and injectivity of $\varphi_1$ and $\varphi_2$ gives $u_1=k=u_2$.

\emph{(B3) $\varphi$ is an isomorphism onto an induced subgraph.} Edges map to edges by the development rule. Let
$u,w\in V(G)$ with $\varphi(w)=\varphi(u)s$ for some $s\in S$. If $u,w$ lie in a common $G_i$, then
$s\in W_{S_i}\cap S=S_i$, and $uw$ is an edge because $\varphi_i$ is an isomorphism onto an induced subgraph.
Otherwise, say $u\in V(G_1)\setminus V(G_2)$ and $w\in V(G_2)\setminus V(G_1)$. If $s\in S_1$, then
$\varphi(w)\in W_{S_1}\cap W_{S_2}=W_{S_K}$, so $w\in V(K)$ by (B1) and (B2), a contradiction. If $s\in S_2$, then
symmetrically $u\in V(K)$.

\emph{(B4) $\varphi(V(G))$ is gated.} The key point is the claim below: after the $W_{S_K}$-part of a vertex is
split off, all left descents of the remaining factor lie on one private side, and this puts the gate on the other
side into $\varphi(V(K))$. Let $x$ be a vertex of $\Cay(W_G,S)$, that is, $x\in W_G$, and let $g_i$ be the gate of $x$ in $\varphi(V(G_i))$.

\emph{Claim: $g_1$ or $g_2$ lies in $\varphi(V(K))$.} Write $x=x_Ky$ with $x_K\in W_{S_K}$ and $y$ $S_K$-reduced
(C4). Suppose first that $y=1$. Then $x\in W_{S_K}$, and as $1=\varphi(v_0)\in\varphi(V(G_2))$, the gate $g_2$ lies
in $I(x,1)\subseteq W_{S_K}$ (Lemma~\ref{lem:residue}(a)), so $g_2\in\varphi(V(K))$ by (B1). Now let $y\neq1$, and let
$D=\{s\in S:|sy|<|y|\}$ be its left descent set. It is nonempty, it is disjoint from $S_K$ by (C4), and it is
spherical by (C5). By (B0) and (C1), $D$ cannot contain both a label of $S_1\setminus S_K$ and a label of
$S_2\setminus S_K$, since these generate an infinite dihedral group. As $S=S_1\cup S_2$, we may assume
$D\subseteq S_1\setminus S_K$. Then $|ty|=|y|+1$ for all $t\in S_2$, so $y$ is $S_2$-reduced (C4). Since
$x=x_Ky$ with $x_K\in W_{S_K}\subseteq W_{S_2}$, the gate of $x$ in $W_{S_2}$ is $x_K$ (Lemma~\ref{lem:residue}(b)).
By Lemma~\ref{lem:gatecompose}, $g_2$ is the gate of $x_K$ in $\varphi(V(G_2))$, and as in the case $y=1$,
$g_2\in\varphi(V(K))$.

\emph{Conclusion.} Say $g_2\in\varphi(V(K))\subseteq\varphi(V(G_1))$. We show that $g_1$ is a gate of $x$ in
$\varphi(V(G))$. For $z\in\varphi(V(G_1))$ we have $d(x,z)=d(x,g_1)+d(g_1,z)$. For $z\in\varphi(V(G_2))$ we have
$d(x,z)=d(x,g_2)+d(g_2,z)$, and as $g_2\in\varphi(V(G_1))$, $d(x,g_2)=d(x,g_1)+d(g_1,g_2)$. Hence
$d(x,z)=d(x,g_1)+d(g_1,g_2)+d(g_2,z)\ge d(x,g_1)+d(g_1,z)\ge d(x,z)$, so equality holds.

This completes the induction for (i) and (ii). The image $Y=\varphi(V(G))$ is convex in the partial cube
$\Cay(W_G,S)$ (C2), so the subgraph it induces is a partial cube, and so is $G$. For (iii), the $\Theta$-classes of
the induced subgraph on $Y$ are the nonempty intersections of the walls with its edge set (Section~\ref{sec:pc} and
(C2)). Since $\varphi$ is an isomorphism onto this subgraph, (iii) follows; the edge
$\{\varphi(v),\varphi(v)\ell(vu)\}$ lies on the wall of $\varphi(v)\ell(vu)\varphi(v)^{-1}$ by definition.
\end{proof}

\subsection{The converse}

With the following theorem we prove the converse of Theorem~\ref{thm:embed}, so that Coxeter amalgams are exactly
the finite gated subgraphs of Coxeter Cayley graphs (Corollary~\ref{cor:char}).

\begin{theorem}\label{thm:converse}
Let $(W,S)$ be a Coxeter system with $S$ finite, and $Y$ a finite nonempty set of vertices that is gated in
$\Cay(W,S)$. Then the subgraph induced by $Y$ is a Coxeter amalgam.
\end{theorem}
\begin{proof}
Recall that the vertices of $\Cay(W,S)$ are the elements of $W$, so $Y\subseteq W$, and that $us$ is the neighbour
of $u$ along the edge with generator $s$. We identify $Y$ with the subgraph it induces and write $T_u=T_u(Y)$ as in
Lemma~\ref{lem:coxeter}. We use induction on $|Y|$.

If $m(s,t)<\infty$ whenever $s,t\in T_u$ for some $u\in Y$, then $Y=uW_T$ for some $T\subseteq S$ by
Lemma~\ref{lem:coxeter}(c). As $Y$ is finite, $T$ is spherical, and $Y$ induces a copy of $\Cay(W_T,T)$, which is a
Coxeter amalgam.

Otherwise there are $u\in Y$ and $s,t\in T_u$ with $m(s,t)=\infty$. We show that $Y$ is the gated amalgam of two
proper gated subsets. Let $J=S\setminus\{s,t\}$ and $K=Y\cap uW_J$. Then $K$ is gated, as an intersection of gated
sets (Lemma~\ref{lem:residue}), and it contains $u$ but neither $us$ nor $ut$. For $x\in Y$ let $\pi(x)$ be the gate
of $x$ in $uW_J$. It lies on a geodesic from $x$ to $u$, hence in $Y$, so $\pi(x)\in K$ is also the gate of $x$ in
$K$.

\emph{Claim 1. The vertices $us$ and $ut$ lie in different components of the graph $Y\setminus K$.} Put
$w(x)=\pi(x)^{-1}x$; by Lemma~\ref{lem:residue}(b), $w(x)$ is $J$-reduced. For $x\in Y\setminus K$ let $A(x)$ be the left descent set of $w(x)\neq1$. It is nonempty, disjoint from $J$
by (C4), and spherical by (C5). As $m(s,t)=\infty$, we get $A(x)=\{s\}$ or $A(x)=\{t\}$.

Let $x$ and $x'=xa$ be adjacent in $Y\setminus K$. If $\pi(x)=\pi(x')$, then $w(x')=w(x)a$; say
$|w(x)a|=|w(x)|+1$. For $b\in A(x)$ we have $|bw(x)a|\le|bw(x)|+1=|w(x)|<|w(x)a|$, so
$b\in A(x')$, and $A(x)=A(x')$. If $k=\pi(x)$ and $k'=\pi(x')$ are distinct, then $d(x',k)=d(x',k')+d(k',k)\le d(x,k)+1$
and symmetrically $d(x,k')=d(x,k)+d(k,k')\le d(x',k')+1$. Adding these gives $d(k,k')=1$ and $d(x,k)=d(x',k')$, so the
edges $xx'$ and $kk'$ are in relation $\Theta$ and lie on a common wall (C2). Its reflection $r$ exchanges the ends of
every edge of the wall, so $x'=rx$ and $k'=rk$, and $w(x')=(rk)^{-1}rx=w(x)$. So $A$ is constant on the components of
$Y\setminus K$. Since $w(us)=s$ and $w(ut)=t$, Claim~1 follows.

Let $C$ be the component of $us$ in $Y\setminus K$, and put $Y_1=K\cup C$ and $Y_2=Y\setminus C$. Then
$Y_1\cup Y_2=Y$ and $Y_1\cap Y_2=K$, no edge joins $C$ to $Y\setminus Y_1$, and by Claim~1, $ut\notin Y_1$ and
$us\notin Y_2$, so both sets are proper subsets of $Y$.

\emph{Claim 2. The sets $Y_1$ and $Y_2$ are gated in $\Cay(W,S)$.} We show that $Y_1$ is gated in $Y$; the argument
for $Y_2$ is the same. Let $x\in Y\setminus Y_1$ and $a\in Y_1$. If $a\in K$, the gate $\pi(x)$ lies on a geodesic
from $x$ to $a$. If $a\in C$, a geodesic from $x$ to $a$ lies in $Y$ and passes through some $k\in K$, so
$d(x,a)=d(x,k)+d(k,a)=d(x,\pi(x))+d(\pi(x),k)+d(k,a)\ge d(x,\pi(x))+d(\pi(x),a)$. So $\pi(x)$ is the gate of $x$ in
$Y_1$. By Lemma~\ref{lem:gatecompose}, $Y_1$ and $Y_2$ are gated in $\Cay(W,S)$.

By Claim~2 and induction, $Y_1$ and $Y_2$ induce Coxeter amalgams, and $Y$ is their gated amalgam.
\end{proof}

\begin{corollary}\label{cor:char}
A finite graph is a Coxeter amalgam if and only if it is isomorphic to a gated subgraph of the Cayley graph of a
Coxeter system $(W,S)$ with $S$ finite. In this case one can take $(W,S)=(W_G,S(G))$.
\end{corollary}
\begin{proof}
Theorems~\ref{thm:embed} and~\ref{thm:converse}.
\end{proof}

Lemma~\ref{lem:gatedsub} is a special case. The splitting argument in the proof of Theorem~\ref{thm:converse} does
not use that $Y$ is finite: every gated subgraph of a Coxeter Cayley graph with two generators $s,t$ at a vertex such
that $m(s,t)=\infty$ is a gated amalgam of two proper gated subgraphs. Gated subgraphs of Coxeter Cayley graphs, and
more generally of bipartite mediangle graphs, also have a local description: a connected subgraph is gated if and only if it
contains every convex even cycle with which it shares two consecutive edges~\cite[Proposition~6.5]{Ge};
Lemma~\ref{lem:coxeter}(b) is the easy direction.

\subsection{Realizability}\label{sec:realizability}

We show that finite convex subgraphs of Coxeter Cayley graphs are tope graphs of fibers of realizable oriented
matroids. Each ingredient is classical (compare~\cite[proof of Proposition~16]{BCK}, the Tits
cone~\cite[Section~5.13]{Hu}, and the description of convex sets of chambers as intersections of
roots~\cite[Chapter~3]{AB}), but we know of no reference for the statement, so we include a proof.

\begin{figure}[t]
\centering
\input{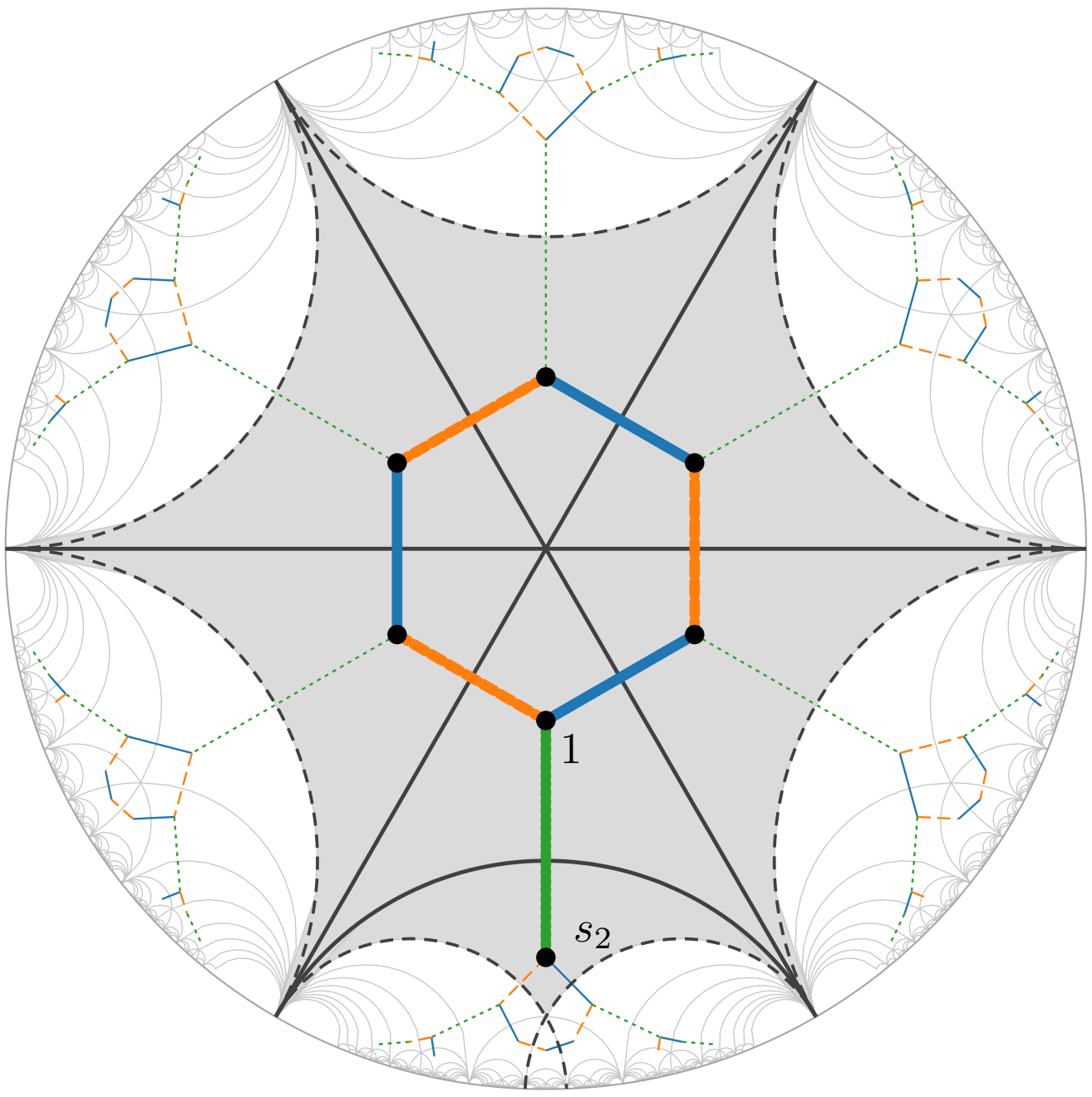}
\caption{The hexagon with a pendant edge (Example~\ref{ex:H}) in its Coxeter group $W_H$, the hyperbolic triangle
group with angles $\pi/3,0,0$. Its chambers tile the hyperbolic plane, drawn here as a disk in the Poincar\'e model, by
triangles with two ideal vertices. The thin lines are the tiling by chambers and its dual graph
$\Cay(W_H,S)$, with edges coloured and styled by generator as in Figure~\ref{fig:typing} (only chambers of small length are
drawn). The shaded chambers and thick edges are the image $Y=\langle s_0,s_1\rangle\cup\{s_2\}$ of the development,
a gated subgraph isomorphic to $H$ (Theorem~\ref{thm:embed}). The $4$ walls crossing $Y$ (solid) and the $7$
boundary walls of $Y$ (dashed) form a finite arrangement, a realizable oriented matroid of rank $3$
(Proposition~\ref{prop:realize}). Its topes positive on the boundary walls are the $7$ shaded chambers, and their
tope graph is $H$.}
\label{fig:H}
\end{figure}

The geometric picture is as follows. If $W$ is finite, $\Cay(W,S)$ is the tope graph of the reflection arrangement
of $W$, an oriented matroid, and there is nothing to prove. If $W$ is infinite, the reflecting hyperplanes of the Tits representation are infinitely many. The closures of the
chambers $wC$, $w\in W$ (defined below), cover the Tits cone, a convex cone that in general is neither open nor
closed~\cite[Section~5.13]{Hu}. The hyperplanes are locally finite in its interior, and $\Cay(W,S)$ is the graph of
the chambers, two chambers being adjacent if they share a facet. For a finite convex set $Y\subseteq W$ we keep the finitely many hyperplanes that cross $Y$ or bound
it, and restrict to the open cone cut out by the bounding ones. Figure~\ref{fig:H} shows this for
Example~\ref{ex:H}.

Let $(W,S)$ be a Coxeter system with $S$ finite. Let $V=\mathbb R^S$ with basis $(\alpha_s)_{s\in S}$, and let $B$
be the symmetric bilinear form on $V$ with $B(\alpha_s,\alpha_t)=-\cos(\pi/m(s,t))$ for all $s,t\in S$, read as $-1$
if $m(s,t)=\infty$. In particular $B(\alpha_s,\alpha_s)=1$ for every $s\in S$. For $s\in S$ let $\sigma_s$ be the
linear map $\sigma_s(v)=v-2B(\alpha_s,v)\alpha_s$, $v\in V$. The assignment $s\mapsto\sigma_s$ extends to a faithful
representation of $W$ on $V$, the \emph{Tits representation}, and every $w\in W$ preserves
$B$~\cite[Sections~5.3--5.4]{Hu}. We write $wv$ for the image of $v\in V$ under $w\in W$, and, as the representation
is faithful, we identify each $w\in W$ with the linear map $v\mapsto wv$.

The \emph{roots} are the vectors $w\alpha_s$ with $w\in W$ and $s\in S$. Every root is a nonnegative or a
nonpositive linear combination of the vectors $\alpha_s$, $s\in S$, and is called \emph{positive} or
\emph{negative} accordingly~\cite[Theorem~5.4]{Hu}. For a root $\beta$ let $\sigma_\beta$ be the linear map
$\sigma_\beta(v)=v-2B(\beta,v)\beta$, $v\in V$. If $\beta=w\alpha_s$ with $w\in W$ and $s\in S$, then
$\sigma_\beta=wsw^{-1}$, so $\sigma_\beta$ is a reflection of $W$. Every root $\beta$ satisfies $B(\beta,\beta)=1$,
since $W$ preserves $B$. Hence, if a root $\gamma$ is a multiple $c\beta$ of a root $\beta$, then $c^2=1$, so
$\gamma=\pm\beta$; and $\sigma_{-\beta}=\sigma_\beta$. Conversely, if $\beta$ and $\gamma$ are roots with
$\sigma_\gamma=\sigma_\beta$, then $\gamma=\pm\beta$, since $\sigma_\beta(\gamma)=\sigma_\gamma(\gamma)=-\gamma$ and
the $(-1)$-eigenspace of $\sigma_\beta$ is $\mathbb R\beta$. Every reflection $wsw^{-1}$, with $w\in W$ and $s\in S$,
equals $\sigma_\beta$ for the root $\beta=w\alpha_s$. We call $\beta$ and $-\beta$ the \emph{roots} of this
reflection. By the above, these are its only roots, and roots of distinct reflections are not proportional.
Moreover, for every $s\in S$, the map $s$ permutes the positive roots other than
$\alpha_s$~\cite[Proposition~5.6]{Hu}.

$W$ acts on the dual space $V^*$ by $(w\cdot\xi)(v)=\xi(w^{-1}v)$ for $w\in W$, $\xi\in V^*$ and $v\in V$. For
$\beta\in V$ write $\beta^\perp=\{\xi\in V^*:\xi(\beta)=0\}$. Let $C=\{\xi\in V^*:\xi(\alpha_s)>0\text{ for all
}s\in S\}$, an open simplicial cone. For $w\in W$ the \emph{chamber} $wC=\{w\cdot\xi:\xi\in C\}$ equals
$\{\xi\in V^*:\xi(w\alpha_s)>0\text{ for all }s\in S\}$, and its closure $w\overline C$ has the facets
$w\overline C\cap(w\alpha_s)^\perp$, $s\in S$.

\begin{lemma}\label{lem:sides}
Let $\beta$ be a root and $P_\beta=\{w\in W:w^{-1}\beta\text{ is positive}\}$.
\begin{itemize}
\item[(a)] $P_\beta$ and $P_{-\beta}=W\setminus P_\beta$ are the two half-spaces of the wall of $\sigma_\beta$.
\item[(b)] Let $w\in W$ and $\xi\in wC$. Then $\xi(\beta)>0$ if $w\in P_\beta$, and $\xi(\beta)<0$ otherwise.
\item[(c)] Let $w\in W$, $s\in S$, and let $\xi$ lie in the relative interior of the facet
$w\overline C\cap(w\alpha_s)^\perp$. Then $w\overline C\cup ws\overline C$ is a neighbourhood of $\xi$ in $V^*$.
\end{itemize}
\end{lemma}
\begin{proof}
(a) For an edge $\{w,ws\}$ of $\Cay(W,S)$, with $w\in W$ and $s\in S$, we have $(ws)^{-1}\beta=s(w^{-1}\beta)$. As $s$ permutes the positive roots other than
$\alpha_s$, the signs of $w^{-1}\beta$ and $(ws)^{-1}\beta$ differ if and only if $w^{-1}\beta=\pm\alpha_s$, that is,
if and only if $wsw^{-1}=\sigma_\beta$. So membership in $P_\beta$ changes exactly along the edges of the wall of
$\sigma_\beta$. By (C2), $P_\beta$ is a union of half-spaces of this wall, and it is neither empty nor all of $W$.
(b) $\xi(\beta)=(w^{-1}\cdot\xi)(w^{-1}\beta)$ with $w^{-1}\cdot\xi\in C$, and the root $w^{-1}\beta$ is a nonzero
nonnegative or nonpositive combination of the $\alpha_t$, $t\in S$; it is positive if and only if $w\in P_\beta$.
(c) Applying the linear map $\xi\mapsto w^{-1}\cdot\xi$, which maps $wC$ to $C$ and $wsC$ to $sC$, we may assume
$w=1$. Then $\xi(\alpha_s)=0$ and $\xi(\alpha_t)>0$ for $t\in S\setminus\{s\}$. Let $\eta\in V^*$ be close to
$\xi$. If $\eta(\alpha_s)\ge0$, then $\eta\in\overline C$. If $\eta(\alpha_s)<0$, then
$(s\cdot\eta)(\alpha_s)=-\eta(\alpha_s)>0$, and for $t\in S\setminus\{s\}$,
$(s\cdot\eta)(\alpha_t)=\eta(\alpha_t)-2B(\alpha_s,\alpha_t)\eta(\alpha_s)$ is close to $\xi(\alpha_t)>0$. So
$s\cdot\eta\in C$ and $\eta\in sC$.
\end{proof}

\begin{proposition}\label{prop:realize}
Let $(W,S)$ be a Coxeter system with $S$ finite and $Y$ a finite nonempty convex set of vertices of $\Cay(W,S)$. Let
$\cE$ be the set of walls that separate two elements of $Y$, and $\cF$ the set of walls of the edges $\{a,as\}$
with $a\in Y$, $s\in S$ and $as\notin Y$. Then there is a realizable simple OM $\cM$ of rank at most $|S|$ on $\cE\sqcup\cF$
such that:
\begin{itemize}
\item[(a)] the topes of $\cM$ that are positive on $\cF$ form a convex subgraph of $G(\cM)$ isomorphic to the subgraph
of $\Cay(W,S)$ induced by $Y$, and each element $e\in\cE$ corresponds to the $\Theta$-class of the wall $e$;
\item[(b)] $\fib_\cF(\cM)$ is a realizable simple COM whose tope graph is isomorphic to the subgraph induced by $Y$.
\end{itemize}
\end{proposition}
\begin{proof}
\emph{Boundary walls.} Let $a\in Y$ and $s\in S$ with $as\notin Y$, and put $\beta=a\alpha_s$. Then $a\in P_\beta$. If some $y\in Y$
were in $P_{-\beta}$, the walls separating $as$ from $y$ would be those separating $a$ from $y$ except the wall of
$\sigma_\beta=asa^{-1}$, so $d(as,y)=d(a,y)-1$ by (C2), and $as\in I(a,y)\subseteq Y$, a contradiction. Hence
$Y\subseteq P_\beta$. In particular no wall of $\cF$ separates two elements of $Y$, so $\cE\cap\cF=\emptyset$, and
for each $f\in\cF$ the root $\beta_f=a\alpha_s$ does not depend on the choice of the edge $\{a,as\}$ on $f$ with
$a\in Y$ and $as\notin Y$: two such roots are roots of the reflection of $f$, hence equal up to sign, and $Y$ lies
in $P_\beta$ for each of them, so they are equal, as $Y\neq\emptyset$ and $P_\beta\cap P_{-\beta}=\emptyset$. For
each $e\in\cE$ choose one of the two roots $\beta_e$ of the reflection of $e$.

\emph{The OM.} Let $\cM$ be the OM of the vectors $(\beta_x)_{x\in\cE\sqcup\cF}$, whose covectors are the sign
vectors $(\operatorname{sign}\xi(\beta_x))_{x\in\cE\sqcup\cF}$ with $\xi\in V^*$. It is realizable of rank at most
$\dim V=|S|$, and it is simple, because the $\beta_x$ are nonzero and pairwise non-proportional. In the rest of the
proof a \emph{hyperplane} is one of the hyperplanes $\beta_x^\perp$, $x\in\cE\sqcup\cF$. The topes of $\cM$ are the
sign vectors of the $\xi\in V^*$ that lie on no hyperplane. Let $R=\{\xi\in V^*:\xi(\beta_x)>0\text{ for all
}x\in\cF\}$, an open convex cone. The topes of $\cM$ positive on $\cF$ are the sign vectors of the points of $R$ on
no hyperplane.

For $a\in Y$ and $s\in S$, the root $\beta=a\alpha_s$ is $\pm\beta_x$ for some $x\in\cE\sqcup\cF$: if $as\in Y$,
the wall of $asa^{-1}$ separates $a$ and $as$ and lies in $\cE$; otherwise it lies in $\cF$. For $a\in Y$ let
$\tau_a$ be the sign vector on $\cE\sqcup\cF$ with $\tau_a(x)=+$ if $a\in P_{\beta_x}$ and $\tau_a(x)=-$ otherwise. By Lemma~\ref{lem:sides}(b) and
$Y\subseteq P_{\beta_f}$ for $f\in\cF$, every point of $aC$ lies in $R$, on no hyperplane, with sign vector
$\tau_a$.

\emph{Every point of $R$ on no hyperplane lies in some $aC$, $a\in Y$.} Let $\xi$ be such a point. Its sign vector
is constant on a neighbourhood $U$ of $\xi$. For $a\in Y$, the chamber $aC$ is the set of $\xi'\in V^*$ with
$\xi'(a\alpha_s)>0$ for all $s\in S$, and each $a\alpha_s$ is $\pm\beta_x$ for some $x\in\cE\sqcup\cF$, so
membership in $aC$ depends only on the sign vector. So it suffices to show that some $\xi'\in U$ lies in $aC$ for
some $a\in Y$. Fix $a_0\in Y$ and $\xi_0\in a_0C$. The set of $\xi'\in V^*$ for which the segment $[\xi_0,\xi']$
meets $\beta_x^\perp\cap\beta_y^\perp$ for some distinct $x,y\in\cE\sqcup\cF$ lies in the finite union of the proper
subspaces spanned by $\xi_0$ and such an intersection $\beta_x^\perp\cap\beta_y^\perp$. So we may choose $\xi'\in U$ such that $[\xi_0,\xi']$ meets no such intersection. The
segment lies in the convex set $R$, and since $\xi_0$ lies on no hyperplane, it meets each hyperplane in at most one point
and crosses it there. Follow the segment from $\xi_0$. While it is in a cone $aC$ with $a\in Y$, it can leave $aC$ only
through a point $p$ of a facet $a\overline C\cap(a\alpha_s)^\perp$, $s\in S$; since $p$ lies on no hyperplane other
than $(a\alpha_s)^\perp$, $p$ lies in the relative interior of that facet. If $as\notin Y$, then $a\alpha_s=\beta_x$ with $x\in\cF$, which contradicts $p\in R$.
So $as\in Y$, and by Lemma~\ref{lem:sides}(c) the segment continues into $asC$. There are finitely many hyperplanes,
each crossed at most once, so the endpoint $\xi'$ lies in some $aC$ with $a\in Y$.

\emph{Conclusion.} So the topes of $\cM$ positive on $\cF$ are exactly the $\tau_a$, $a\in Y$. Let $a,a'\in Y$ be
distinct. Every wall separating $a$ and $a'$ separates two adjacent vertices of a geodesic from $a$ to $a'$, which
lies in $Y$ as $Y$ is convex, so the wall lies in $\cE$. By Lemma~\ref{lem:sides}(a), the elements
$x\in\cE\sqcup\cF$ with $\tau_a(x)\neq\tau_{a'}(x)$ are exactly the walls separating $a$ and $a'$, and their number
is $d(a,a')$ by (C2). So $a\mapsto\tau_a$ is an isomorphism from the subgraph induced by $Y$ onto the subgraph of
$G(\cM)$ induced by these topes, and an edge of $Y$ on a wall $e\in\cE$ is mapped to an edge along which $e$
changes. These topes form the set of topes $T$ of $\cM$ with $T_x=+$ for all $x\in\cF$, an intersection of
halfspaces of the partial cube $G(\cM)$, which is convex. This proves~(a), and (b) follows from
Lemma~\ref{lem:convexfiber}: here $\cF$ is the set of elements constant on the convex subgraph, since every
$e\in\cE$ changes along an edge of it.
\end{proof}

\begin{proof}[Proof of Theorem~\ref{thm:C}]
By Theorems~\ref{thm:embed} and~\ref{thm:converse}, a finite graph is a Coxeter amalgam if and only if it is
isomorphic to a gated subgraph of a Coxeter Cayley graph of finite rank. Let $G$ be a Coxeter amalgam. By
Theorem~\ref{thm:embed}, $G$ is isomorphic to the subgraph of
$\Cay(W_G,S)$ induced by a convex set $Y\subseteq W_G$, with $S$ finite. Proposition~\ref{prop:realize} gives a realizable OM
$\cM$ of rank at most $|S|$ and a convex subgraph of $G(\cM)$ isomorphic to $G$. So $G$ is the tope graph of the
simple realizable COM $\fib_\cF(\cM)$, and by Lemma~\ref{lem:convexfiber} every simple COM whose tope graph is
isomorphic to $G$ is a fiber of a realizable OM.
\end{proof}

The oriented matroid in the proof of Theorem~\ref{thm:C} has rank at most the number $|S|$ of labels of the finest
typing of $G$. Its elements are the walls in $\cE\sqcup\cF$ of Proposition~\ref{prop:realize}, for
$Y=\varphi(V(G))$, where $\varphi$ is the development of $G$. The walls in $\cE$ separate two vertices of $Y$; by Theorem~\ref{thm:embed}(iii) they correspond
to the $\Theta$-classes of $G$, and every oriented matroid whose tope graph has a convex subgraph isomorphic to $G$
has at least that many elements. The walls in $\cF$ bound $Y$: they are the walls of the reflections
$\varphi(v)s\varphi(v)^{-1}$ with $v\in V(G)$ and $s\in S\setminus S_v$. There are at most $\sum_{v\in V(G)}(|S|-\deg v)$ of
them, one for each edge of $\Cay(W_G,S)$ that leaves $Y$, and usually far fewer, since many of these edges lie on
a common wall. For instance, if $v\in V(G)$, an edge of $G$ at $v$ has label $t$, and $s\in S\setminus S_v$ satisfies
$m(s,t)=2$, then
the edges $\{\varphi(v),\varphi(v)s\}$ and $\{\varphi(v)t,\varphi(v)ts\}$ lie on the same wall.

\begin{remark}\label{rem:notfinite}
In general $\cM$ is not a reflection arrangement, and the Tits cone of an infinite Coxeter group is needed. For
instance, one can argue with Lemma~\ref{lem:coxeter}(a) that the hexagon with a pendant edge of Example~\ref{ex:H}
is not isomorphic to a convex subgraph of the Cayley graph of any finite Coxeter group: the labels of the hexagon
and of the pendant edge would generate a special subgroup whose Coxeter diagram is a triangle.
\end{remark}

\section{Infinite Coxeter amalgams and cell complexes}\label{sec:cat0}

In this section we extend the embedding to infinite graphs built from Coxeter amalgams, and we attach to each such
graph a complex of Coxeter polytopes, one for each cell, which we compare with the Davis complex. This proves
Theorem~\ref{thm:D}.

\subsection{Ind-Coxeter amalgams}\label{sec:infinite}

Coxeter amalgams are finite. The embedding extends to infinite graphs that are built from them in the following
sense.

\begin{definition}\label{def:exhaust}
A connected graph $G$ is an \emph{ind-Coxeter amalgam} if it is the union of a directed family of finite gated
subgraphs that are Coxeter amalgams, that is, a family in which any two members lie in a third; equivalently, every
finite set of vertices of $G$ is contained in a finite gated subgraph of $G$ that is a Coxeter amalgam.
\end{definition}

A finite graph is an ind-Coxeter amalgam if and only if it is a Coxeter amalgam. An ind-Coxeter amalgam is bipartite,
since every cycle lies in a bipartite subgraph.

\begin{theorem}\label{thm:embedlf}
Let $G$ be an ind-Coxeter amalgam. Its finest typing satisfies (T1) and (T2), so $(W_G,S)$ is
defined, with $S$ possibly infinite. For every vertex $v_0$ the development $\varphi$ exists. It is an isomorphism of
$G$ onto a gated subgraph of $\Cay(W_G,S)$, and two edges of $G$ are in the same $\Theta$-class if and only if their
images lie on the same wall. Moreover, let $H\ni v_0$ be a finite gated subgraph of $G$ that is a Coxeter amalgam, and
$T=S_G(H)$. Then two edges of $H$ have the same label in $H$ if and only if they have the same label in $G$, the
Coxeter system of $H$ is $(W_T,T)$, and $\varphi|_{V(H)}$ is the development of $H$.
\end{theorem}
\begin{proof}
Let $\mathcal H$ be the set of finite gated subgraphs of $G$ that are Coxeter amalgams and contain $v_0$. Every finite
subgraph of $G$ lies in a member of $\mathcal H$; in particular any two members lie in a third. If $H\subseteq H'$
are in $\mathcal H$, then $H$ is gated in $H'$. A $2$-face of $G$ contained in $H\in\mathcal H$ is a $2$-face of
$H$, and conversely, as $H$ is convex. Write $S_H=S_G(H)$ for the set of labels of the edges of $H$.

We first show that the labels and the Coxeter matrices of the members of $\mathcal H$ are restrictions of those of
$G$. Let $H\in\mathcal H$, and let $e,e'$ be edges of $H$. A chain of $2$-faces of $G$ from $e$ to $e'$ is finite,
so it lies in some $H'\supseteq H$ in $\mathcal H$, and (G1) for $(H',H)$ shows that $\ell(e)=\ell(e')$ if and only
if $\ell_H(e)=\ell_H(e')$. Two edges at a vertex, or two $2$-faces, lie in a common member of $\mathcal H$, so (T1)
and (T2) for $G$ follow from (T1) and (T2) for that member. Similarly, for $s\neq t\in S_H$ a $2$-face of $G$
carrying $s,t$ lies in some $H'\supseteq H$ in $\mathcal H$, and (G2) for $(H',H)$ gives a $2$-face of $H$ carrying
$s,t$. Hence the Coxeter matrix of $H$ is $m|_{S_H}$, and the Coxeter group $W_H$ of $H$ is the Coxeter group of
$(S_H,m|_{S_H})$.

For $H\subseteq H'$ in $\mathcal H$, the map $W_H\to W_{H'}$ induced by $S_H\subseteq S_{H'}$ is an injective,
length-preserving isomorphism onto a special subgroup (C3). Since every relation of $W_G$ involves two generators,
$W_G$ is the direct limit of the groups $W_H$, each map $W_H\to W_G$ is injective, and the word length of $W_G$
restricts to that of $W_H$. So distances between elements of $W_H$ are the same in $\Cay(W_H,S_H)$ and in
$\Cay(W_G,S)$.

Every closed walk of $G$ lies in some $H\in\mathcal H$, where the development rule is consistent by
Theorem~\ref{thm:embed}. So the development $\varphi$ exists, and its restriction to $V(H)$ is the development of $H$
followed by $W_H\to W_G$. Injectivity, and the fact that $\varphi(u')=\varphi(u)s$ implies that $uu'$ is an edge,
follow from Theorem~\ref{thm:embed}(i) for an $H$ containing $u,u'$ with $s\in S_H$. So $\varphi$ is an isomorphism
of $G$ onto an induced subgraph of $\Cay(W_G,S)$.

This subgraph is gated. Let $x\in W_G$; then $x\in W_H$ for some $H\in\mathcal H$. Let $g$ be the gate of $x$ in
$\varphi(V(H))$ inside $\Cay(W_H,S_H)$. Let $z\in\varphi(V(G))$, take $H'\supseteq H$ in $\mathcal H$ with
$z\in\varphi(V(H'))$, and let $g'$ be the gate of $x$ in $\varphi(V(H'))$ inside $\Cay(W_{H'},S_{H'})$. As
$1\in\varphi(V(H'))$, $g'$ lies on a geodesic from $x$ to $1$, hence in $W_H$ (Lemma~\ref{lem:residue}(a)). By
Theorem~\ref{thm:embed}(iv) for $(H',H)$, $g'\in\varphi(V(H))$, and therefore $g'=g$. Since distances in
$\Cay(W_{H'},S_{H'})$ are those of $\Cay(W_G,S)$, we get $d(x,z)=d(x,g)+d(g,z)$.

Finally, any two edges of $G$ lie in a common $H\in\mathcal H$, which is convex, hence isometric, in $G$; so they are
in relation $\Theta$ in $G$ if and only if they are in $H$. By Theorem~\ref{thm:embed}(iii) this happens if and only
if their images lie on the same wall of $\Cay(W_H,S_H)$, that is, if their reflections in $W_H\subseteq W_G$
coincide.
\end{proof}

\begin{remark}\label{rem:indchar}
Conversely, let $(W,S)$ be a Coxeter system and $Y$ a gated subgraph of $\Cay(W,S)$. Then $Y$ is an ind-Coxeter
amalgam if and only if every finite set of vertices of $Y$ lies in a finite gated subgraph of $Y$. Indeed, such a
finite gated subgraph $Z$ is gated in $\Cay(W,S)$ (Lemma~\ref{lem:gatecompose}). Its edges use a finite set $T$ of
generators, so $Z$ lies in a coset $uW_T$, which is convex and induces a copy of $\Cay(W_T,T)$
(Lemma~\ref{lem:residue}(a), which holds for arbitrary $S$ by the remark after (C5)). Hence $Z$ is gated in that copy, and it is a Coxeter amalgam by
Theorem~\ref{thm:converse}.

The condition is not automatic. If $S$ is finite, $W$ is infinite and $m(s,t)<\infty$ for all $s,t\in S$, then the
finite gated subgraphs of $\Cay(W,S)$ are the cosets $uW_T$ with $T$ spherical (Lemma~\ref{lem:coxeter}(d)), and
their diameters are bounded. So $\Cay(W,S)$ is gated in itself but is not an ind-Coxeter amalgam. An example is the
hexagonal tiling of the plane, the Cayley graph of the affine Coxeter group of type $\tilde A_2$.
\end{remark}

\subsection{Cells}

Let $G$ be an ind-Coxeter amalgam (Definition~\ref{def:exhaust}), for instance a Coxeter amalgam, and
$\varphi$ the development of $G$ based at a vertex $v_0$. A \emph{cell} of $G$ is a gated subgraph that is isomorphic to the Cayley graph of a
finite Coxeter group. Vertices and edges are cells.

\begin{lemma}\label{lem:cells}
\begin{itemize}
\item[(a)] A subgraph $C$ of $G$ is a cell if and only if $\varphi(V(C))=wW_T$ for some $w$ and some spherical
$T\subseteq S$; then $T=S_G(C)$, and $T\subseteq S_v$ for every $v\in C$.
\item[(b)] Two cells are disjoint or intersect in a cell. The cells contained in a cell $C$ with
$\varphi(V(C))=wW_T$ are the preimages of the cosets $uW_U\subseteq wW_T$, $U\subseteq T$.
\item[(c)] If $T\subseteq S_v$ is spherical, then $\varphi(v)W_T\subseteq\varphi(V(G))$. So the cells containing $v$
correspond to the spherical subsets of $S_v$.
\item[(d)] Let $H$ be a gated subgraph of $G$. The cells of $G$ contained in $H$ are the gated subgraphs of $H$
isomorphic to Cayley graphs of finite Coxeter groups, and a cell $C\ni v$ of $G$ lies in $H$ as soon as $H$
contains the edges of $C$ at $v$.
\end{itemize}
\end{lemma}
\begin{proof}
All statements concern finitely many vertices and labels at a time. Every finite set of vertices of $G$ lies in a
finite gated subgraph $H\ni v_0$ of $G$ that is a Coxeter amalgam, and by Theorem~\ref{thm:embedlf} the labels, the
Coxeter system and the development of $H$ are those of $G$ restricted to $H$. A subgraph of $H$ is gated in $G$ if
and only if it is gated in $H$ (Lemma~\ref{lem:gatecompose}). So we may assume that $G$ is a Coxeter amalgam.

(a) A coset $wW_T\subseteq\varphi(V(G))$ with $T$ spherical is gated in $\Cay(W_G,S)$ and induces a copy of
$\Cay(W_T,T)$ (Lemma~\ref{lem:residue}), so its preimage is a cell. Conversely let $C$ be a cell, $v\in C$ and
$T=S_G(C)$. By Lemma~\ref{lem:coxtyping}(a) the Coxeter group $W_C$ of the graph $C$ is finite, every label of $C$ occurs
at every vertex of $C$, and the development of $C$ based at $v$ is a bijection onto $W_C$. By
Lemma~\ref{lem:restrict}, $W_C\cong W_T$, so $T$ is spherical, and by the uniqueness of developments
$\varphi(v)^{-1}\varphi|_{V(C)}$ is the development of $C$ followed by this isomorphism. Hence
$\varphi(V(C))=\varphi(v)W_T$.

(b) By (C3), $wW_T\cap w'W_U$ is empty or a coset of $W_{T\cap U}$, and the cosets of special subgroups contained in
$wW_T$ are the $uW_U$ with $u\in wW_T$ and $U\subseteq T$. Apply (a).

(c) We proceed by induction along the construction of $G$. If $G$ is the Cayley graph of a finite Coxeter group, then
$\varphi(V(G))=W_G$. Otherwise let $G=G_1\cup_KG_2$, with the notation and base point of the proof of
Theorem~\ref{thm:embed}. If all edges at $v$ with labels in $T$ lie in one $G_i$, the claim follows from the induction
hypothesis for $G_i$. Otherwise $v\in V(K)$, and there are edges $e\in E(G_1)\setminus E(G_2)$ and
$e'\in E(G_2)\setminus E(G_1)$ at $v$ with labels $s,t\in T$. Each has exactly one endpoint in $K$. By
Corollary~\ref{cor:boundary} and Lemma~\ref{lem:amalgamlabels}, $s\in S_1\setminus S_K$ and $t\in S_2\setminus S_K$, so
$m(s,t)=\infty$ by (B0), and $T$ is not spherical by (C1), a contradiction.

(d) The first statement is Lemma~\ref{lem:gatecompose}. For the second, $C\cap H$ is gated in $C$, which is
isomorphic to $\Cay(W_T,T)$ with $T$ spherical. By Lemma~\ref{lem:coxeter}(d), $C\cap H$ corresponds to a coset
$vW_U$, and $U=T$ since it contains all edges of $C$ at $v$.
\end{proof}

\subsection{The cell complex}

We use metric notions from~\cite{BH}. A metric space is \emph{geodesic} if any two points $x,y$ are joined by a
\emph{geodesic}, a path of length $d(x,y)$, and a subset is \emph{convex} if it contains every geodesic between two
of its points. Here the \emph{length} of a path is the supremum, over its subdivisions, of the sums of the distances
of consecutive points. A metric space is a \emph{length space} if the distance of any two points is the infimum of the
lengths of the paths joining them, and \emph{complete} if every Cauchy sequence converges. A path is a \emph{local
geodesic} if every point of its interval of definition has a neighbourhood on which the path is a geodesic. A \emph{geodesic triangle} $\Delta$ with vertices $p,q,r$ consists of three geodesics $[p,q]$,
$[q,r]$, $[r,p]$. A \emph{comparison triangle} for $\Delta$ is a triangle in the Euclidean plane with vertices
$\bar p,\bar q,\bar r$ and the same side lengths, and a point $x\in[p,q]$ has the \emph{comparison point}
$\bar x\in[\bar p,\bar q]$ with $|\bar p-\bar x|=d(p,x)$, and likewise on the other sides. A geodesic metric space is
\emph{CAT(0)} if every geodesic triangle $\Delta$ satisfies
\[
d(x,y)\le|\bar x-\bar y|\qquad\text{for all points }x,y\text{ of }\Delta.
\]
So geodesic triangles are no fatter than their comparison triangles. Convex subsets of Euclidean spaces, hyperbolic
spaces and trees are CAT(0). A CAT(0) space is uniquely geodesic and contractible, its balls are convex, and its
convex subsets are CAT(0). \emph{CAT(1)} spaces are defined in the same way, with comparison triangles on the unit
sphere, except that geodesics are required only between points at distance less than $\pi$ and the inequality only
for geodesic triangles of perimeter less than $2\pi$~\cite[Definition~II.1.1]{BH}. In a CAT(1) space, points at
distance less than $\pi$ are joined by a unique geodesic. A subset $A$ of a CAT(1) space $L$ is \emph{$\pi$-convex}
if every geodesic of $L$ of length less than $\pi$ with both endpoints in $A$ lies in $A$.

A \emph{piecewise Euclidean complex} is built from convex Euclidean polytopes glued along faces by isometries. It
carries the \emph{intrinsic} pseudometric: a \emph{string} is a finite sequence of points in which consecutive points
lie in a common polytope, its length is the sum of the distances of consecutive points measured in these polytopes,
and the distance of two points is the infimum of the lengths of the strings joining them~\cite[Section~I.7]{BH}.
The complex is \emph{locally finite} if every vertex lies in finitely many polytopes, and it has \emph{finitely many
shapes of cells} if its polytopes are isometric to finitely many polytopes. \emph{Piecewise spherical} complexes, built from convex spherical polytopes, are defined in the same way. The
\emph{link} $\Lk(x,\Sigma)$ of a point $x$ of a piecewise Euclidean complex $\Sigma$ is the space of unit vectors at
$x$ that point into the polytopes containing $x$, with the angle metric. It is a piecewise spherical complex with one
cell for each polytope containing $x$~\cite[I.7.38]{BH}, and for a subcomplex $Z\ni x$ the link $\Lk(x,Z)$ is a
subcomplex of $\Lk(x,\Sigma)$.

Let $(W,S)$ be a Coxeter system with $S$ finite. Its \emph{Davis complex} $\Sigma$ is a piecewise Euclidean complex
with vertex set $W$ and $1$-skeleton $\Cay(W,S)$~\cite[Proposition~7.3.4]{Da}. Its cells are the \emph{Coxeter
polytopes} $wP_T$, one for each coset $wW_T$ of a spherical subset $T$. Here $P_T$ is the Coxeter polytope of the
finite Coxeter system $(W_T,T)$ with \emph{Moussong's metric}~\cite[Section~12.1]{Da}, defined as follows.

Let $(W,S)$ be a finite Coxeter system. The form $B$ of Section~\ref{sec:realizability} is then positive
definite~\cite[Theorem~6.4]{Hu}, and we use it as the inner product of the Euclidean space $V$. In this space every
$\alpha_s$ is a unit vector, and every $s\in S$ acts as the orthogonal reflection in the hyperplane $\alpha_s^\perp$.
As the $\alpha_s$ form a basis of $V$, there is a unique point $x_0\in V$ with $B(x_0,\alpha_s)=\frac12$ for all
$s\in S$. Explicitly, $x_0$ is half the sum of the positive roots, because $s$ permutes the positive roots other than
$\alpha_s$. The point $x_0$ lies in the open fundamental chamber $\{y:B(y,\alpha_s)>0\text{ for all }s\in S\}$, at
distance $\frac12$ from the reflecting hyperplane of every generator, and $x_0-sx_0=2B(x_0,\alpha_s)\alpha_s=\alpha_s$
is a unit vector. The \emph{Coxeter polytope} is $P_S=\conv(Wx_0)$. Its vertices are the pairwise distinct points
$wx_0$, $w\in W$, and its edges are the segments $[wx_0,wsx_0]$ with $w\in W$ and $s\in S$~\cite[Lemma~7.3.3]{Da}.
Since $W$ acts by isometries, all edges have length $1$.

Equivalently, $P_S$ is the zonotope $\sum_{\beta\in\Phi^+}[-\tfrac12\beta,\tfrac12\beta]$, where $\Phi^+$ is the set of
positive roots: one unit segment for each reflecting hyperplane. Indeed, let $\xi=B(y,\cdot)$ with $y\in V$ lie in the
chamber $wC$ of some $w\in W$. By Lemma~\ref{lem:sides}(b), $\{\operatorname{sign}\xi(\beta)\,\beta:\beta\in\Phi^+\}
=w\Phi^+$, so $\xi$ is maximal on the zonotope exactly at $\frac12\sum_{\beta\in\Phi^+}\operatorname{sign}\xi(\beta)\,
\beta=wx_0$. As $W$ is finite, every functional that vanishes on no root lies in some chamber~\cite[Section~1.12]{Hu},
so the vertices of the zonotope are the points $wx_0$. Thus $P_S$ is the zonotope of the realizable oriented matroid
of the reflection arrangement of $W$, and its graph is the tope graph $\Cay(W,S)$.

For a spherical subset $T$ of an arbitrary Coxeter system, $P_T$ is this polytope for $(W_T,T)$, which lies in the
span of the $\alpha_s$, $s\in T$. The vertices of $P_T$ correspond to the elements of $W_T$, so the vertex set of
$wP_T$ is $wW_T$, and the faces of $wP_T$ are the $uP_U$ with $uW_U\subseteq wW_T$. For example, the polytope of
$I_2(m)$, the zonotope of $m$ unit vectors at angles $\pi/m$, is the regular $2m$-gon $R_{2m}$ with unit sides, and the polytope of a product is the product of the
polytopes.

In $\Sigma$ the link of every vertex is the \emph{nerve} $L$ of $(W,S)$~\cite[Proposition~7.3.4]{Da}: the simplicial
complex on $S$ whose simplices are the nonempty spherical subsets, in which the simplex of $T$ is a spherical simplex
with edge lengths $\pi-\pi/m(s,t)$, $s\neq t\in T$, the angles of the polygons $R_{2m(s,t)}$. So every edge of $L$
has length at least $\pi/2$; that is, $L$ has \emph{simplices of size $\ge\pi/2$}. Moreover $L$ is \emph{metric
flag}: a set of vertices that are pairwise joined by edges spans a simplex as soon as there is a spherical simplex
with the prescribed edge lengths~\cite[Lemma~12.3.1]{Da}. By Moussong's lemma~\cite[Lemma~I.7.4]{Da}, these two
properties make $L$ a CAT(1) space~\cite[Corollary~12.3.2]{Da}. As $\Sigma$ is simply connected~\cite[Theorem~8.2.13]{Da}, Gromov's link
condition~\cite[Theorem~II.5.4]{BH} then gives \emph{Moussong's theorem}: $\Sigma$ is
CAT(0)~\cite[Theorem~12.3.3]{Da},~\cite{Mou}.

\begin{definition}\label{def:XG}
Let $G$ be an ind-Coxeter amalgam. The \emph{cell complex} $X(G)$ has one Coxeter polytope $P(C)$
for every cell $C$ of $G$: a copy of $P_T$, $T=S_G(C)$, whose vertex set is identified with $V(C)$ by the
development. For cells $C'\subseteq C$, the polytope $P(C')$ is identified with the corresponding face of $P(C)$.
\end{definition}

By Lemma~\ref{lem:cells}(a),(b) this is a piecewise Euclidean complex with $1$-skeleton $G$ in which
$P(C)\cap P(C')=P(C\cap C')$, and it does not depend on the base point of the development, since left translations
by elements of $W_T$ act on $P_T$ by isometries. Only finite sets $T$ occur, so $S$ may be infinite here. We equip
$X(G)$ with its intrinsic metric. If $H$ is a gated subgraph of $G$ that
is itself an ind-Coxeter amalgam, then $X(H)$ is a subcomplex of $X(G)$ by Lemma~\ref{lem:cells}(d).

For a Coxeter amalgam $G$ we show that $X(G)$ is isometric to a convex subcomplex of $\Sigma$, by a local criterion
for convexity. A subcomplex of a simplicial complex is \emph{full} if it contains every simplex whose vertices it
contains. A full subcomplex of a finite CAT(1) piecewise spherical simplicial complex with simplices of size
$\ge\pi/2$ is $\pi$-convex~\cite[Lemma~A.8]{Sw}; the proof is a doubling argument of
Leary~\cite[Appendix~B]{Leary}.

\begin{lemma}\label{lem:convexsub}
Let $\Sigma$ be a locally finite CAT(0) piecewise Euclidean complex with finitely many shapes of cells, and let $Z$ be
a connected subcomplex such that $\Lk(w,Z)$ is $\pi$-convex in $\Lk(w,\Sigma)$ for every vertex $w$ of $Z$. Then $Z$
is convex in $\Sigma$.
\end{lemma}
\begin{proof}
We say that $Z$ is \emph{locally convex at} a point $x\in Z$ if $Z\cap B$ is convex for every sufficiently small ball
$B$ about $x$. A small ball about $x$ is isometric to a ball about the cone point of the Euclidean cone over
$\Lk(x,\Sigma)$, by an isometry that maps its intersection with $Z$ onto the part of the subcone over $\Lk(x,Z)$, and a
geodesic of this cone passes through the cone point exactly when the directions of its endpoints are at distance at
least $\pi$. Hence $Z$ is locally convex at $x$ if and only if $\Lk(x,Z)$ is $\pi$-convex in
$\Lk(x,\Sigma)$~\cite[Lemma~2.1]{Xie}, see also~\cite[proof of Proposition~1.7.1]{DJS}.

\emph{$Z$ is locally convex at every point $x$.} For a vertex this is the hypothesis. Otherwise $x$ lies in the
relative interior of a cell $\sigma$ of $Z$ of positive dimension. Let $w$ be a vertex of $\sigma$ and $r>0$ such that
$Z\cap B(w,r)$ is convex, and choose a point $x'$ of the relative interior of $\sigma$ with $d(w,x')<r/2$. Every ball
$B$ about $x'$ of radius less than $r/2$ lies in $B(w,r)$, so $Z\cap B=(Z\cap B(w,r))\cap B$ is convex, as balls in
CAT(0) spaces are convex. So $Z$ is locally convex at $x'$, and $\Lk(x',Z)$ is $\pi$-convex in $\Lk(x',\Sigma)$. The
cells of $\Sigma$ containing $x$, and those containing $x'$, are the cells containing $\sigma$, and in each of them the
cone of directions is the same at all points of the relative interior of $\sigma$. So the links at $x'$ and at $x$ are
the same, $\Lk(x,Z)$ is $\pi$-convex in $\Lk(x,\Sigma)$, and $Z$ is locally convex at $x$.

\emph{$Z$ is convex.} Let $d$ be the metric of $\Sigma$, and $d_Z$ the induced length metric on $Z$, in which the
distance of two points is the infimum of the lengths of the paths in $Z$ joining them. Since $Z$ is locally convex,
$d_Z$ and $d$ agree near every point of $Z$. The space $\Sigma$ is complete~\cite[Theorem~I.7.50]{BH} and, being
locally finite, locally compact; the subcomplex $Z$ is closed and connected. Hence $(Z,d_Z)$ is a complete, locally
compact length space in which any two points have finite distance, and by the Hopf--Rinow
theorem~\cite[Proposition~I.3.7]{BH} any two points $a,b\in Z$ are joined by a geodesic $\gamma$ of $(Z,d_Z)$. As
$d_Z=d$ near every point of $\gamma$, the path $\gamma$ is a local geodesic of $\Sigma$, hence a geodesic of
$\Sigma$~\cite[Proposition~II.1.4(2)]{BH}. By uniqueness of geodesics in $\Sigma$, the geodesic from $a$ to $b$ is
$\gamma$, and it lies in $Z$. This argument is that of~\cite[Theorem~1.6]{BW}.
\end{proof}

\begin{theorem}\label{thm:davisam}
Let $G$ be a Coxeter amalgam, $\varphi$ its development and $\Sigma$ the Davis complex of $(W_G,S)$.
\begin{itemize}
\item[(a)] $\varphi$ extends to an isometry of $X(G)$ onto a convex subcomplex of $\Sigma$. In particular $X(G)$ is a
CAT(0) space.
\item[(b)] If $H$ is a gated subgraph of $G$, a Coxeter amalgam by Lemma~\ref{lem:gatedsub}, then $X(H)$ is convex in
$X(G)$.
\end{itemize}
\end{theorem}
\begin{proof}
For a gated subgraph $H$ of $G$ let $\Sigma_H$ be the subcomplex of $\Sigma$ formed by the polytopes $wP_T$ with
$wW_T\subseteq\varphi(V(H))$. By Lemma~\ref{lem:cells}(a),(d) and the definition of $X(H)$, the development extends
to an isomorphism of piecewise Euclidean complexes $X(H)\to\Sigma_H$ that is isometric on every polytope, hence an isometry for
the intrinsic metrics. The $1$-skeleton of $\Sigma_H$ is isomorphic to $H$, so $\Sigma_H$ is connected.

\emph{Links.} Let $v\in V(H)$ and $w=\varphi(v)$, and let $S^H_v$ be the set of labels of the edges of $H$ at $v$. The
link of $\Sigma_H$ at $w$ is the full subcomplex of the nerve $L=\Lk(w,\Sigma)$ spanned by $S^H_v$. Indeed, if
$wW_T\subseteq\varphi(V(H))$, then $T\subseteq S^H_v$ by Theorem~\ref{thm:embed}(i). Conversely, if $T\subseteq S^H_v$
is spherical, then $wW_T\subseteq\varphi(V(G))$ by Lemma~\ref{lem:cells}(c), and the cell of $G$ with this image lies
in $H$ by Lemma~\ref{lem:cells}(d). The nerve is finite and CAT(1) and has simplices of size $\ge\pi/2$, so this full
subcomplex is $\pi$-convex in $L$~\cite[Lemma~A.8]{Sw}.

\emph{Convexity.} As $S$ is finite, $\Sigma$ is locally finite and has finitely many shapes of cells, so $\Sigma_H$ is
convex in $\Sigma$ by Lemma~\ref{lem:convexsub}. Its intrinsic metric is the restriction of the metric of $\Sigma$.
Indeed, strings of $\Sigma_H$ are strings of $\Sigma$. Conversely, the geodesic $\gamma$ of $\Sigma$ between two points
of $\Sigma_H$ lies in $\Sigma_H$. Near each of its points $y$, $\gamma$ consists of at most two segments starting at
$y$, each lying in a polytope of $\Sigma$ in which its length is its length in $\Sigma$~\cite[Theorem~I.7.39]{BH}.
If such a segment is short, its points other than $y$ lie in the relative interior of a single polytope of $\Sigma$;
this polytope belongs to the subcomplex $\Sigma_H$, since its relative interior meets $\Sigma_H$, and the segment lies
in it. By compactness, $\gamma$ is a string of $\Sigma_H$ whose length is the distance
of its endpoints. For $H=G$ this proves (a), as convex subsets of CAT(0) spaces are CAT(0). For general $H$ it shows
that $\Sigma_H$ is convex in $\Sigma_G$, which is (b).
\end{proof}

Theorem~\ref{thm:davisam} needs more than convexity of $\varphi(V(G))$. For example, $Y=\{s,1,t\}$ is convex in the
Cayley graph of the dihedral group $I_2(3)$, a hexagon, but not gated, and the corresponding subcomplex is a path of
two edges at angle $2\pi/3$, which is not convex in the hexagon $\Sigma$. In the proof, gatedness enters through
Lemma~\ref{lem:cells}(c), which makes the vertex links full subcomplexes of the nerve. \'Swi\k{a}tkowski uses the same
argument to show that for every $T\subseteq S$ the subcomplex of $\Sigma$ formed by the polytopes $uP_U$ with
$uW_U\subseteq W_T$ is convex~\cite[Proposition~A.2]{Sw}.

\begin{theorem}\label{thm:cat0}
Let $G$ be an ind-Coxeter amalgam. Then $X(G)$ is a CAT(0) space. If the cells of $G$ have finitely many
isomorphism types, then $X(G)$ is moreover complete.
\end{theorem}
\begin{proof}
Let $\mathcal H$ be the family of finite gated subgraphs of $G$ that are Coxeter amalgams. For $H\in\mathcal H$,
the subcomplex $X(H)$ of $X(G)$ is the cell complex of the Coxeter amalgam $H$ itself: its cells are the cells of $H$
(Lemma~\ref{lem:cells}(d)), and by Theorem~\ref{thm:embedlf} their labels, and hence their polytopes $P_T$, are the
same in $H$ and in $G$. So Theorem~\ref{thm:davisam} applies to every $H\in\mathcal H$. Every finite set of polytopes
lies in $X(H)$ for some $H\in\mathcal H$, and for $H\subseteq H'$ in $\mathcal H$ the subcomplex $X(H)$ is
isometrically embedded in the CAT(0) space $X(H')$ (Theorem~\ref{thm:davisam}(b)). A string between two points of $X(H)$ meets finitely
many polytopes, so it lies in $X(H')$ for some $H'\supseteq H$ in $\mathcal H$, and its length is at least the
distance of its endpoints in $X(H')$, which is their distance in $X(H)$. Hence every $X(H)$, with its own metric, is
isometrically embedded in $X(G)$; in particular the intrinsic pseudometric of $X(G)$ is a metric.

The metric space $X(G)$ is geodesic: two of its points lie in a common $X(H)$, and a geodesic of $X(H)$ joining them
is a geodesic of $X(G)$. It satisfies the CN inequality of Bruhat and Tits~\cite{BruT72}: for all points $p,q,r$ and
every point $m$ with $d(q,m)=d(r,m)=\frac12d(q,r)$,
\[
d(p,q)^2+d(p,r)^2\ge2d(p,m)^2+\tfrac12d(q,r)^2.
\]
Indeed, $p,q,r,m$ lie in a common $X(H)$, which is isometrically embedded and CAT(0), and the CN inequality holds in
CAT(0) spaces. A geodesic metric space that satisfies the CN inequality is CAT(0)~\cite[Exercise~II.1.9(1)]{BH}.

If the cells of $G$ have finitely many isomorphism types, they have at most $L$ vertices for some $L$. A cell with
label set $T$ is isomorphic to $\Cay(W_T,T)$, so its vertices have degree $|T|<L$, and it contains the $2m(s,t)$-cycles
of the dihedral subgroups $W_{\{s,t\}}$, $s\neq t\in T$, so $m(s,t)\le L/2$. Hence the Coxeter systems $(W_T,T)$ of the
cells, and with them the polytopes $P_T$, have finitely many isomorphism types. So $X(G)$ has finitely many shapes
of cells, and it is complete~\cite[Theorem~I.7.50]{BH}.
\end{proof}

\begin{proof}[Proof of Theorem~\ref{thm:D}]
This is Theorem~\ref{thm:davisam}(a) and Theorem~\ref{thm:cat0}.
\end{proof}

\section{Hypercellular graphs}\label{sec:hyper}

We now specialize to the class that motivated this work.

\subsection{Finite hypercellular graphs}

In this section a \emph{product cell} is a graph isomorphic to a Cartesian product of edges and even cycles; it has
a normal form $F_1\square\cdots\square F_p$ with each $F_i\in\{K_2\}\cup\{C_{2m}:m\ge3\}$, and its \emph{faces} are the
subproducts in which each factor is replaced by a vertex, an edge, or itself. A partial cube $G'$ is a \emph{partial
cube minor} of a partial cube $G$ if it is obtained from a convex subgraph of $G$ by contracting some
$\Theta$-classes~\cite{KM,CKM}. Let $Q_3^-$ be the $3$-cube with one vertex removed. A partial cube is
\emph{hypercellular} if it has no partial cube minor isomorphic to $Q_3^-$~\cite{CKM}. Median graphs and bipartite
cellular graphs~\cite{BC96} are hypercellular~\cite[Corollary~1]{CKM}. We use the following results of~\cite{CKM},
and one consequence of them, about a hypercellular graph $G$, where for the moment a \emph{cell} of $G$ is a convex
subgraph that is a product cell.
\begin{itemize}[leftmargin=3.2em]
\item[(H1)] Every convex subgraph of $G$ is hypercellular.
\item[(H2)] Every cell of $G$ is gated~\cite[Theorem~B]{CKM}.
\item[(H3)] The gated subgraphs of a product cell are exactly its faces~\cite[Lemma~11]{CKM}.
\item[(H4)] Two cells of $G$ are disjoint or intersect in a cell~\cite[Lemma~17]{CKM}.
\item[(H5)] If $G$ is finite and not a cell, then $G$ is the gated amalgam of two proper gated subgraphs: by~\cite[Theorem~B(iv)]{CKM},
$G$ is obtained from cells by successive gated amalgams, and the first step that produces $G$ has two proper
parts. Conversely, a gated amalgam of two finite hypercellular graphs is hypercellular, by the first part of the
proof of~\cite[Theorem~2]{CKM}.
\item[(H6)] A convex subgraph $H$ of $G$ is gated if and only if $H\cap X$ is empty or gated for every cell $X$
of $G$~\cite[Proposition~9]{CKM}.
\item[(H7)] If $G$ is the gated amalgam of $G_1$ and $G_2$, then every cell of $G$ lies in $G_1$ or in $G_2$, and the
cells of $G_i$ (of $K=G_1\cap G_2$) are the cells of $G$ contained in $G_i$ (in $K$).
\end{itemize}
Item (H7) follows from (H2) and (H3). A convex subgraph of $G_i$ is convex in $G$, which gives the second statement.
Let $X=F_1\square\cdots\square F_p$ be a cell. By (H2) and Lemma~\ref{lem:amalgam}(a), $A=X\cap G_1$ and
$B=X\cap G_2$ are empty or gated in $X$, hence faces of $X$ by (H3), say $A=\prod A_j$ and $B=\prod B_j$, with
$A\cup B=V(X)$. Suppose $A\neq X\neq B$. If $A_i\neq F_i$ and $B_{i'}\neq F_{i'}$ for some $i\neq i'$, a vertex $z$
with $z_i\notin A_i$ and $z_{i'}\notin B_{i'}$ lies in neither. So $A$ and $B$ are proper in the same single direction
$i$, and $A_i,B_i$ are vertices or edges of $F_i$ covering $V(F_i)$. This is impossible if $F_i$ is a cycle of length
at least $6$. If $F_i=K_2$, then $A_i$ and $B_i$ are its two vertices, and the edges of direction $i$ of $X$ join
$V(G_1)\setminus V(G_2)$ to $V(G_2)\setminus V(G_1)$, contradicting Lemma~\ref{lem:amalgam}(b).

By (H1) and (H5), the finite hypercellular graphs are exactly the graphs obtained from product cells by successive
gated amalgams. A product cell is the Cayley graph of a product of dihedral groups and copies of $\mathbb Z/2$
(Section~\ref{sec:background}). So:

\begin{proposition}\label{cor:hcam}
Every finite hypercellular graph $G$ is a Coxeter amalgam. Its cells in the sense of Section~\ref{sec:cat0} are
exactly its convex subgraphs that are product cells.
\end{proposition}
\begin{proof}
The first statement is immediate by induction on the number of vertices. A convex product cell is gated by (H2), so
it is a cell in the sense of Section~\ref{sec:cat0}. Conversely, let $C$ be a gated subgraph isomorphic to
$\Cay(W,S)$ with $W$ finite. It is hypercellular by (H1). If it were not a product cell, then by (H5) it would be the
union of two proper gated subgraphs with a common vertex. By Lemma~\ref{lem:coxeter}(d) these are cosets of proper
special subgroups; each has at most $|W|/2$ elements, so two of them that cover $W$ are disjoint, a contradiction.
\end{proof}

\subsection{Hypercellular graphs are ind-Coxeter amalgams}

We now show that every connected hypercellular graph is an ind-Coxeter amalgam (Corollary~\ref{cor:hclf}). We first
treat locally finite graphs, which are exhausted by finite gated subgraphs obtained by repeatedly taking stars
(Lemma~\ref{lem:exhaust}). We then reduce the general case to this one by showing that the gated hull of a finite set
of vertices is finite (Lemma~\ref{lem:gh}). The proof bounds the degrees on the finite stages of a hull process, using only labels
that occur on the given set, passes this bound to the union of the stages, and only then applies the locally finite
case; so it does not assume the finiteness that it proves.

For a set $H$ of vertices of a hypercellular graph, the \emph{star} $\St(H)$ is the union of the vertex sets of all
cells that meet $H$. Since edges are cells, $\St(H)$ contains $H$ and all its
neighbours. For $H=\{v\}$ this is the star of $v$ considered in~\cite[Section~6.3]{CKM}, which is gated
by~\cite[Proposition~10]{CKM}; its hypothesis that the cells are finite-dimensional holds, since cells are finite
products of edges and even cycles.

\begin{lemma}\label{lem:star}
Let $G$ be a finite hypercellular graph and $H$ a nonempty gated subgraph. Then $\St(H)$ is gated.
\end{lemma}
\begin{proof}
We proceed by induction along the decomposition (H5). If $G$ is a cell, then $\St(H)=V(G)$. Otherwise let $G$ be the gated amalgam of proper gated
subgraphs $G_1,G_2$, $K=G_1\cap G_2$, and $H_i=H\cap G_i$. By (H7) every cell of $G$ is a cell of
$G_1$ or of $G_2$, and a cell of $G_i$ meets $H$ if and only if it meets $H_i$. So $\St_G(H)=Z_1\cup Z_2$ with
$Z_i=\St_{G_i}(H_i)$, where $Z_i=\emptyset$ if $H_i=\emptyset$. A nonempty $H_i$ is gated in $G_i$
(Lemma~\ref{lem:amalgam}(a)), so by induction $Z_i$ is gated in $G_i$, hence in $G$ (Lemma~\ref{lem:gatecompose}). If
$H_1$ or $H_2$ is empty we are done. Otherwise $T_0=H\cap V(K)$ is nonempty by Lemma~\ref{lem:amalgam}(d).

\emph{Claim: $Z_1\cap V(K)=Z_2\cap V(K)$, and this set contains $T_0$.} Let $y\in Z_1\cap V(K)$, with $y\in C$ for
a cell $C$ of $G_1$ that meets $H_1$. The gated sets $C$, $H_1$ and $V(K)$ pairwise intersect, so by the Helly
property $C\cap H\cap V(K)\neq\emptyset$. The set $C\cap K$ is gated in $C$, hence a face of $C$ by (H3) and a cell of
$G$; it lies in $K\subseteq G_2$, so it is a cell of $G_2$, and it meets $H_2$. So $y\in C\cap V(K)\subseteq Z_2$. By
symmetry $Z_2\cap V(K)\subseteq Z_1$, and $T_0\subseteq H_1\subseteq Z_1$.

By the claim and Lemma~\ref{lem:amalgam}(e) with $A=Z_1$ and $B=Z_2$, the set $\St(H)=Z_1\cup Z_2$ is gated.
\end{proof}

\begin{lemma}\label{lem:exhaust}
Let $G$ be a connected locally finite hypercellular graph and $v$ a vertex. Put $B_0=\{v\}$ and
$B_{n+1}=\St(B_n)$. Every $B_n$ is finite and gated, and $\bigcup_nB_n=V(G)$. In particular every finite set of
vertices lies in a finite gated subgraph.
\end{lemma}
\begin{proof}
A cell $X\ni x$ is determined by its edges at $x$: if $X'\ni x$ is a cell with the same edges at $x$, then
$X\cap X'$ is a cell (H4) and a face of $X$ (H3) containing all edges of $X$ at $x$, hence $X\cap X'=X$, and likewise
$=X'$. So $x$ lies in finitely many cells, all finite, and the star of a finite set is finite. Since edges are cells, $B_n$
contains the ball of radius $n$ about $v$, and $B_n$ is connected.

We show by induction on $n$ that $B_n$ is gated; $B_0$ is. Let $B_n$ be gated, and let $Y$ be a cell of $G$. Put
$U=\conv(B_{n+1}\cup V(Y))$. It is finite: a vertex of the convex hull of a finite set $Q$ agrees with $Q$ on every
$\Theta$-class that does not separate two vertices of $Q$, so it is determined by its sides of the $N$ classes that
separate vertices of $Q$, and the convex hull has at most $2^N$ vertices. So $U$ is a finite hypercellular graph (H1), its cells are
the cells of $G$ contained in $U$, and every cell of $G$ meeting $B_n$ lies in $B_{n+1}\subseteq U$. Hence
$\St_U(B_n)=B_{n+1}$. As $B_n$ is gated in $U$, Lemma~\ref{lem:star} shows that $B_{n+1}$ is gated in $U$. So
$B_{n+1}\cap V(Y)$ is empty or gated in $U$, hence gated in $Y$. Moreover $B_{n+1}$ is gated, hence convex, in the
convex subgraph $U$, so it is convex in $G$. Now (H6) shows that $B_{n+1}$ is gated in $G$.
\end{proof}

The balls of the thickening $G^\Delta$ of~\cite[Section~6.3]{CKM} about $v$ are exactly the sets $B_n$. That they are
gated is stated in~\cite[Section~5.2]{CCGHHO}, where it is attributed to~\cite{CKM}. There, only the case $n=1$ is
proved~\cite[Propositions~10 and~11]{CKM}.

We now turn to arbitrary hypercellular graphs. The \emph{gated hull} of a set $Q$ of vertices of a graph is the smallest gated subgraph containing $Q$. In a
hypercellular graph it exists and can be built from $Q$ by convex hulls and convex cycles; we show that it is
finite. A \emph{long cycle} is a convex cycle of length at least $6$. A path of length $2$ \emph{lies in} a set of
vertices if its three vertices do.

\begin{lemma}\label{lem:hullprocess}
Let $G$ be a hypercellular graph and $Q$ a finite nonempty set of vertices. Put $Q_0=\conv(Q)$, and let $Q_{k+1}$
be the convex hull of the union of $Q_k$ and the vertex sets of all long cycles that contain a path of length $2$
lying in $Q_k$.
\begin{itemize}
\item[(a)] Every $Q_k$ is finite and convex, and $Q_k\subseteq Q_{k+1}$.
\item[(b)] $Q_\infty=\bigcup_kQ_k$ is gated, and it is contained in every gated subgraph that contains $Q$. So
$Q_\infty$ is the gated hull of $Q$.
\item[(c)] For every $k$, no proper gated subgraph of $Q_k$ contains $Q$.
\end{itemize}
\end{lemma}
\begin{proof}
(a) Convex hulls of finite sets of vertices are finite in every partial cube, as shown in the proof of
Lemma~\ref{lem:exhaust}. A path $P$ of length
$2$ lies in at most one long cycle. Indeed, two long cycles $C,C'$ are cells, so if both contain $P$, then $C\cap C'$
is a cell by (H4); it is gated by (H2), hence a face of $C$ by (H3), and as it contains $P$ it is neither a vertex
nor an edge, so $C\cap C'=C$; likewise $C\cap C'=C'$. A finite set contains finitely many paths of length $2$, so
inductively $Q_{k+1}$ is the convex hull of a finite set. The other claims are clear.

(b) Let $H$ be a gated subgraph containing $Q$. As $H$ is convex, $Q_0\subseteq H$. Let $Q_k\subseteq H$, and let
$C$ be a long cycle containing a path $P$ of length $2$ that lies in $Q_k$. Then $H\cap C$ is gated, as a nonempty
intersection of gated subgraphs, hence gated in $C$, so it is a face of the cell $C$ by (H3); it contains $P$, so
$H\cap C=C$. Hence $Q_{k+1}\subseteq H$, and by induction $Q_\infty\subseteq H$.

The set $Q_\infty$ is convex, as the union of an increasing sequence of convex sets, and in particular connected. Let
$X=F_1\square\cdots\square F_p$ be a cell that meets $Q_\infty$. The intersection $Q_\infty\cap X$ is convex in $X$,
so by~\cite[Lemma~11]{CKM} it is a product $F_1'\square\cdots\square F_p'$ in which every $F_i'$ is $F_i$ or a convex
path of $F_i$. Suppose that some $F_i'$ is a path of length at least $2$. Then $F_i$ is a cycle of length at least
$6$, and the layer $L$ of $X$ in direction $i$ through a vertex of $Q_\infty\cap X$ is a convex subgraph of $X$, hence
of $G$, so it is a long cycle. Its intersection with $Q_\infty$ contains three consecutive vertices of $L$. They lie in
some $Q_k$, so $L\subseteq Q_{k+1}\subseteq Q_\infty$, and $F_i'=F_i$, a contradiction. So every $F_i'$ is a vertex,
an edge or $F_i$, and $Q_\infty\cap X$ is a face of $X$. It is gated in $X$ by (H3), hence in $G$ by (H2) and
Lemma~\ref{lem:gatecompose}. By (H6), $Q_\infty$ is gated.

(c) The subgraph $F=Q_k$ is convex in $G$. So for subsets of $V(F)$ the convex hulls in $F$ and in $G$ agree, and the
convex cycles of $F$ are the convex cycles of $G$ contained in $F$. For $j<k$, every long cycle of $G$ that contains a
path of length $2$ lying in $Q_j$ is contained in $Q_{j+1}\subseteq F$, so it is a long cycle of $F$. Hence the
sets $Q_0,\dots,Q_k$ are also obtained by the construction carried out in the hypercellular graph $F$ (H1), and the
argument of (b), applied in $F$, shows that every gated subgraph of $F$ containing $Q$ contains $Q_k=F$.
\end{proof}

The next lemma is where the Coxeter structure enters: in a Coxeter amalgam, the gated hull of a connected subgraph
uses no labels other than those of the subgraph.

\begin{lemma}\label{lem:hulllabels}
Let $F$ be a Coxeter amalgam, $Z$ a nonempty connected subgraph, and $T=S_F(Z)$ the set of labels of its edges.
Then every edge of the gated hull of $V(Z)$ in $F$ has its label in $T$.
\end{lemma}
\begin{proof}
Let $\varphi$ be the development of $F$ based at a vertex $v_0$ of $Z$ (Theorem~\ref{thm:embed}), so that
$\varphi(v)$ is the product of the labels along any path from $v_0$ to $v$. Paths in $Z$ show that
$\varphi(V(Z))\subseteq W_T$. The label set $S(F)$ is finite, so $W_T$ is gated in $\Cay(W_F,S(F))$
(Lemma~\ref{lem:residue}(b)), and so is $Y=\varphi(V(F))$ (Theorem~\ref{thm:embed}(ii)). Both contain $1$, so
$R=Y\cap W_T$ is gated in $\Cay(W_F,S(F))$. By Theorem~\ref{thm:embed}(i),(ii), $\varphi$ is an isomorphism of $F$
onto the subgraph induced by the gated, hence isometric, set $Y$, so it preserves distances. Therefore
$K=\varphi^{-1}(R)$ is gated in $F$: the gate of $x\in V(F)$ in $K$ is the preimage of the gate of $\varphi(x)$ in
$R$. As $V(Z)\subseteq K$, the gated hull of $V(Z)$ in $F$ is contained in $K$. For an edge $uv$ of $F$ with
$u,v\in K$ we have $\ell(uv)=\varphi(u)^{-1}\varphi(v)\in W_T\cap S(F)=T$ by (C3).
\end{proof}

\begin{lemma}\label{lem:gh}
Let $G$ be a hypercellular graph and $Q$ a finite set of vertices. Then the gated hull of $Q$ is finite.
\end{lemma}
\begin{proof}
We may assume $Q\neq\emptyset$. Let $Q_k$ be as in Lemma~\ref{lem:hullprocess}, so that the gated hull of $Q$ is
$Q_\infty=\bigcup_kQ_k$. Fix $q_0\in Q$, and let $Z$ be the union of geodesics from $q_0$ to the vertices of $Q$, a
finite connected subgraph of $\conv(Q)$ that contains $Q$. We bound the degrees in $Q_\infty$. Fix $k$. The finite convex subgraph $Q_k$ is hypercellular by (H1), so it is a Coxeter
amalgam by Proposition~\ref{cor:hcam}. Since $Z\subseteq\conv(Q)=Q_0\subseteq Q_k$, the gated hull of $V(Z)$ in $Q_k$
contains $Q$, so it is $Q_k$ by Lemma~\ref{lem:hullprocess}(c). By Lemma~\ref{lem:hulllabels}, applied to $F=Q_k$,
all edges of $Q_k$ have labels in $S_{Q_k}(Z)$, a set of at most $|E(Z)|$ labels. By (T1) for $Q_k$
(Lemma~\ref{lem:typing}), every vertex of $Q_k$ has at most $|E(Z)|$ neighbours in $Q_k$.

Let $x\in Q_\infty$. The sets $Q_k$ are increasing, so every finite set of neighbours of $x$ in $Q_\infty$ lies in
some $Q_k$ with $x\in Q_k$, and it has at most $|E(Z)|$ elements. So $x$ has at most $|E(Z)|$ neighbours in
$Q_\infty$. Thus $Q_\infty$ is a connected, locally finite hypercellular graph (H1). By Lemma~\ref{lem:exhaust},
$Q$ lies in a finite gated subgraph $B$ of $Q_\infty$. By Lemma~\ref{lem:gatecompose}, $B$ is gated in $G$, so
$Q_\infty\subseteq B$ by Lemma~\ref{lem:hullprocess}(b), and $Q_\infty$ is finite.
\end{proof}

The proof bounds degrees rather than sizes, and the size of the gated hull is indeed not bounded in terms of $|Q|$: if
$Q$ consists of the two ends of a path of length $2$ on a long cycle $C$, the gated hull is $C$.

\begin{corollary}\label{cor:hclf}
Every connected hypercellular graph $G$ is an ind-Coxeter amalgam, and its cells in the sense of
Section~\ref{sec:cat0} are its convex subgraphs that are product cells.
\end{corollary}
\begin{proof}
By Lemma~\ref{lem:gh}, every finite set of vertices lies in a finite gated subgraph, its gated hull. This subgraph is
hypercellular by (H1), hence a Coxeter amalgam by Proposition~\ref{cor:hcam}. A gated subgraph of $G$ isomorphic to
the Cayley graph of a finite Coxeter group is a finite hypercellular graph (H1), so the argument of
Proposition~\ref{cor:hcam} applies to it; conversely, a convex product cell is gated by (H2).
\end{proof}

\subsection{Embedding and CAT(0) for hypercellular graphs}

\begin{theorem}\label{thm:hyper}
Let $G$ be a connected hypercellular graph.
\begin{itemize}
\item[(a)] The finest typing of $G$ defines a Coxeter system $(W_G,S)$, and the development is an isomorphism of $G$
onto a gated subgraph of $\Cay(W_G,S)$ under which the $\Theta$-classes of $G$ correspond to the walls that it meets.
\item[(b)] If $G$ is finite, it is isomorphic to a convex subgraph of the tope graph of a realizable oriented
matroid of rank at most $|S|$.
\item[(c)] The cell complex $X(G)$ of~\cite[Section~6]{CKM} is a CAT(0) space, and it is complete if $G$ has
finitely many isomorphism types of cells. If $G$ is finite, the development extends to an isometry of $X(G)$ onto a convex subcomplex of the
Davis complex of $(W_G,S)$.
\end{itemize}
\end{theorem}
\begin{proof}
(a) is Theorem~\ref{thm:embedlf} with Corollary~\ref{cor:hclf}, and (b) is Theorem~\ref{thm:C} with
Proposition~\ref{cor:hcam}. For (c), the complex of~\cite{CKM} has one polytope $\prod_iR_{2m_i}\times[0,1]^k$ for
every cell $\prod_iC_{2m_i}\square K_2^k$ of $G$, glued along common faces. This is the Coxeter polytope of the cell,
so by Corollary~\ref{cor:hclf} the complex is $X(G)$ of Definition~\ref{def:XG}. Apply Theorems~\ref{thm:cat0}
and~\ref{thm:davisam}.
\end{proof}

Part (b) answers Problem~\ref{prob:ckm}, and part (c) proves the CAT(0) part of~\cite[Conjecture~1]{CKM} for all
hypercellular graphs, and Knauer's conjecture~\cite[Conjecture~5]{HDR} in full. For a hypercellular graph the spherical subsets of $S$ that occur at a
vertex are all of type $\prod I_2(m_i)\times(\mathbb Z/2)^k$, by Lemma~\ref{lem:cells}(a),(c) and
Proposition~\ref{cor:hcam}.

The rank $|S|$ in Theorem~\ref{thm:hyper}(a) can be infinite even for graphs of maximum degree $3$. A convex subgraph
of a Coxeter Cayley graph of finite rank has only finitely many lengths of convex cycles, by
Lemma~\ref{lem:coxeter}(a). But attaching, for every $n\ge2$, a cycle of length $2n$ by an edge to the $n$-th vertex of
a one-way infinite path gives a hypercellular graph of maximum degree $3$, whose blocks are edges and even cycles,
with convex cycles of every even length. Bounded degree together with bounded lengths of convex cycles does not
suffice either. For a median graph, a convex embedding into a Coxeter Cayley graph of finite rank would give a proper
colouring of the crossing graph of its $\Theta$-classes with $|S|$ colours, since opposite edges of a $4$-cycle have the
same generator. This is impossible for the bounded-degree CAT(0) cube complexes of Chepoi and Hagen~\cite{CH} and of
Davies and Petyt~\cite{DP}, whose crossing graphs have infinite chromatic number.

\section{Open questions}\label{sec:remarks}

\paragraph{Which COMs are fibers?} Hulls (Definition~\ref{def:hull}) give a necessary condition for being a fiber,
and Theorem~\ref{thm:C} gives a large class of fibers. It would be interesting to characterize the fibers among all COMs, for example by excluded partial
cube minors in the sense of~\cite{KM}. Lawrence's question whether every lopsided set is a fiber of a uniform oriented
matroid~\cite{Lawrence} remains open; the examples $R_6$ and $T_6$ are not lopsided, and neither are the amalgams
of Theorem~\ref{thm:B}.

\paragraph{Which amalgams preserve fibers?} A gated amalgam of two fibers is again a fiber when the pieces are Cayley
graphs of finite Coxeter groups (Theorem~\ref{thm:C}), but not in general, even for two realizable oriented matroids
glued along a common face (Theorem~\ref{thm:B}). In rank at most $2$ the Coxeter condition holds automatically: the
tope graph of a simple OM of rank $2$ on $m$ elements is the cycle $C_{2m}$, the Cayley graph of the dihedral group of
order $2m$, and in rank $1$ it is an edge, the Cayley graph of $\mathbb Z/2$. So every graph obtained from tope graphs
of simple OMs of rank at most $2$ by repeated gated amalgamation is a Coxeter amalgam, and by Theorem~\ref{thm:C} its COM is
a fiber of a realizable OM. In rank $3$ this fails (Theorem~\ref{thm:B}). More generally, every semisimple COM is
obtained from oriented matroids by successive COM amalgamations~\cite[Section~8, Corollary~2]{BCK}, gluings of two
COMs along a common sub-COM, and by Theorem~\ref{thm:A} these do not preserve fibers. Which conditions on two
fibers and on the sub-COM along which they are glued guarantee that the resulting COM is a fiber?

\paragraph{Convex subgraphs of Coxeter groups.} Theorem~\ref{thm:embedlf} and Corollary~\ref{cor:hclf} answer
Genevois's Question~7.3 of~\cite{Ge} for hypercellular graphs, while Genevois's example in~\cite[Section~7]{Ge} shows
that not every bipartite mediangle graph is a convex subgraph of a Coxeter Cayley graph. Which bipartite mediangle
graphs are? By Corollary~\ref{cor:char}, the finite gated subgraphs of Coxeter Cayley graphs are exactly the Coxeter
amalgams. Which finite partial cubes are convex subgraphs of Coxeter Cayley graphs? Is there a description of Coxeter
amalgams in terms of the finest typing alone? A description by excluded partial cube minors is impossible: the Cayley
graph of the Coxeter group of type $A_3$ is a Coxeter amalgam with $Q_3^-$ as a partial cube minor, since it is not
hypercellular, but $Q_3^-$ is not a Coxeter amalgam.

\section*{Computations and formal proofs}
\addcontentsline{toc}{section}{Computations and formal proofs}
The scripts, data and formal proofs are available in the repository
\begin{center}\url{https://github.com/tilenmarc/fibers-gated-amalgams-coxeter}\end{center}
The Python scripts use exact arithmetic. They verify the covector data of $R_6$ and $T_6$ (Lemma~\ref{lem:data}) and
the computations in the proofs of Theorems~\ref{thm:T6}, \ref{thm:R6}, \ref{thm:gadget} and~\ref{thm:B}, check
Proposition~\ref{prop:gadgetsat} with a SAT solver, and produce and certify the enumeration of
Remark~\ref{rem:minimality}. They also check Proposition~\ref{prop:theta}(a) and the SAT instance in the proof of
Proposition~\ref{prop:theta}(b), whose DRUP proof of unsatisfiability is checked by a program independent of the
solvers. No other statement of the paper depends on a computation.

The formal proofs in Lean~4, in the folder \texttt{lean}, cover all lemmas, theorems,
propositions and corollaries of the paper, except Proposition~\ref{prop:theta} and the second statement of
Theorem~\ref{thm:B}, which rest on a finite check of $\Theta$ and on the non-existence of a solution of a SAT
instance, both done by the scripts. Lemma~\ref{lem:convexsub} is formalized in its
specialization to the Davis complex. This specialization, Theorems~\ref{thm:davisam} and~\ref{thm:cat0},
Theorem~\ref{thm:D} and the last statement of Theorem~\ref{thm:hyper}(c) are proved from the following cited
results, which enter as hypotheses. Here $\Sigma$ is the
Davis complex of a Coxeter system, with $S$ finite except in the fifth item, and $\Sigma_Y$ is its subcomplex formed
by the polytopes $wP_T$ with $wW_T\subseteq Y$.
\begin{itemize}
\item $\Sigma$ is a CAT(0) space~\cite[Theorem~12.3.3]{Da}, and its vertex links are CAT(1)~\cite[Corollary~12.3.2]{Da}.
\item Every full subcomplex of a vertex link of $\Sigma$ is $\pi$-convex~\cite[Lemma~A.8]{Sw}.
\item $\Sigma_Y$ is locally convex at $z\in\Sigma_Y$ if and only if $\Lk(z,\Sigma_Y)$ is $\pi$-convex in
$\Lk(z,\Sigma)$~\cite[Lemma~2.1]{Xie}.
\item Every $x\in\Sigma$ has a ball whose points $y$ lie in polytopes containing $x$, with $d(x,y)$ equal to their
distance in the polytope~\cite[Theorem~I.7.39]{BH}.
\item $\Sigma_Y$ is complete if its intrinsic pseudometric is a metric and its cells have finitely many
shapes~\cite[Theorem~I.7.50]{BH}.
\item A complete, locally compact length space is geodesic~\cite[Proposition~I.3.7]{BH}.
\end{itemize}
The facts from~\cite{CKM} used in Section~\ref{sec:hyper} are proved in Lean as well.

\section*{Use of AI tools}
\addcontentsline{toc}{section}{Use of AI tools}
The author used large language model agents (Claude Opus 5.5, Anthropic) in this work. The literature survey, the computer
searches that produced the examples, the proofs, and the text of this manuscript were developed through
interactive work with these agents. The author also used ChatGPT Astra 6.2 (OpenAI) to review the manuscript. The author retained full responsibility for the mathematical development, the selection of
arguments, and the final presentation, as well as for all results and claims in the paper.

\section*{Acknowledgements}
\addcontentsline{toc}{section}{Acknowledgements}
The author was supported by the Slovenian Research and Innovation Agency (ARIS), research program P1-0297.

\appendix
\section{The covectors of \texorpdfstring{$R_6$}{R6} and \texorpdfstring{$T_6$}{T6}}\label{app:covectors}

Sign vectors are written as words $X_aX_bX_cX_uX_vX_w$.

\begin{table}[ht]
\small
\noindent\emph{three zeros (3):}\\
\sv{+00+0+} \sv{0+0{-}+0} \sv{00+0++}\par\smallskip
\noindent\emph{two zeros (3):}\\
\sv{++00++} \sv{++{-}0+0} \sv{++{-}00+}\par\smallskip
\noindent\emph{one zero (21):}\\
\sv{+++0++} \sv{++0+++} \sv{++0{-}++} \sv{++{-}++0} \sv{++{-}+0+} \sv{++{-}0++} \sv{++{-}0+{-}} \sv{++{-}0{-}+}\\
\sv{++{-}{-}+0} \sv{++{-}{-}0+} \sv{+0++++} \sv{+0{-}+{-}+} \sv{+{-}++0+} \sv{+{-}0+{-}+} \sv{0++{-}++} \sv{0+{-}{-}+{-}}\\
\sv{0{-}++++} \sv{{-}++{-}+0} \sv{{-}+0{-}+{-}} \sv{{-}0+{-}++} \sv{{-}{-}+0++}\par\smallskip
\noindent\emph{topes (16):}\\
\sv{++++++} \sv{+++{-}++} \sv{++{-}+++} \sv{++{-}++{-}} \sv{++{-}+{-}+} \sv{++{-}{-}++} \sv{++{-}{-}+{-}} \sv{++{-}{-}{-}+}\\
\sv{+{-}++++} \sv{+{-}++{-}+} \sv{+{-}{-}+{-}+} \sv{{-}++{-}++} \sv{{-}++{-}+{-}} \sv{{-}+{-}{-}+{-}} \sv{{-}{-}++++} \sv{{-}{-}+{-}++}\par\smallskip
\caption{The $43$ covectors of $R_6$.}
\label{tab:R6}
\end{table}

\begin{table}[ht]
\small
\noindent\emph{three zeros (4):}\\
\sv{+++000} \sv{+00+0+} \sv{0+0{-}+0} \sv{00+0{-}{-}}\par\smallskip
\noindent\emph{two zeros (9):}\\
\sv{++++00} \sv{+++0+0} \sv{+++00+} \sv{+++00{-}} \sv{+++0{-}0} \sv{+++{-}00} \sv{++00++} \sv{+0++{-}0}\\
\sv{0++{-}0{-}}\par\smallskip
\noindent\emph{one zero (30):}\\
\sv{+++++0} \sv{++++0+} \sv{++++0{-}} \sv{++++{-}0} \sv{+++0++} \sv{+++0+{-}} \sv{+++0{-}+} \sv{+++0{-}{-}}\\
\sv{+++{-}+0} \sv{+++{-}0+} \sv{+++{-}0{-}} \sv{+++{-}{-}0} \sv{++0+++} \sv{++0{-}++} \sv{++{-}0++} \sv{+0++{-}+}\\
\sv{+0++{-}{-}} \sv{+0{-}+++} \sv{+{-}++{-}0} \sv{+{-}0+{-}+} \sv{+{-}{-}+0+} \sv{0++{-}+{-}} \sv{0++{-}{-}{-}} \sv{0+{-}{-}++}\\
\sv{0{-}++{-}{-}} \sv{{-}++{-}0{-}} \sv{{-}+0{-}+{-}} \sv{{-}+{-}{-}+0} \sv{{-}0+{-}{-}{-}} \sv{{-}{-}+0{-}{-}}\par\smallskip
\noindent\emph{topes (20):}\\
\sv{++++++} \sv{+++++{-}} \sv{++++{-}+} \sv{++++{-}{-}} \sv{+++{-}++} \sv{+++{-}+{-}} \sv{+++{-}{-}+} \sv{+++{-}{-}{-}}\\
\sv{++{-}+++} \sv{++{-}{-}++} \sv{+{-}++{-}+} \sv{+{-}++{-}{-}} \sv{+{-}{-}+++} \sv{+{-}{-}+{-}+} \sv{{-}++{-}+{-}} \sv{{-}++{-}{-}{-}}\\
\sv{{-}+{-}{-}++} \sv{{-}+{-}{-}+{-}} \sv{{-}{-}++{-}{-}} \sv{{-}{-}+{-}{-}{-}}\par\smallskip
\caption{The $63$ covectors of $T_6$.}
\label{tab:T6}
\end{table}

\section{Further amalgams that are not fibers}\label{app:further}

We give two more amalgams of two oriented matroids of rank $4$ along a common face that are not fibers
(Appendices~\ref{app:vamos} and~\ref{app:chirotopes}), and a repeated gated amalgam of six realizable oriented
matroids of rank $3$ whose COM is not a fiber (Appendix~\ref{app:theta}), which proves the second statement of
Theorem~\ref{thm:B}. In the first two examples we use the notation of Section~\ref{sec:amalgams}, the ground sets are $E_1=\{1,\dots,8\}$ and
$E_2=\{1,2,3,4,9,10\}$, so the set of common elements is $F=E_1\cap E_2=\{1,2,3,4\}$, and the second oriented matroid
is the realizable oriented matroid $\cN_2'$ on $E_2$ of the vectors
\[
v_1=e_1,\quad v_2=e_2,\quad v_3=e_3,\quad v_4=e_3-e_1-e_2,\quad v_9=e_4,\quad v_{10}=e_1+e_2+e_4
\]
in $\mathbb{R}^4$, where $e_1,\dots,e_4$ is the standard basis. The underlying matroid of its restriction to $F$ is
$U_{3,4}$, in which every set of at most three elements has rank equal to its size, and $F$ is a flat of rank $3$ of
$\cN_2'$. We take for $W_2$ the covector with zero set $F$ given by
the signs of the fourth coordinate, which is $+$ on $9$ and $10$. Geometrically, the points $1,2,3,4$ span a plane,
$9$ is an apex off the plane, and $10$ lies on the line from the apex to the intersection point of the lines $12$ and
$34$. A \emph{single-element extension} of an oriented matroid (or a matroid) on $E_1$ is one on $E_1\cup\{p\}$ whose
restriction to $E_1$ is the given one. In both examples a hull would give a single-element extension of the first
oriented matroid in which the new element $p$ is this intersection point, and no such extension exists.

\subsection{An orientation of the V\'amos matroid}\label{app:vamos}

The V\'amos matroid $V$~\cite{Ox} has rank $4$ on eight
elements, which form four pairs $A,B,C,D$. Every set of at most three elements has rank equal to its size, a $4$-set has rank $4$
unless it is the union of two pairs other than $C\cup D$, in which case it has rank $3$, and
every larger set has rank $4$. The V\'amos matroid is not the matroid of any family of vectors, over any field, but
it is the underlying matroid of an oriented matroid~\cite{BLV}. We label its elements so that $A=\{1,2\}$, $B=\{3,4\}$, $C=\{5,6\}$ and
$D=\{7,8\}$. Then $F=A\cup B=\{1,2,3,4\}$ is a flat of rank $3$, and $V|_F=U_{3,4}$.

An oriented matroid
with underlying matroid $U_{3,4}$ on $F$ is determined by a single sign vector of full support on $F$, its signed
circuit, which is unique up to sign~\cite[Chapter~3]{BLSWZ}; so any two of them differ by a reorientation. So after
reorienting some elements of $F$ we may choose an oriented matroid $\cN_V$ on $E_1$ with underlying matroid $V$ and
with $\cN_V|_F=\cN_2'|_F$. Since $F$ is a flat of $V$, by (O1) $\cN_V$ has a covector $W_1$ with zero set $F$. Let $\cL_V$ be the amalgam of $(\cN_V,W_1)$ and
$(\cN_2',W_2)$ (Definition~\ref{def:omamalgam}).

\begin{proposition}\label{prop:vamos}
The amalgam $\cL_V$ is a simple COM of rank $4$ on $\{1,\dots,10\}$ with exactly two cocircuits, whose face OMs
are $\cN_V$ and $\cN_2'$. It has no hull, so it is not a fiber of any oriented matroid.
\end{proposition}
\begin{proof}
The first statement is Lemma~\ref{lem:omamalgam}. Suppose that $\cN$ is a hull of $\cL_V$. By
Lemma~\ref{lem:amalgamhull}, with $r_1=r_2=4$ and $r_F=3$, $\cN$ has rank $5$, $\cN|_{E_1}=\cN_V$, $\cN|_{E_2}=\cN_2'$, and
$E_1$ is a flat of $\cN$ of rank $4$. As in the proof of Theorem~\ref{thm:gadget}, contracting $9$ does not change
the restriction to $E_1$. So $\cN'=(\cN|_{E_1\cup\{9,10\}})/9$ is an oriented matroid of
rank $4$ on $E_1\cup\{p\}$, $p=10$, with $\cN'|_{E_1}=\cN_V$. Moreover $\cN'|_{F\cup\{p\}}=(\cN_2'/9)|_{F\cup\{p\}}$, and modulo $v_9$ we have
\[
v_{10}\equiv e_1+e_2=v_1+v_2=v_3-v_4.
\]
So in the underlying matroid $M'$ of $\cN'$, which is a single-element extension of $V$, the element $p$ has rank
$1$ and lies in $\cl(A)$ and in $\cl(B)$.

The flats $\cl(A\cup C)$ and $\cl(B\cup C)$ of $M'$ have rank $3$, and their union contains $A\cup B\cup C$, which
has rank $4$. By submodularity their intersection has rank at most $3+3-4=2$. It contains $C\cup\{p\}$, and $C$ has
rank $2$, so $p\in\cl(C)$. In the same way, using $\cl(A\cup D)$ and $\cl(B\cup D)$, we get $p\in\cl(D)$. But
$\cl(C)$ and $\cl(D)$ have rank $2$ and their union has rank $4$, so their intersection has rank $0$. Hence $p$ has
rank $0$, a contradiction. So $\cL_V$ has no hull, and it is not a fiber by Lemma~\ref{lem:hull}.
\end{proof}

So here the obstruction lies in the underlying matroid of the first oriented matroid: the V\'amos matroid has no
single-element extension by an element of rank $1$ in $\cl(\{1,2\})\cap\cl(\{3,4\})$.

\subsection{An orientation-dependent obstruction}\label{app:chirotopes}

In the second example the first oriented matroid $\cN_1'$ is not an orientation of the V\'amos matroid, and the
obstruction to a hull depends on the orientation and not only on the underlying matroid.

We use chirotopes~\cite[Section~3.5]{BLSWZ}. An oriented matroid of rank $r$ on an ordered set $E$ is determined by
its chirotope $\chi$, a nonzero alternating map $E^r\to\{+,-,0\}$, which is given by its values on the $r$-subsets of
$E$ listed in increasing order. The covectors are recovered from $\chi$ as follows. For $a_1,\dots,a_{r-1}\in E$, the
sign vector $Y$ with $Y_e=\chi(a_1,\dots,a_{r-1},e)$ for $e\in E$ is either zero or a cocircuit, every cocircuit
is of the form $\pm Y$, and the covectors are $0$ and the compositions $Y_1\circ\dots\circ Y_k$ of
cocircuits~\cite[Sections~3.5 and~3.7]{BLSWZ}. We also use the \emph{signed circuits} of an
oriented matroid; for a family of vectors they are the sign vectors of the coefficients of its minimal linear
dependencies. We need four further standard facts~\cite[Chapter~3]{BLSWZ}.
\begin{itemize}[leftmargin=3.2em]
\item[(X1)] $\chi$ satisfies the $3$-term Grassmann--Pl\"ucker relations: for all $x_3,\dots,x_r$ and $a,b,c,d$ in
$E$, writing $\chi(ab)$ for $\chi(a,b,x_3,\dots,x_r)$, the three signs
\[\chi(ab)\chi(cd),\qquad-\chi(ac)\chi(bd),\qquad\chi(ad)\chi(bc)\]
are all zero or contain both $+$ and $-$.
\item[(X2)] For every $(r+1)$-subset $s_0<\dots<s_r$ of $E$, the sign vector $C$ with
\[C_{s_i}=(-1)^i\chi(s_0,\dots,\widehat{s_i},\dots,s_r)\quad(0\le i\le r)\]
and $C_e=0$ elsewhere is zero or a signed circuit.
\item[(X3)] Every covector $X$ is \emph{orthogonal} to every signed circuit $C$: the signs $X_eC_e$, $e\in E$, are all zero
or contain both $+$ and $-$.
\item[(X4)] A set $S\subseteq E$ is \emph{dependent}, that is, $r(S)<|S|$ for the rank function $r$ of the
underlying matroid, if and only if it contains the support of a signed circuit; otherwise it is \emph{independent}.
\end{itemize}

We now give the two oriented matroids of rank $4$. An oriented matroid on a totally ordered set is given by its
chirotope $\chi$, up to sign; we list the signs $\chi(B)$ of the $4$-subsets $B$ in lexicographic order, in groups of
ten.

\medskip\noindent
$\cN_1'$ on $\{1,\dots,8\}$, $70$ signs, starting with $\chi(1234),\chi(1235),\chi(1236),\dots$:
\begin{center}
\sv{0+++{-}+++{-}{-}}\ \sv{{-}+{-}+++++{-}+}\ \sv{++++++++++}\ \sv{++{-}{-}{-}{-}{-}{-}+{-}}\\
\sv{{-}+{-}+{-}{-}{-}+{-}+}\ \sv{{-}{-}+++0{-}+{-}+}\ \sv{0{-}+++{-}++++}
\end{center}
$\cN_2'$ on $\{1,2,3,4,9,10\}$, $15$ signs, starting with $\chi(1\,2\,3\,4),\chi(1\,2\,3\,9),\chi(1\,2\,3\,10),\dots$:
\begin{center}
\sv{0++++0++++}\ \sv{{-}{-}{-}{-}0}
\end{center}
The chirotope of $\cN_2'$ is that of the vectors $v_1,\dots,v_{10}$ above. The covector $W_1$ of $\cN_1'$ with zero set $\{1,2,3,4\}$ is $(+,+,+,-)$ on
$(5,6,7,8)$, and $W_2$ is as above. The oriented matroids
$\cN_1'$ and $\cN_2'$ have $845$ and $261$ covectors and $122$ and $46$ topes.

\begin{proposition}\label{prop:gadgetsat}
Let $\cN_1'$ on $\{1,\dots,8\}$ and $\cN_2'$ on $\{1,2,3,4,9,10\}$ be the oriented matroids of rank $4$ with the
chirotopes above.
\begin{itemize}
\item[(a)] $\cN_1'$ and $\cN_2'$ are simple oriented matroids of rank $4$; $\cN_2'$ is realizable. The set
$F=\{1,2,3,4\}$ has rank $3$ in both, $\cN_1'|_F=\cN_2'|_F$, and $F$ is the zero set of covectors $W_1$, $W_2$.
\item[(b)] The amalgam $\cL'$ of $(\cN_1',W_1)$ and $(\cN_2',W_2)$, a simple COM of rank $4$ on $\{1,\dots,10\}$ with
$1055$ covectors, has no hull. Hence $\cL'$ is not a fiber of any oriented matroid.
\end{itemize}
\end{proposition}
\begin{proof}
(a) is a routine finite verification: the two maps satisfy the chirotope axioms~\cite[Section~3.6]{BLSWZ}, the
covectors are computed from the chirotopes, and $\cN_2'$ is the oriented matroid of the six vectors $v_i$.

(b) Suppose that $\cN$ is a hull of $\cL'$. By Lemma~\ref{lem:amalgamhull}, its rank is $5$. Let $\chi$ be its
chirotope. As $\cL'\subseteq\cN$, facts (X1)--(X3) give the following conditions on the $\binom{10}{5}=252$ signs
$\chi(B)$:
\begin{itemize}[leftmargin=3.2em]
\item[(S1)] the $3$-term Grassmann--Pl\"ucker relations (X1) hold;
\item[(S2)] for every $6$-subset of $\{1,\dots,10\}$ and every $X\in\cL'$, the sign vector $C$ of (X2) is orthogonal
to $X$;
\item[(S3)] $\chi$ is not identically zero.
\end{itemize}
These are conditions on finitely many variables with three values, so they form an instance of the Boolean
satisfiability problem; encoded with two Boolean variables for each sign and auxiliary variables for the products in (S1), it has about
$7.6\cdot10^4$ variables and $2.5\cdot10^6$ clauses. A SAT solver proves it unsatisfiable within seconds. So no hull
exists, and $\cL'$ is not a fiber by Lemma~\ref{lem:hull}.
\end{proof}

The instance is generated and solved by the script \texttt{verify\_amalgam.py} (see the section on computations), which also
performs the verification of (a). Since (S1)--(S3) are only necessary conditions for a hull, unsatisfiability is a
proof, and no property of chirotopes beyond (X1)--(X3) enters. As controls, the same encoding is satisfiable in rank
$6$, and for $\cN_1'$ alone in rank $4$.

\paragraph{Why there is no hull.}
In $\cN_1'$ the points $1,2,3,4$ span a plane, and the only other coplanar quadruples are $\{3,4,5,6\}$ and
$\{3,4,7,8\}$. As in the proof of Proposition~\ref{prop:vamos}, a hull would give a single-element extension of
$\cN_1'$ by an element $p$ of rank $1$ in $\cl(\{1,2\})\cap\cl(\{3,4\})$. No such extension exists: this is a second, much
smaller unsatisfiable instance, with the $56$ signs $\chi(B\cup\{p\})$ as unknowns, which the script also checks. In
particular $\cN_1'$ is not realizable. Unlike for the V\'amos matroid, this is a property of the orientation: the
underlying matroid of $\cN_1'$ does have such a single-element extension. This follows from the description of
single-element extensions of matroids by modular cuts~\cite[Section~7.2]{Ox}, and it is a direct finite check. The
oriented matroid $\cN_1'$ was found by a computer search, starting from a uniform oriented matroid of rank $4$ on $10$
elements that is not Euclidean in the sense of Edmonds and Mandel (see~\cite[Section~10.5]{BLSWZ}).

\subsection{A repeated gated amalgam of oriented matroids of rank \texorpdfstring{$3$}{3}}\label{app:theta}

In this subsection $E$ is a set of $22$ elements $e_0$, $p_s$, $q_s$, $t^i_s$ and $o_{iu}$, for $i,s\in\{1,2,3\}$ and $u\in\{p,q\}$.
For $i\in\{1,2,3\}$ and $u\in\{p,q\}$ let $\cN_{iu}$ be the oriented matroid on
$E_{iu}=\{e_0,t^i_1,t^i_2,t^i_3,u_1,u_2,u_3,o_{iu}\}$ of the vectors
\[
e_0\mapsto(0,0,1),\qquad t^i_s\mapsto(s,0,1),\qquad u_s\mapsto(0,-s,-s-1),\qquad o_{iu}\mapsto(1,-1,-1)
\]
of $\mathbb R^3$, except that $p_3\mapsto(0,-4,-5)$ in $\cN_{2p}$. Up to reorienting $u_s$ and $o_{iu}$, these are the
points, a point $(x,y)$ standing for the vector $(x,y,1)$, $e_0=(0,0)$, $t^i_s=(s,0)$, $u_s=(0,\frac{s}{s+1})$ and $o_{iu}=(-1,1)$ of the plane, with $o_{iu}$, $t^i_s$, $u_s$
collinear, except that in $\cN_{2p}$ the point $p_3=(0,\frac45)$ breaks one collinearity. So the six oriented
matroids are simple, realizable and of rank $3$. Let $V_{iu}$ be the sign vector on $E$ that is $0$ on $E_{iu}$ and
$+$ elsewhere, and let
\[
\Theta=\{X\in\{+,-,0\}^E:\ X|_{E_{iu}}\in\cN_{iu}\text{ and }X_{E\setminus E_{iu}}=+\text{ for some }i\text{ and }u\}.
\]

\begin{proposition}\label{prop:theta}
\begin{itemize}
\item[(a)] $\Theta$ is a simple COM on $E$ with $661$ covectors and $190$ topes. Its cocircuits are the six sign
vectors $V_{iu}$, with face OMs $\cO_{V_{iu}}=\cN_{iu}$. Let $G_{iu}$ be the subgraph of $G(\Theta)$ induced by the
topes above $V_{iu}$, a copy of $G(\cN_{iu})$. Then $G(\Theta)$ is obtained from the six graphs $G_{iu}$ by five
gated amalgamations: $B_i=G_{ip}\cup G_{iq}$ for $i=1,2,3$, then $B_1\cup B_2$, then $(B_1\cup B_2)\cup B_3$.
\item[(b)] $\Theta$ has no hull, so it is not a fiber of any oriented matroid.
\end{itemize}
\end{proposition}
\begin{proof}
(a) Every element of $\Theta$ is above some $V_{iu}$, and the six sign vectors $V_{iu}$ lie in $\Theta$ and are
pairwise incomparable, so they are the cocircuits. The rest is a finite verification: the script \texttt{theta.py}
computes $\Theta$ from the vectors, checks (FS), (SE) and simplicity, checks that the covectors above $V_{iu}$
restrict to $\cN_{iu}$, and checks that each of the five unions is a gated amalgam.

(b) Suppose that $\cN$ is a hull of $\Theta$, with rank function $r$. By Lemma~\ref{lem:face},
$\cN|_{E_{iu}}=\cN_{iu}$, and $E_{iu}$ is a flat of rank $3$ of $\cN$. Let $D_{ij}=E_{ip}\cup E_{iq}\cup E_{jp}\cup
E_{jq}$. Lemma~\ref{lem:rankbound}, applied to $E_{ip},E_{iq},E_{jp},E_{jq}$ with the collinear sets
$\{e_0,t^i_1,t^i_2,t^i_3\}$ and $\{e_0,p_1,p_2,p_3\}$ of rank $2$ and with $E_{jq}\setminus\{o_{jq}\}$ of rank $3$,
gives $r(D_{ij})\le5$. No oriented matroid of rank $5$ on $D_{12}$ restricts to $\cN_{iu}$ on each
$E_{iu}\subseteq D_{12}$; we prove this below with a SAT solver. Exchanging the indices $1$ and $3$ maps $D_{12}$ to
$D_{23}$ and the four oriented matroids on $D_{12}$ to those on $D_{23}$, so the same holds for $D_{23}$. Hence
$r(D_{12})\le4$ and $r(D_{23})\le4$. Since $D_{12}\cup D_{23}=E$ and $D_{12}\cap D_{23}=E_{2p}\cup E_{2q}$ properly
contains the flat $E_{2p}$ of rank $3$, submodularity gives $r(E)\le4+4-4=4$.

Finally, $e_0,p_1,t^1_1,t^2_1,t^3_1$ are independent, so $r(E)\ge5$, a contradiction. Indeed, otherwise by (X4)
there is a signed circuit $C$ supported on them. By (X3) it is orthogonal to $V_{1p}$, $V_{2p}$ and $V_{3p}$, and
$V_{ip}$ vanishes on $e_0,p_1,t^i_1$ and is $+$ on the other two. So for any two of $t^1_1,t^2_1,t^3_1$ the values
of $C$ are both $0$ or opposite. Three signs cannot be pairwise opposite, so all three values are $0$, and $C$ is
supported on $\{e_0,p_1\}$, which is independent in $\cN_{1p}$ and hence in $\cN$; this is impossible by (X4). So
$\Theta$ has no hull, and it is not a fiber by Lemma~\ref{lem:hull}.

It remains to show that no oriented matroid of rank $5$ on $D_{12}$, a set of $17$ elements, restricts to
$\cN_{iu}$ on each $E_{iu}\subseteq D_{12}$. Let $\chi$ be the chirotope of such an oriented matroid, and $\chi_{iu}$
that of $\cN_{iu}$. As in the proof of Proposition~\ref{prop:gadgetsat}, the $\binom{17}5=6188$ signs of $\chi$
satisfy (S1) and the following conditions, since $E_{iu}$ has rank $3$ and the restriction to $E_{iu}$ is
$\cN_{iu}$~\cite[Chapter~3]{BLSWZ}: $\chi(S)=0$ for every $5$-set $S$ with at least four elements in some $E_{iu}$,
and for all $x,y\in D_{12}\setminus E_{iu}$ the map $(a,b,c)\mapsto\chi(a,b,c,x,y)$ on $E_{iu}^3$ is $\chi_{iu}$,
$-\chi_{iu}$ or $0$, and not $0$ for some $x,y$. The script \texttt{theta\_sat.py} shows with a SAT solver that
these conditions are unsatisfiable; it adds the relations (S1) in rounds, which suffices. Two further solvers
confirm the result, and the DRUP proof of one of them is checked by a program independent of the solvers. The
script also checks $D_{23}$ directly and, as a control, finds the instance for $D_{13}$, which does not contain
$E_{2p}$, satisfiable.
\end{proof}

\end{document}